\documentclass[11pt,a4paper,oneside]{amsart}
\usepackage{graphicx,amscd,amssymb}
\usepackage{kotex}
\usepackage{xcolor}
\usepackage{amsmath}
\usepackage{mathrsfs} 
\usepackage{amsthm}
\usepackage{amssymb}
\usepackage{mathabx}
\usepackage{comment}
\usepackage[colorlinks=true, linkcolor=blue, citecolor=blue, urlcolor=blue]{hyperref}

\newcommand{\N}{\mathbb{N}}

\newcommand{\R}{\mathbb{R}}

\newcommand{\Z}{\mathbb{Z}}
\theoremstyle{plain}
\newtheorem{mainthm}{Theorem}

\newcommand{\cC}{\mathcal{C}}
\newcommand{\cD}{\mathcal{D}}
\newcommand{\cE}{\mathcal{E}}
\newcommand{\cF}{\mathcal{F}}
\newcommand{\cH}{\mathcal{H}}

\newcommand{\cR}{\mathcal{R}}
\newcommand{\cL}{\mathcal{L}}
\newcommand{\cM}{\mathcal{M}}
\newcommand{\cP}{\mathcal{P}}
\newcommand{\cQ}{\mathcal{Q}}
\newcommand{\cS}{\mathcal{S}}
\newcommand{\cT}{\mathcal{T}}
\newcommand{\cG}{\mathcal{G}}

\newcommand{\bH}{\mathbb{H}}

\DeclareMathOperator*{\esssup}{ess\,sup}

\theoremstyle{plain}
\newtheorem{theorem}{Theorem}\numberwithin{theorem}{section}

{}
\newtheorem{lemma}{Lemma}\numberwithin{lemma}{section}
\newtheorem{proposition}{Proposition}\numberwithin{proposition}{section}
\newtheorem{corollary}{Corollary}\numberwithin{corollary}{section}
\numberwithin{claim}{section}
\theoremstyle{definition}
\newtheorem{definition}{Definition}\numberwithin{definition}{section}
\theoremstyle{remark} \theoremstyle{exam} \theoremstyle{ob}
\newtheorem{remark}{Remark}\numberwithin{remark}{section}
\numberwithin{notation}{section}
\numberwithin{example}{section}
\numberwithin{ob}{section}
\numberwithin{nt}{section}
\numberwithin{equation}{section}

\theoremstyle{remark}
\newtheorem*{remark*}{Remark}

\title[Global double Hilbert transforms on the Heisenberg group]{
Global Double Hilbert Transforms along Polynomial Surfaces
on the Heisenberg Group
}
\author[Hyunwoo Jeon]{Hyunwoo Jeon}
\address[Hyunwoo Jeon]{ Institute of Mathematical Sciences, Ewha Womans University, Seoul 03760, Republic of Korea}
\email{hyunwoojeon@ewha.ac.kr}

\author[Joonil Kim]{Joonil Kim}
\address[Joonil Kim]{Department of Mathematics, Yonsei University, Seoul 03722, Republic of Korea}
\email{jikim7030@yonsei.ac.kr}

\author[Jeongtae Oh]{Jeongtae Oh}
\address[Jeongtae Oh]{Research Institute of Mathematics, Seoul National University, Seoul 08826, Republic of Korea}
\email{ojt0117@snu.ac.kr}

\begin{document}
\maketitle


\begin{abstract}
Vitturi and Wright proved that double Hilbert transforms along polynomial
surfaces on the Heisenberg group \(\mathbb H^1\) are bounded on
\(L^2(\mathbb H^1)\) for every polynomial when the product kernel of the Hilbert transform is
restricted to a bounded region. In this paper, we consider the
same operators without this support restriction and show that their
\(L^p\) boundedness depends on the polynomial  surface for every $1<p<\infty$.

We introduce the Heisenberg Newton polygon,
obtained by adjoining the point \((1,1)\) to the exponent set of the
polynomial and taking the convex hull, and use it to give a complete
characterization of \(L^p(\mathbb H^1)\) boundedness for the corresponding
double Hilbert transforms. By contrast, for the associated maximal
operators, we prove \(L^p(\mathbb H^1)\) bounds uniform in the
coefficients for every polynomial.

\end{abstract}
\setcounter{tocdepth}{1}
\setcounter{section}{0}

\section{Introduction}
\numberwithin{equation}{section}

A basic question in the theory of singular Radon transforms is how
geometric properties of the underlying family of maps are reflected in
\(L^p\)-boundedness for singular kernels.  In the local
variable-coefficient theory, one studies operators of the form
\begin{align}\label{gms}
    Tf(x)=\psi(x)\int f(\gamma_t(x))K(t)\,dt.
\end{align}
Here, \(\psi\in C_c^\infty\) is a cutoff, \(K\) is a singular kernel, possibly
of product type in the multi-parameter setting, and
\((t,x)\mapsto\gamma_t(x)\) is the family of maps defining the integration.
The theory is local, with \(x\) and \(t\) restricted to sufficiently small
neighborhoods of the origin.

The work of Christ, Nagel, Stein, and Wainger \cite{MR1726701}
established a fundamental single-parameter theory. For product-type kernels, Street \cite{MR2892618} established the local multi-parameter $L^2$ theory under geometric hypotheses. Stein and Street
\cite{MR2784671,MR3107526} developed the corresponding local $L^p$ theory for $1<p<\infty$.  In the real analytic setting, Zhang \cite{MR4491441} proved that the
Stein--Street conditions are also necessary when boundedness is required
for all kernels and cutoffs in their framework with sufficiently small
support. Thus the \(L^p\)-boundedness problem is
determined by the local behavior of the family \(\gamma_t\) near \(t=0\),
together with the cancellation of the multi-parameter kernel.

This naturally leads to the corresponding global problem, where the
singular kernel is no longer restricted to a small neighborhood of the
origin.  The global operator therefore includes contributions from regions
of the domain of integration outside any fixed neighborhood of the origin,
and these contributions may change the \(L^p\)-boundedness criterion.

A basic example illustrating this local-to-global distinction is given by
the local and global double Hilbert transforms along a polynomial surface,
defined by
\begin{align}\label{edht}
    \mathcal E_{\Omega}^{P}f(x_1,x_2,x_3)
    =
    \operatorname{p.v.}\int_{\Omega}
    f\bigl(x_1-t_1,x_2-t_2,x_3-P(t_1,t_2)\bigr)
    \frac{dt_1}{t_1}\frac{dt_2}{t_2},
\end{align}
where \(\Omega=[-1,1]^2\) for the local operator and
\(\Omega=\mathbb R^2\) for the global operator.

Carbery, Wainger, and Wright \cite{MR1740686} characterized the $L^p$-boundedness of $\mathcal E_{[-1,1]^2}^{P}$ in terms of parity conditions on the exponent set of $P$. This characterization was extended by Pramanik and Yang \cite{MR2400397} to double Hilbert transforms along real-analytic surfaces of higher codimension. Patel \cite{MR2451738} obtained the corresponding characterization for $\mathcal E_{\mathbb R^2}^{P}$. Related characterizations for triple Hilbert transforms along polynomial surfaces were studied in \cite{MR2554163, MR2576306}. We recall their precise statements later;
for now, the distinction between the local and global operators can be seen
from the following example:
\[
    P(t_1,t_2)=t_1^2t_2^2+t_1^3t_2^3.
\]

Near the origin, the term \(t_1^3t_2^3\) is of higher order and does not
alter the local criterion, which is governed by the even monomial
\(t_1^2t_2^2\). The local operator $\mathcal E_{[-1,1]^2}^{P}$ is therefore $L^p$-bounded. However, the exponent $(3,3)$ remains an obstruction globally, yielding the $L^p$-unboundedness of $\mathcal E_{\mathbb R^2}^{P}$. 
This example indicates that passing to the global problem requires an
additional observation beyond the local criterion.

Motivated by this  local-global distinction in \(\mathbb R^3\),
we study  double Hilbert transforms along polynomial surfaces
on  \(\mathbb H^1\). In particular, we investigate how
the \(x\)-dependent central term arising from the Heisenberg group law changes the
Euclidean criterion for global \(L^p\)-boundedness.

To do this, we identify \(\mathbb H^1\) with \(\mathbb R^2\times\mathbb R\) and use
the group law
\[
    (x,x_3)\cdot(y,y_3)
    =
    \bigl(x+y,x_3+y_3+2\langle x,Jy\rangle\bigr),
    \qquad x,y\in\mathbb R^2,
\]
where $J$ is the skew-symmetric matrix defined by
\begin{equation*}
    J=\begin{pmatrix}
        0 &1\\-1&0
    \end{pmatrix}.
\end{equation*}
For a polynomial \(P(t)=P(t_1,t_2)\) and a region
\(\Omega\subset\mathbb R^2\), define
\begin{align}\label{hdht}
    \mathcal H^{P}_{\Omega}f(x,x_3)
    =
    \operatorname{p.v.}\int_{\Omega}
    f\bigl(x-t,x_3-P(t)-2\langle x,Jt\rangle\bigr)
    \frac{dt_1}{t_1}\frac{dt_2}{t_2}.
\end{align}

We begin by noting the following contrast. For the Euclidean operator \(\mathcal E_{[-1,1]^2}^{P}\), \(L^p\)-boundedness
is characterized by parity conditions on the exponents of \(P\)
\cite{MR1740686}. By contrast, the Heisenberg operator
\(\mathcal H_{[-1,1]^2}^{P}\) is bounded on \(L^2(\mathbb H^1)\) for every
polynomial \(P\), without any parity restriction on its exponents
\cite{MR4127882}.

\begin{theorem}[Vitturi--Wright]\label{thm:VW-local}
Let \(P=P(t_1,t_2)\) be a real polynomial. For
\(0<a<b<\infty\) and \(0<c<d<\infty\), set
\[
    R_{a,b,c,d}
    :=
    \{(t_1,t_2): a\le |t_1|\le b,\ c\le |t_2|\le d\}.
\]
Then the rectangularly truncated double Hilbert transform
\[
    \mathcal H^P_{R_{a,b,c,d}} f(x,x_3)
    =
    \int_{R_{a,b,c,d}}
    f\bigl(x-t,x_3-P(t)-2\langle x,Jt\rangle\bigr)
    \frac{dt_1}{t_1}\frac{dt_2}{t_2}
\]
is bounded on \(L^2(\mathbb H^1)\). More generally, the same
conclusion holds when \(P\) is real analytic near the origin,
provided that \(b\) and \(d\) are sufficiently small.
Furthermore the bounds can be taken to be independent
of the truncation \(R_{a,b,c,d}\).
\end{theorem}

We understand the uniformity in the last sentence of
Theorem~\ref{thm:VW-local} to be with respect to \(a\) and \(c\),
with \(b\) and \(d\) fixed.
Indeed, the bounds cannot in general be taken to be independent
of \(b\) and \(d\). For instance, in our notation, if
\(P(t_1,t_2)=t_1^3t_2^3\), then
\[
    \|\mathcal H^P_{R_{1,B,1,B}}\|_{L^2\to L^2}
    \longrightarrow\infty
    \qquad\text{as } B\to\infty.
\]
See the proof of necessity in Section~\ref{mainncs},
in particular Subsection~\ref{NV}.

We now turn to our results for the global problem on \(\mathbb H^1\) and
introduce the notation needed to formulate them. Given an arbitrary finite exponent set \(\Lambda\subset\mathbb N_0^2\), let
\[
    P_\Lambda(t)
    =
    \sum_{m\in\Lambda}c_m t_1^{m_1}t_2^{m_2},
    \qquad
    t=(t_1,t_2),
\]
where \(c_m\neq0\) if and
only if \(m\in\Lambda\). Throughout we assume \[ P_\Lambda(0,0)=0, \qquad \nabla P_\Lambda(0,0)=0, \]
or equivalently, \[ (0,0),(1,0),(0,1)\notin\Lambda. \]
 For \(P_\Lambda\) as above, we write
\[
    \mathcal H^{P_\Lambda}
    :=
    \mathcal H^{P_\Lambda}_{\mathbb R^2}
\]
for the global operator.
We call a point \(m=(m_1,m_2)\in\mathbb N_0^2\) odd if both \(m_1\) and
\(m_2\) are odd.  Motivated by the additional point \((1,1)\) arising
from the Heisenberg group law, we define the Heisenberg Newton polygon by
\begin{align}\label{HNP}
    N_{\mathbb H}(\Lambda)
    :=
    \operatorname{conv}\bigl(\Lambda\cup\{(1,1)\}\bigr).
\end{align}
Here, a convex hull of a finite nonempty subset $X\subset\R^2$ is the set of all intermediate points between any elements in $X$:
\begin{align*}
\operatorname{conv}(X)&:=\left\{\sum_{i=1}^k\theta_ip_i: k\in\N, p_i\in X,  0\leq\theta_i\leq1,\ \text{and}\ \sum_{i=1}^k\theta_i=1\right\}.
\end{align*}

Our first main result characterizes the \(L^p\)-boundedness of $\mathcal H^{P_\Lambda}$.  The
criterion is formulated in terms of \(N_{\mathbb H}(\Lambda)\). In particular, unlike the \(L^2\)-boundedness of
\(\mathcal H^P_{R_{a,b,c,d}}\) considered in Theorem~\ref{thm:VW-local}, the
boundedness of the global operator $ \mathcal H^{P_\Lambda}$ depends on the polynomial \(P_\Lambda\).

\begin{mainthm}\label{thm:A}
Let \(1<p<\infty\).  There is a constant $C_{P_{\Lambda}}$ such that
\[
  \|\mathcal H^{P_\Lambda}\|_{L^p(\mathbb{H}^1)\rightarrow L^p(\mathbb{H}^1)}\leq C_{P_{\Lambda}}
\]
 if and only if
the following two conditions hold:
\begin{enumerate}
    \item[(1)] the Heisenberg Newton polygon \(N_{\mathbb H}(\Lambda)\)
    has no odd vertex other than possibly \((1,1)\);

    \item[(2)] if an extended non-diagonal edge of
    \(N_{\mathbb H}(\Lambda)\) passes through the origin, then every
    point of \(\Lambda\) lying on that edge has at least one even
    coordinate.
\end{enumerate}
Here $C_{P_{\Lambda}}$ may depend on the coefficients of $P_{\Lambda}$.
\end{mainthm}

\begin{remark}
	We impose the harmless normalization
\(P_\Lambda(0,0)=0\) and \(\nabla P_\Lambda(0,0)=0\).  This entails no
loss of generality, since constant and linear terms in \(P_\Lambda\) can be
absorbed by translations and shears in the Heisenberg coordinates, which
preserve \(L^p\)-boundedness.
\end{remark}

\begin{remark}
In both the Heisenberg and Euclidean settings(\eqref{edht} and \eqref{hdht}), the \(L^p\)-boundedness
criterion for the global double Hilbert transform depends only on the
exponent set \(\Lambda\) and is independent of the values of the nonzero
coefficients.(See Theorem~\ref{thm:A} and \cite{MR2451738}.)
For the triple Hilbert transform on \(\mathbb R^4\), however, the
\(L^2\)-boundedness criterion of Carbery, Wainger, and Wright
\cite[Theorem~1.2]{MR2554163} involves both the geometry of the Newton
polyhedron and the coefficients of the polynomial.
\end{remark}

Thus, for \(\mathcal H^P_{R_{a,b,c,d}}\), the Heisenberg group law eliminates
the fixed-phase parity obstruction. But, for the global operator
\(\mathcal H^{P_\Lambda}\), the polynomial
\(P_\Lambda\) can produce the obstructions in Theorem \ref{thm:A}. We explain the role of the commutator in the next section.

For the maximal analogue,
we show that coefficient-uniform \(L^p\) bounds hold without any parity
restriction on the exponent set.  Define
\begin{align}\label{maxass}
    \mathfrak M^{P}f(x,x_3)
    :=
    \sup_{r_1,r_2>0}
    \frac{1}{4r_1r_2}
    \int_{|t_1|<r_1}\int_{|t_2|<r_2}
    \left|
    f\bigl(x-t,x_3-P(t)-2\langle x,Jt\rangle\bigr)
    \right|\,dt_2dt_1 .
\end{align}

For the coefficient-uniform statements, write
$\mathcal P(\Lambda)=\{\sum_{\mathbf m\in\Lambda}c_{\mathbf m}t^{\mathbf m}:
 c_{\mathbf m}\in\mathbb R\}$. Here $\Lambda$ is a fixed finite set containing the exponent set of each polynomial in the class, and some of these coefficients may be zero.

\begin{mainthm}\label{thm:B}
Let \(1<p\leq\infty\), and let
\(\Lambda\subset\mathbb N_0^2\) be finite.  Then
\[
    \sup_{P\in\mathcal P(\Lambda)}
    \|\mathfrak M^{P}\|_
    {L^p(\mathbb H^1)\to L^p(\mathbb H^1)}
    \leq C_{\Lambda}.
\]
Here the constant $C_{\Lambda}$ is independent of coefficients of any polynomial $P\in\cP(\Lambda)$.
\end{mainthm}
Vitturi and Wright \cite{MR4127882} characterized the coefficient-uniform
\(L^2(\mathbb H^1)\) boundedness of \(\mathcal H^{P_\Lambda}\).
Applying Theorem~\ref{thm:B}, we extend their result to the full
range \(1<p<\infty\), obtaining the following corollary.

\begin{corollary}\label{cor:C}
Let \(1<p<\infty\), and let
\(\Lambda\subset\mathbb N_0^2\) be finite.  Then, there exists a constant $C_{\Lambda}$ such that
\[
    \sup_{P\in\mathcal P(\Lambda)}
    \|\mathcal H^{P}\|_{L^p(\mathbb H^1)\to L^p(\mathbb H^1)}
    <C_{\Lambda}
\]
if and only if every point of \(\Lambda\) has at least one even
coordinate. Here $C_{\Lambda}$ is independent of coefficients of $P\in\cP(\Lambda)$.
\end{corollary}
\begin{remark}
To prove the bounds in Theorem~\ref{thm:B} and Corollary~\ref{cor:C},
it suffices to consider polynomials
\(P(t)=\sum_{\mathbf m\in\Lambda}c_{\mathbf m}t^{\mathbf m}\)
with \(c_{\mathbf m}\ne 0\) for every \(\mathbf m\in\Lambda\).
Indeed, if some coefficients vanish, we replace \(\Lambda\) by
\(\{\mathbf m\in\Lambda : c_{\mathbf m}\ne 0\}\).
Since \(\Lambda\) has only finitely many subsets, taking the maximum
of the coefficient-independent bounds over the possible supports
gives a uniform bound for all \(P\in\mathcal P(\Lambda)\).
\end{remark}

In the Euclidean setting, Ricci and Stein
\cite{MR1182643} developed a theory of
multi-parameter singular integrals and maximal
functions. Cho, Hong, Kim, and Yang
\cite{MR2490209} further investigated the
$L^p$-boundedness of such operators along flat hypersurfaces.

In the variable-coefficient setting, Stein and
Street \cite{MR2880220} established $L^p$ bounds
for multi-parameter maximal operators associated
with real-analytic families of maps, with the
integration parameters restricted to a
neighborhood of the origin. The significance of Theorem~\ref{thm:B} is that, by restricting attention to
the form \eqref{maxass}, it requires no local assumptions
and establishes bounds that are uniform in the coefficients of
\(P_\Lambda\), with constants depending only on \(p\) and the exponent set
\(\Lambda\).

The continuous theory of Hilbert transforms and singular Radon transforms
developed in parallel with the study of their discrete analogues.   One motivation
for studying the double Hilbert transform in the global setting is to
understand its discrete analogue on the integer Heisenberg group. For
a polynomial $P$ taking integer values on $\mathbb Z^2$, this operator
is given by
\[
    \mathcal H_{\mathrm{disc}}^P f(x_1,x_2,x_3)
    =
    \sum_{(t_1,t_2)\in(\mathbb Z\setminus\{0\})^2}
    \frac{
        f\bigl(x_1-t_1,x_2-t_2,
        x_3-2(x_1t_2-x_2t_1)-P(t_1,t_2)\bigr)
    }{t_1t_2}.
\]
 Since the summation is taken over all pairs of nonzero integers, it is natural to consider the continuous operator with integration over all of $\mathbb R^2$, rather than restricting the integral to a neighborhood of the origin.
In a subsequent paper, we plan to investigate the $\ell^p(\mathbb Z^3)$
boundedness of this operator in the spirit of the multi-parameter circle
method developed in
\cite{KimSong2026,HejnaEtAl2026}.

\section{Comparison with earlier results}

We compare Theorem~\ref{thm:A} with earlier local and global results.
We first compare the global operator
\(\mathcal H_{\mathbb R^2}^{P}\) with the corresponding Heisenberg
operator $\mathcal H_{[-1,1]^2}^{P} $ in Theorem \ref{thm:VW-local}.  This
comparison shows how the Heisenberg commutator enters the estimates
and why the reduction for boundedly supported kernels does not extend
directly to the global operator.

\subsection{The role of the Heisenberg commutator}

The Heisenberg group \(\mathbb H^1\) considered here has the
left-invariant vector fields
\[
    X
    =
    \frac{\partial}{\partial x_1}
    -
    2x_2\frac{\partial}{\partial x_3},
    \qquad
    Y
    =
    \frac{\partial}{\partial x_2}
    +
    2x_1\frac{\partial}{\partial x_3},
    \qquad
    T
    =
    4\frac{\partial}{\partial x_3}.
\]
These vector fields satisfy
\[
    [X,Y]=T,
\]
where \(T=4\partial_{x_3}\). This differs from the Euclidean case, where the
corresponding translation fields
\(\partial_{x_1}\) and \(\partial_{x_2}\) commute.

In the work of Stein--Street, this commutator structure plays a role in the geometric
conditions for \(L^p\)-boundedness of \eqref{gms}. 
Their algebraic condition requires non-pure fields to be controlled by iterated commutators of pure fields, uniformly over the multi-parameter scales. For instance, for $(s,t,P(s,t))$ with no linear terms in $P$, the pure fields $X$ and $Y$ have formal degrees $(1,0)$ and $(0,1)$, respectively.
Their commutator $[X,Y]=T$ has formal degree $(1,1)$, which is coordinatewise no greater than the formal degree of any non-pure central field.
This explains why the noncommutativity of the Heisenberg group plays a role in the algebraic condition. For further discussion
of this Heisenberg example, see Proposition~9.7 of
Stein--Street \cite{MR2784671}, Section~3 of Vitturi--Wright
\cite{MR4127882}, and Section~4 of Zhang \cite{MR4491441}.

The same commutator accounts for the additional point
\((1,1)\) in the Heisenberg Newton polygon introduced in our main result.
For the family defining \(\mathcal H^{P_\Lambda}\), write
\[
    \gamma_{t_1,t_2}(x_1,x_2,x_3)
    =
    \bigl(
        x_1-t_1,\,
        x_2-t_2,\,
        x_3-P_\Lambda(t_1,t_2)
        -2(x_1t_2-x_2t_1)
    \bigr).
\]
Under the normalization \(\nabla P_\Lambda(0,0)=0\), the vector fields
associated with differentiation in the \(t_1\)- and \(t_2\)-parameters at
\((t_1,t_2)=(0,0)\) are \(-X\) and \(-Y\), respectively.  Let
\[
    \Phi_{t_1}^X(x_1,x_2,x_3)
    =
    (x_1-t_1,x_2,x_3+2t_1x_2),
\]
and
\[
    \Phi_{t_2}^Y(x_1,x_2,x_3)
    =
    (x_1,x_2-t_2,x_3-2t_2x_1).
\]
A direct computation gives
\[
    \Phi_{-t_2}^Y\circ\Phi_{-t_1}^X\circ
    \Phi_{t_2}^Y\circ\Phi_{t_1}^X(x_1,x_2,x_3)
    =
    (x_1,x_2,x_3+4t_1t_2).
\]
Thus the commutator of the two flows translates the third coordinate by
\(4t_1t_2\), in accordance with \([X,Y]=T\).
A term with the same exponent appears after conjugation by a diffeomorphism.
Define
\[
    \Phi(x_1,x_2,x_3) = (x_1, x_2, x_3 + 2x_1x_2),
    \qquad
    Uf = f \circ \Phi.
\]
The map $U$ is an $L^p$-isometry, and the conjugated operator $U^{-1} \mathcal H^{P_\Lambda} U f(x_1,x_2,x_3)$ is given by
\begin{align}\label{itc}
    \operatorname{p.v.} \int_{\mathbb R^2}
    f\bigl(
        x_1-t_1,\,
        x_2-t_2,\,
        x_3-P_\Lambda(t_1,t_2)-4x_1t_2+2t_1t_2
    \bigr)
    \frac{dt_1}{t_1}\frac{dt_2}{t_2}.
\end{align}
Thus, after this change of variables, the Heisenberg group term $-2(x_1t_2-x_2t_1)$ produces the mixed term $2t_1t_2$, regardless of whether $P_\Lambda$ contains a $t_1t_2$-monomial. 
This accounts for the point $(1,1)$ in the definition of the Heisenberg Newton polygon.

For the local Heisenberg operator, \((1,1)\) controls the higher mixed exponents.
Indeed, every mixed monomial
\(t_1^at_2^b\), with \(a,b\geq 1\), acts in the $x_3$ direction
and satisfies
\[
    |t_1|^a|t_2|^b
    \leq
    R^{a+b-2}|t_1t_2|
    \qquad
    \text{whenever } |t_1|,|t_2|\leq R.
\]
Thus the term $t_1t_2$ controls all higher mixed
monomials at sufficiently small scales. The following local
characterization is due to
Carbery, Wainger, and Wright \cite{MR1740686}.

\begin{theorem}
Let \(P_\Lambda\) be as in Theorem~\ref{thm:A}.  Define the Newton
diagram of \(P_\Lambda\) by
\[
    \mathcal N(\Lambda)
    :=
    \operatorname{conv}
    \left(
        \bigcup_{\mathbf m\in\Lambda}
        \bigl(\mathbf m+\mathbb R_+^2\bigr)
    \right).
\]
Then, for every \(1<p<\infty\), the operator
\(\mathcal E_{[-1,1]^2}^{P_\Lambda}\) is bounded on
\(L^p(\mathbb R^3)\) if and only if every corner point of
\(\mathcal N(\Lambda)\) has at least one even coordinate.
\end{theorem}

This Newton diagram differs from the Heisenberg
Newton polygon in \eqref{HNP}. The set \(\mathcal N(\Lambda)\) is the
unbounded upper set obtained by adjoining the positive quadrant to each
exponent, and its relevant points are the corners of its lower boundary.
The appearance of only these corner points in the
Carbery--Wainger--Wright criterion reflects the local dominance of lower
exponents.  For the local operator
\(\mathcal H_{[-1,1]^2}^{P_\Lambda}\), the additional exponent \((1,1)\)
generated by the commutator controls the higher mixed exponents. This explains why their parity does not enter the $L^p$ estimate.
For the global operator \(\mathcal H^{P_\Lambda}\), however, the
additional exponent \((1,1)\) arising from the Heisenberg term
\(-2\langle x,Jt\rangle\) need not remain dominant.  One must instead
compare this \(x\)-dependent term with the monomials of \(P_\Lambda\)
over all anisotropic scales. Theorem~\ref{thm:A} gives the necessary
and sufficient condition for the \(L^p\)-boundedness of
\(\mathcal H^{P_\Lambda}\) in terms of this comparison.

\subsection{Euclidean and Heisenberg global criteria}

We next compare $\mathcal H^P$ in \eqref{hdht} with the Euclidean operator
$\mathcal E_{\mathbb R^2}^P$ in \eqref{edht}. Write
\(
    \mathcal E^P:=\mathcal E_{\mathbb R^2}^P
\)
for the global Euclidean operator. Patel
\cite{MR2451738} characterized the \(L^p\)-boundedness of
\(\mathcal E^P\).
We state the result in our notation.

\begin{theorem}[Patel]\label{thm:Patel}
Let
\[
    P_\Lambda(s,t)
    =
    \sum_{(m,n)\in\Lambda}
    c_{m,n}s^mt^n
\]
be a real polynomial satisfying \(P_\Lambda(0,0)=0\) and
\(\nabla P_\Lambda(0,0)=0\), and let
\[
    N(\Lambda)
    :=
    \operatorname{conv}(\Lambda).
\]
Then
\[
    \mathcal E^{P_\Lambda}
    :
    L^p(\mathbb R^3)\to L^p(\mathbb R^3),
    \qquad 1<p<\infty,
\]
is bounded if and only if the following two conditions hold:
\begin{enumerate}
    \item every vertex of \(N(\Lambda)\) has at least one even coordinate;

    \item if an extended edge of \(N(\Lambda)\) passes through the origin,
    then every point of \(\Lambda\) lying on that edge has at least one even
    coordinate.
\end{enumerate}
\end{theorem}

Theorem~\ref{thm:A} differs from this criterion in two respects.
The Euclidean criterion is formulated using
\[
    N(\Lambda)=\operatorname{conv}(\Lambda),
\]
whereas the Heisenberg criterion uses
\[
    N_{\mathbb H}(\Lambda)
    =
    \operatorname{conv}\bigl(\Lambda\cup\{(1,1)\}\bigr).
\]
In contrast to Theorem~\ref{thm:Patel}, the vertex condition in Theorem~\ref{thm:A} allows the odd point $(1,1)$. A second distinction concerns condition~(2): in Theorem~\ref{thm:Patel}, this condition is imposed on every extended edge of \( N(\Lambda)\) passing through the origin, whereas condition~(2) in Theorem~\ref{thm:A} applies only to the non-diagonal edges of \(N_{\mathbb H}(\Lambda)\).
The following two examples illustrate these differences.

\subsubsection{The monomial \(P(s,t)=Cst\)}

Consider the monomial $P(s,t)=Cst$, where $C\neq0$.
Here, both coordinates of $(1,1)$ are odd integers.
For the Euclidean operator, $(1,1)$ is an odd vertex of $N(\Lambda)$,
so condition~(1) of Theorem~\ref{thm:Patel} fails and $\mathcal E^P$ is
$L^p$-unbounded.
In the Heisenberg setting, however, $(1,1)$ does not cause $L^p$-unboundedness.
Indeed, $(1,1)$ is explicitly excluded from the vertex condition in Theorem~\ref{thm:A}, so $\mathcal H^P$ remains $L^p$-bounded.

As shown in \eqref{itc}, the Heisenberg group law introduces the
$(1,1)$-term $2t_1t_2$, regardless of $P_\Lambda$.
To compare the resulting $L^p$ estimates, consider the monomial
$P(s,t)=3st$. Omit the translation in $x_2$ and work on the
$(x_1,x_3)$-plane in \eqref{itc}.
The resulting Euclidean operator and the Heisenberg operator take the form
\begin{align*}
    \mathcal E_0f(x_1,x_3)
    &=
    \operatorname{p.v.}\int_{\mathbb R}
    \left(
        \operatorname{p.v.}\int_{\mathbb R}
        f(x_1-t_1,x_3-3t_1t_2)\,\frac{dt_2}{t_2}
    \right)\frac{dt_1}{t_1},\\
    \mathcal H_0f(x_1,x_3)
    &=
    \operatorname{p.v.}\int_{\mathbb R}
    \left(
        \operatorname{p.v.}\int_{\mathbb R}
        f\bigl(x_1-t_1,x_3-(4x_1+t_1)t_2\bigr)\,\frac{dt_2}{t_2}
    \right)\frac{dt_1}{t_1}.
\end{align*}
Let \(H_3\) denote the Hilbert transform in the variable $x_3$ and set
\(g=H_3f\). Integrating first in \(t_2\), up to harmless signs and
normalizing constants, gives
\[
    \mathcal E_0f(x_1,x_3)
    =
    \int_{\mathbb R}
    g(x_1-t_1,x_3)\frac{dt_1}{|t_1|}.
\]
Indeed, for the Euclidean operator $\mathcal E_0$, the inner integral produces the factor $\operatorname{sgn}(t_1)$, which combines with $1/t_1$ to yield the noncancelling kernel $1/|t_1|$. The outer integral therefore has no cancellation, and $\mathcal E_0$
is unbounded on $L^p$.

For the sheared Heisenberg operator $\mathcal H_0$, the corresponding calculation gives
\[
    \mathcal H_0f(x_1,x_3)
    =
    \operatorname{p.v.}\int_{\mathbb R}
    g(x_1-t_1,x_3)\operatorname{sgn}(4x_1+t_1)\,\frac{dt_1}{t_1},
\]
where $g = H_3 f$ denotes the partial Hilbert transform in the $x_3$-variable. 
Under the change of variables $y = x_1 - t_1$, this becomes
\[
    \mathcal H_0f(x_1,x_3)
    =
    \operatorname{p.v.}\int_{\mathbb R}
    \frac{\operatorname{sgn}(5x_1-y)}{x_1-y}\,g(y,x_3)\,dy.
\]
The sign changes at $y = 5x_1$, away from the singularity
$y = x_1$ when $x_1 \neq 0$. For $x_1 > 0$, write $\mathcal H_0$ as
\[
    \mathcal H_0f(x_1,x_3)
    =
    \operatorname{p.v.}\int_{\mathbb R}
    \frac{g(y,x_3)}{x_1-y}\,dy
    -
    2\int_{5x_1}^{\infty}
    \frac{g(y,x_3)}{x_1-y}\,dy.
\]
The first term is the Hilbert transform of $g$ in the first variable.
Since $|x_1 - y| \sim y$ for $y > 5x_1$, the absolute value of the
second term is bounded by a constant multiple of
\[
    \int_{5x_1}^{\infty} \frac{|g(y,x_3)|}{y}\,dy,
\]
which is a rescaled one-sided Hardy operator bounded on $L^p(\mathbb R_+)$ for all $1 < p < \infty$. An analogous decomposition over $(-\infty, 5x_1)$ holds for $x_1 < 0$. Since $g = H_3 f$ and $H_3$ is bounded on $L^p$, the reduced Heisenberg operator $\mathcal H_0$ is $L^p$-bounded.
The inner sign change removes the principal value cancellation in
$\mathcal E_0$. For $\mathcal H_0$, the group law separates the sign
change from the singularity, and the bound for $\mathcal H_0$ follows from
$L^p$ estimates for the Hilbert transform and one-sided Hardy operators.
This explains the different roles of $(1,1)$ in
Theorem~\ref{thm:Patel} and Theorem~\ref{thm:A}. 

\begin{remark}
The preceding calculation is related to the ``Hilbert integral
reduction'' in Section~4.1 of Vitturi and Wright \cite{MR4127882}. 
\end{remark}

\subsubsection{The polynomial
\(P(s,t)=s^2t^2+s^3t^3+s^4t^4\)}
The Heisenberg term $2(x_1t-x_2s)$ affects the global criterion not
only at $(1,1)$ but also at higher diagonal exponents.
Consider
\[
    P(s,t)=s^2t^2+s^3t^3+s^4t^4.
\]
Patel's criterion gives $L^p$-unboundedness for the Euclidean
operator: the diagonal edge lies on a line through the origin and
contains the odd point $(3,3)$.

For the Heisenberg operator, adjoining $(1,1)$ gives
\[
    N_{\mathbb H}(\Lambda)=[(1,1),(4,4)].
\]
The only odd vertex is $(1,1)$, and there is no non-diagonal edge.
Thus the sufficient conditions of Theorem~\ref{thm:A} hold.

\paragraph{\textbf{Notation}}

For scalars $\alpha$ and $\beta$, we write $\alpha\lesssim\beta$ if
$\alpha\leq C\beta$ for some constant $C>0$ independent of $\alpha$ and
$\beta$. The constant $C$ may vary from line to line and, unless otherwise
specified, depends only on fixed parameters in the given context, such as
$p$ and the dimension $d$. We write $\alpha\sim\beta$ if both
$\alpha\lesssim\beta$ and $\beta\lesssim\alpha$ hold.

We use smooth, nonnegative cutoff functions $\psi$ and $\chi$ on
$\mathbb R^d$, where the dimension $d$ is determined by the context,
with the following properties:
\begin{itemize}
\item $\psi(\xi)$ is supported in
$\left\{\xi\in\mathbb{R}^{d}:|\xi|\leq 2\right\}$ and satisfies
$\psi(\xi)=1$ for $|\xi|\leq 1$;
\item $\chi(\xi)=\psi(\xi)-\psi(2\xi)$ is supported in
$\left\{\xi\in\mathbb{R}^{d}:\frac12\leq|\xi|\leq 2\right\}$.
\end{itemize}
When the precise choice is immaterial, we allow harmless modifications of
these cutoff functions from line to line. We use $\widetilde\psi$ and
$\widetilde\chi$ to denote smooth cutoff functions with supports similar
to those of $\psi$ and $\chi$, respectively.

{\color{black}
\makeatletter
\let\bodytagform\tagform@
\def\tagform@#1{\textcolor{blue}{\bodytagform{#1}}}
\makeatother
For the dyadic decomposition, choose an even, nonnegative function
$\chi\in C_c^\infty(\mathbb R\setminus\{0\})$ such that
$\operatorname{supp}\chi\subseteq\{1/2\leq|s|\leq2\}$ and
$\sum_{j\in\mathbb Z}\chi(2^{-j}s)=1$ for every $s\neq0$.
For $a\in\mathbb R$, define
\begin{align}\label{PU}
    \chi_a(s)=\chi(2^{-a}s)
    \qquad \text{and} \qquad
    \widetilde\chi_a=\sum_{r=-c_1}^{c_2}\chi_{a+r}.
\end{align}
Here $c_1,c_2$ are sufficiently large fixed nonnegative integers,
independent of all scale indices. The enlargement is chosen so that
$\widetilde\chi_a$ equals one on the fixed enlargements of
$\operatorname{supp}\chi_a$ used below.
In particular, $\widetilde\chi_a\chi_a=\chi_a$.

Define the corresponding low-frequency cutoff by $\psi(0)=1$ and,
for $s\neq0$,
\begin{equation}\label{local-decomp}
    \psi(s)
    =\sum_{r=0}^{\infty}\chi(2^rs)
    =\sum_{\ell=-\infty}^{0}\chi_\ell(s).
\end{equation}
Then $\psi$ is smooth, equals $1$ on $[-1,1]$, and is supported
in $[-2,2]$.

Finally, we denote Euclidean convolution by $\ast$ and Heisenberg
right convolution by $*_{\bH}$. Thus,
\begin{equation}\label{defconvolution}
    (f\ast g)(x,x_{d+1})
    =\int f(x-y,x_{d+1}-y_{d+1})g(y,y_{d+1})\,dy\,dy_{d+1}.
\end{equation}
}

\begin{remark}
We use the right convolution convention
\[
 (f*_{\bH}g)(u)=\int_{\bH^1}f(v)g(uv^{-1})\,dv.
\]
The corresponding left convolution convention gives equivalent
boundedness statements. Indeed, if
$$ \mathcal H^{P,L}_\Omega f(x,x_3)
    =
    \operatorname{p.v.}\int_\Omega
    f\bigl((t,P(t))^{-1}\cdot(x,x_3)\bigr)
    \frac{dt_1}{t_1}\frac{dt_2}{t_2},$$
and \(S f(x,x_3)=f(x,-x_3)\), then $\mathcal H^{P,L}_\Omega
    =
    S\,\mathcal H^{-P}_\Omega\,S .$
Thus \(\mathcal H^{P,L}_\Omega\) has the same \(L^p\) operator norm as
\(\mathcal H^{-P}_\Omega\).  Since replacing \(P\) by \(-P\) does not change
the exponent set, the Heisenberg Newton polygon, or the parity conditions, the
left--right convention has no effect on our results.
\end{remark}

\section{Group Fourier transform and preliminaries}\label{sec:GFT-decomposition}

For each $\lambda\in \R$, the Schr\"odinger representation $R^{\lambda}$
of $\bH^1$ assigns to each element of $\bH^1$ a unitary operator on
$L^2(\R)$ by
\begin{equation*}
    \left[R^{\lambda}(p,q,t)\phi\right](x)=e^{2\pi i\lambda[qx+pq/2+t/4]}\phi(x+p),
\end{equation*}
for $\phi\in L^2(\R)$ and $(p,q,t)\in\bH^1$. Define the group Fourier transform of $f\in L^1(\mathbb H^1)\cap L^2(\mathbb H^1)$ by
\begin{align}\label{GFT}
\begin{split}
    \left[\widehat f(\lambda)\phi\right](x)
    &=\int_{\bH^1}\left[R^{\lambda}(-p,-q,-t)\phi\right](x)f(p,q,t)dpdqdt
    \\
    &=
    \int_{\mathbb R}\int_{\mathbb R^2}
    e^{-2\pi i\lambda(qx-pq/2+t/4)}
    \phi(x-p)f(p,q,t)dpdqdt.
    \end{split}
\end{align}
After the change of variables $y=x-p$, this becomes
\begin{align}\label{GFTF}
    \left[\widehat f(\lambda)\phi\right](x)
    =
    \int_{\mathbb R}
    \mathcal F^{2,3}f
    \left(
        x-y,
        \frac{\lambda(x+y)}{2},
        \frac{\lambda}{4}
    \right)
    \phi(y)\,dy,
\end{align}
where \(\mathcal F^{2,3}\) denotes the Euclidean Fourier transform in the
second and third variables. Also, for \(f,g\in L^1(\mathbb H^1)\), we have
\begin{align*}
    \left[\widehat{f*_{\mathbb H}g}(\lambda)\phi\right](x)
    =
    \left[\widehat f(\lambda)\left(\widehat g(\lambda)\phi\right)\right](x).
\end{align*}

For almost every $\lambda\neq0$, the operator $\widehat f(\lambda)$
is Hilbert--Schmidt, and the Plancherel formula gives
\[
    \|f\|_{L^2(\mathbb H^1)}^2
    =
    c\int_{\mathbb R}
    \|\widehat f(\lambda)\|_{HS}^2|\lambda|\,d\lambda,
\]
with \(c=1/4\) for the displayed representation and Lebesgue Haar measure.  We shall use the following consequence for
convolution operators.

\begin{proposition}\label{H2}
For $f\in\mathcal S(\mathbb H^1)$ and the group Fourier transform
defined in \eqref{GFT}, the following Fourier inversion formula holds:
\begin{equation}\label{FIF}
    f(p,q,t)=\frac14\int_{\R} \operatorname{tra}\left(\widehat{f}(\lambda)\cdot R^{\lambda}(p,q,t)\right)|\lambda|d\lambda,
\end{equation}
where $\operatorname{tra}(T)$ denotes the trace of the operator $T$.

Moreover, let \(G\) be the convolution operator defined by \(Gf=k*_{\mathbb H}f\) on
\(L^2(\mathbb H^1)\). Then
\[
    \widehat{Gf}(\lambda)
    =
    \widehat k(\lambda)\widehat f(\lambda),
\]
and
\begin{align}\label{GFTOPNORM}
	\|G\|_{L^2(\mathbb H^1)\to L^2(\mathbb H^1)}
    \simeq
    \operatorname*{ess\,sup}_{\lambda\in\mathbb R}
    \|\widehat k(\lambda)\|_{L^2(\mathbb R)\to L^2(\mathbb R)} .
\end{align}
\end{proposition}
For the Fourier inversion formula \eqref{FIF}, see Theorem~1.3.2 of
\cite{MR1633042}. The estimate \eqref{GFTOPNORM} follows from
Plancherel and the convolution identity; see \cite{MR1744778} and
\cite{MR1232192}.

\subsection{Littlewood--Paley theory on the Heisenberg group}

For \(i\in\{1,2,3\}\) and \(x=(x_1,x_2,x_3)\), let \(\widetilde x^i\)
denote the vector obtained by deleting the \(i\)-th coordinate of \(x\).
Put $\kappa_1=\kappa_2=1$ and $\kappa_3=4$.
For $j\in\R$, define 
\begin{align}\label{fdec}
    \mathcal L^i_j f
    :=
    L^i_j*_{\mathbb H}f
    \quad \text{where }
    L^i_j(x_1,x_2,x_3)
    =
    \mathcal F^{-1}[\chi_j(\kappa_i\,\cdot)](x_i)\delta(\widetilde x^i),
    \quad \text{for } i=1,2,3.
\end{align}
Here $\cF$ denotes the Fourier transform in $x_i$ and
\(\delta\) is the Dirac measure in the remaining two variables.
Define the \(\mathcal R^1_j\)-pieces by
\begin{align}\label{Rdec}
    \mathcal R^1_j f
    :=
    R^1_j*_{\mathbb H}f,
    \quad\text{where }
    R^1_j(x_1,x_2,x_3)
    =
    \left(\mathcal F^{2,3}\right)^{-1}
    \left[
        \chi_j\left(\frac{\xi_2}{4\xi_3}\right)
    \right](x_2,x_3)\delta(x_1).
\end{align}
The factors $4$ are fixed so that, under \eqref{GFTF}, the cutoff
arguments for $\cL^3_j$ and $\cR^1_j$ are exactly $\lambda$ and $x$, respectively.

Define enlargements of $\cL^i_j$ and $\cR^1_j$ by
\begin{align}\label{modi-LP}
   \begin{split}
     \widetilde{\mathcal L}^i_jf:=\widetilde{L}^i_j*_{\mathbb H}f,
    \quad\text{where }
    \widetilde{L}^i_j(x_1,x_2,x_3)
    =
    \mathcal F^{-1}[\widetilde{\chi}_j(\kappa_i\,\cdot)](x_i)\delta(\widetilde x^i)
    \quad\text{for } i=1,2,3,
    \\
    \widetilde{\mathcal R}^1_j f
    :=
    \widetilde{R}^1_j*_{\mathbb H}f,
    \quad\text{where }
    \widetilde{R}^1_j(x_1,x_2,x_3)
    =
    \left(\mathcal F^{2,3}\right)^{-1}
    \left[
        \widetilde{\chi}_j\left(\frac{\xi_2}{4\xi_3}\right)
    \right](x_2,x_3)\delta(x_1).
   \end{split} 
\end{align}
Here $\widetilde\chi_j=\sum_{r=-c_1}^{c_2}\chi_{j+r}$
is the enlarged cutoff in \eqref{PU}. Thus $\widetilde{\cL}^i_j$ and
$\widetilde{\cR}^1_j$ are enlarged Littlewood--Paley pieces.

Define the low- and high-frequency parts of $\cL^i_j$ and $\cR^1_j$ by
\begin{align}\label{flgdec}
\begin{split}
    \mathcal L^{i,\mathrm{lo}}_j
    &:=
    \sum_{\ell=0}^{\infty}\mathcal L^i_{j-\ell}
    \quad \text{and} \quad 
    \mathcal L^{i,\mathrm{hi}}_j
    :=
    I-\mathcal L^{i,\mathrm{lo}}_j
    \quad\text{for } i=1,2,3,\\
    \mathcal R^{1,\mathrm{lo}}_j
    &:=
    \sum_{\ell=0}^{\infty}\mathcal R^1_{j-\ell}
    \quad \text{and} \quad 
    \mathcal R^{1,\mathrm{hi}}_j
    :=
    I-\mathcal R^{1,\mathrm{lo}}_j,
\end{split}
\end{align}
where the superscripts $\mathrm{lo}$ and $\mathrm{hi}$ denote the low- and high-frequency parts, respectively. The low-frequency part is the sum of the dyadic pieces at scales
less than or equal to $2^j$.

We use the following Littlewood--Paley estimates.
\begin{lemma}\label{lpt}
Let \(1<p<\infty\). For \(1\le\nu_1,\ldots,\nu_m\le3\), there exists
\(C_{p,m}>0\) such that, for every fixed
\(a_1,\ldots,a_m\in\mathbb R\),
\[
    \left\|
        \left(
            \sum_{k_1,\ldots,k_m\in\mathbb Z}
            \left|
                \mathcal L^{\nu_1}_{k_1+a_1}\cdots
                \mathcal L^{\nu_m}_{k_m+a_m}f
            \right|^2
        \right)^{1/2}
    \right\|_{L^p(\mathbb H^1)}
    \le
    C_{p,m}\|f\|_{L^p(\mathbb H^1)}.
\]
Moreover, 
\[
    \left\|
        \left(
            \sum_{k\in\mathbb Z}
            |\mathcal R^1_{k} f|^2
        \right)^{1/2}
    \right\|_{L^p(\mathbb H^1)}
    \le
    C_p\|f\|_{L^p(\mathbb H^1)}.
\]
The constant $C_{p,m}$ is independent of $a_1,\ldots,a_m$.
The same estimates hold for fixed enlargements in \eqref{modi-LP}, with constants also
depending on the chosen enlargements.
\end{lemma}
\begin{proof}
See Lemmas 1 and 4 in \cite{MR1924572}.
Write $a_i=\lfloor a_i\rfloor+\theta_i$, $0\leq\theta_i<1$,
and reindex $k_i+\lfloor a_i\rfloor$ as $k_i$.
The cutoffs $\chi(2^{-\theta_i}u)$ are supported in
$\{1/2\leq|u|\leq4\}$ and have uniform derivative bounds.
Repeating the proof of Lemma 1 with these cutoffs gives
the first estimate uniformly in $a_1,\ldots,a_m$.
\end{proof}

The group Fourier transforms of the Littlewood--Paley pieces are given by
\begin{align}
\begin{split}\label{LP-rep}
\left[\widehat{L^1_j}(\lambda)\phi\right](x)&=\int \cF^{-1}[\chi_j](x-y)\phi(y)dy=\cF^{-1}[\chi_j]*\phi(x),
\\
\left[\widehat{L^2_j}(\lambda)\phi\right](x)&=\chi_j(\lambda x)\phi(x)=\chi\left(\frac{\lambda x}{2^j}\right)\phi(x),
\\
\left[\widehat{L^3_j}(\lambda)\phi\right](x)&=\chi_j(\lambda)\phi(x)=\chi\left(\frac{\lambda}{2^j}\right)\phi(x),
\\
\left[\widehat{R^1_j}(\lambda)\phi\right](x)&=\chi_j\left(\frac{\lambda x}{\lambda}\right)\phi(x)=\chi\left(\frac{\lambda x}{\lambda 2^j}\right)\phi(x)=\chi\left(\frac{x}{2^j}\right)\phi(x)\text{ for } \lambda\neq0.
\end{split}
\end{align}
With the normalization in \eqref{fdec} and \eqref{Rdec}, these formulas
are exact. Under \eqref{GFTF}, the Euclidean frequency variables
$(\xi_1,\xi_2,\xi_3)$ correspond to
\begin{equation*}
\xi_1 \longleftrightarrow \xi,
\quad
\xi_2 \longleftrightarrow \lambda x,
\quad \text{and} \quad
\xi_3 \longleftrightarrow \lambda/4,
\end{equation*}
where $\xi$ denotes the Fourier frequency variable dual to the
representation variable $x$.

Consider the action of the Littlewood--Paley pieces in \eqref{LP-rep}
on convolution operators of the form
\[
\mathcal{T}f(x_1,x_2,x_3)=T*_{\bH}f(x_1,x_2,x_3)
\]
for suitable Heisenberg convolution kernels $T$. We write
$\widehat{\mathcal T}(\lambda)=\widehat T(\lambda)$.
As in \eqref{GFTF} and \eqref{GFTOPNORM}, the group Fourier transform of a convolution operator
$\mathcal{T}$ is described by
\begin{align*}
    \|\mathcal{T}\|_{L^2\rightarrow L^2}&\simeq\esssup_{\lambda\in\R} \|\widehat{T}(\lambda)\|_{L^2\rightarrow L^2},
    \\
    \left[\widehat{T}(\lambda)\phi\right](x)&=\int K(x,y,\lambda)\phi(y)dy,
    \\
    K(x,y,\lambda)&=\mathcal F^{2,3}T
    \left(
        x-y,
        \frac{\lambda(x+y)}{2},
        \frac{\lambda}{4}
    \right).
\end{align*}
Accordingly, the Littlewood--Paley pieces in \eqref{LP-rep} act on
$\widehat{T}(\lambda)$ as follows:
\begin{equation}\label{LP-GFT-formula}
\begin{aligned}
    \left[\widehat{L^2_j}(\lambda)\widehat{T}(\lambda)\phi\right](x)
    &=\int \chi_j(\lambda x)K(x,y,\lambda)\phi(y)dy,
    \\
    \left[\widehat{T}(\lambda)\widehat{L^2_j}(\lambda)\phi\right](x)
    &=\int K(x,y,\lambda)\chi_j(\lambda y)\phi(y)dy,
    \\
    \left[\widehat{L^3_j}(\lambda)\widehat{T}(\lambda)\phi\right](x)&=\int \chi_j(\lambda)K(x,y,\lambda)\phi(y)dy
    \\
    &=\int K(x,y,\lambda)\chi_j(\lambda)\phi(y)dy= \left[\widehat{T}(\lambda)\widehat{L^3_j}(\lambda)\phi\right](x),
    \\
    \left[\widehat{R^1_j}(\lambda)\widehat{T}(\lambda)\phi\right](x)
    &=\int \chi_j(x)K(x,y,\lambda)\phi(y)dy,
    \\
    \left[\widehat{T}(\lambda)\widehat{R^1_j}(\lambda)\phi\right](x)
    &=\int K(x,y,\lambda)\chi_j(y)\phi(y)dy.
\end{aligned}
\end{equation}
In particular, left multiplication by $\widehat{L^2_j}(\lambda)$ localizes
$\lambda x$, whereas right multiplication by $\widehat{L^2_j}(\lambda)$
localizes $\lambda y$. Similarly, left and right multiplication by
$\widehat{R^1_j}(\lambda)$ localize $x$ and $y$, respectively. The position of the factors
$L^2_j$ and $R^1_j$ therefore matters. The operator
$\widehat{L^3_j}(\lambda)$ is a scalar multiplier in $\lambda$ and
commutes with $\widehat{T}(\lambda)$.

We record the identities for $\cL^i_j$ and $\cR^1_j$ used below. The operator
$\cH^{P_{\Lambda}}$ will be decomposed into dyadic pieces
$\cH^{P_{\Lambda}}_J$, defined in \eqref{Hilbertkernel} in the next
subsection. The kernel of each $\widehat{H_J^{P_\Lambda}}(\lambda)$
is supported in $|x-y|\sim 2^{j_1}$. We therefore consider
\begin{equation*}
    \left[\widehat{T_J}(\lambda)\phi\right](x)
    =
    \int \chi_{j_1}(x-y)K_J(x,y,\lambda)\phi(y)\,dy.
\end{equation*}

Except for the interactions of $\cL^1_j$ with $\cL^2_\ell$ and
$\cR^1_\ell$, the Littlewood--Paley pieces commute with each other.
The order therefore matters only for products of
$\cL^1$ with $\cL^2$ and $\cR^1$. The following lemma gives the
remaining commutation relations and the identities involving enlarged
cutoffs.

\begin{lemma}\label{LPcopy} Let $j,\ell\in \mathbb R$. For the Littlewood--Paley pieces defined in \eqref{fdec} and \eqref{Rdec}, we have
    \begin{align}
    \begin{split}\label{LPcopyeq}
        \cL^3_j\cL^i_{\ell}&=\cL^i_{\ell}\cL^3_j\quad\text{for }i=1,2,3,
        \\
        \cL^3_j\cR^1_{\ell}&=\cR^1_{\ell}\cL^3_j\quad\text{and}\quad        \cL^2_j\cR^1_{\ell}=\cR^1_{\ell}\cL^2_j,
        \\
        \cL^i_j&=\widetilde{\cL}^i_j\cL^i_j\quad\text{for } i=1,2,3,
        \\
        \cR^1_{j}&=\widetilde{\cR}^1_{j}\cR^1_{j},
    \end{split}
    \end{align}
where $\widetilde{\cL}^i_j$ and $\widetilde{\cR}^1_j$ are the enlarged pieces defined in \eqref{modi-LP}.

Moreover, let $J=(j_1,j_2)\in \Z^2$, and let
$\mathcal{T}_Jf=T_J*_{\bH}f$, where
\[
\left[\widehat{T_J}(\lambda)\phi\right](x)=\int \chi_{j_1}(x-y)K_J(x,y,\lambda)\phi(y)dy.
\]
Then,
\begin{equation}\label{L2copyeq}
    \cT_J\cL^2_\ell\cR^{1,\mathrm{hi}}_{j_1+2}f
    =
    \widetilde{\cL}^2_\ell
    \cT_J\cL^2_\ell\cR^{1,\mathrm{hi}}_{j_1+2}f,
\end{equation}
where $\cR^{1,\mathrm{hi}}_{j_1+2}$ denotes the high-frequency part defined in \eqref{flgdec}.
\end{lemma}

\begin{proof} By \eqref{LP-rep}, $\widehat{L^3_j}(\lambda)$ is a scalar multiplier in $\lambda$ and is independent of both $x$ and $y$. Hence, $\widehat{L^3_j}(\lambda)$ commutes with
$\widehat{L^i_{\ell}}(\lambda)$ and
$\widehat{R^1_{\ell}}(\lambda)$. Applying the Fourier inversion
formula \eqref{FIF} in Proposition~\ref{H2}, we obtain 
\begin{align*}
        \cL^3_j\cL^i_{\ell}=\cL^i_{\ell}\cL^3_j\quad\text{for }i=1,2,3,\quad \text{and}\quad \cL^3_j\cR^1_{\ell}=\cR^1_{\ell}\cL^3_j.
\end{align*}

Note that
\begin{align*}
\begin{split}
\left[\widehat{L^2_j}(\lambda)\widehat{R^1_\ell}(\lambda)\phi\right](x)&=\chi_j(\lambda x)\chi_\ell(x)\phi(x)
\\
&=\chi_\ell(x)\chi_j(\lambda x)\phi(x)=\left[\widehat{R^1_\ell}(\lambda)\widehat{L^2_j}(\lambda)\phi\right](x).
\end{split}
\end{align*}
Hence, by the Fourier inversion formula \eqref{FIF}, $\cL^2_j\cR^1_{\ell}=\cR^1_{\ell}\cL^2_j$.

To prove the last two equalities in \eqref{LPcopyeq}, note that $\widetilde{\chi}_j$ is chosen so that
$\chi_j=\widetilde{\chi}_j\chi_j$. Hence, by the formulas
\eqref{LP-rep} and the Fourier inversion formula \eqref{FIF},
$\cL^i_j=\widetilde{\cL}^i_j\cL^i_j$ for $i=1,2,3$ and
$\cR^1_j=\widetilde{\cR}^1_j\cR^1_j$. This completes the proof of
\eqref{LPcopyeq}.

We now prove \eqref{L2copyeq}.
By \eqref{LP-GFT-formula} and \eqref{local-decomp}, we have
\begin{align*}
    \left[
    \widehat{T_J}(\lambda)
    \widehat{L^2_\ell}(\lambda)
    \widehat{R^{1,\mathrm{hi}}_{j_1+2}}(\lambda)\phi
    \right](x)
    &=
    \int
    \chi_{j_1}(x-y)K_J(x,y,\lambda)
    \chi_\ell(\lambda y)
    \left(1-\psi\left(\frac{y}{2^{j_1+2}}\right)\right)
    \phi(y)\,dy.
\end{align*}
On the support of the integrand,
\[
    |x-y|\leq2^{j_1+1}
    \quad\text{and}\quad
    |y|\geq2^{j_1+2}.
\]
Hence, $|y|/2\leq |x|\leq3|y|/2$. 
Moreover, on the support of $\chi_\ell(\lambda y)$, we have $|\lambda y|\sim 2^\ell$, and therefore $|\lambda x|\sim|\lambda y|\sim 2^\ell$ for a fixed $\lambda\neq 0$. 
Thus, by the choice of $\widetilde{\chi}_\ell$, 
\begin{align*}
\left[
    \widehat{T_J}(\lambda)
    \widehat{L^2_\ell}(\lambda)
    \widehat{R^{1,\mathrm{hi}}_{j_1+2}}(\lambda)\phi
\right](x)
={}& \int \chi_{j_1}(x-y)K_J(x,y,\lambda)
    \chi_\ell(\lambda y)
    (1-\psi(2^{-j_1-2}y))\phi(y)\,dy
\\
{}= \widetilde{\chi}_\ell(\lambda x)\,&
    \int \chi_{j_1}(x-y)K_J(x,y,\lambda)
    \chi_\ell(\lambda y)
    (1-\psi(2^{-j_1-2}y))\phi(y)\,dy.
\end{align*}
Therefore, \eqref{LP-GFT-formula} together with the Fourier inversion formula \eqref{FIF} gives \eqref{L2copyeq}. 
\end{proof}

We next record a standard duality argument that controls the
$L^p$ norm of an operator sum by a square-function norm.

\begin{lemma}\label{LP-duality}
Let $1<p<\infty$ and $\frac{1}{p}+\frac{1}{q}=1$. Suppose that
$\{\mathcal L_J\}_{J\in\Z^2}$ is a family of bounded linear operators
on $L^p(\mathbb H^1)$ whose adjoints satisfy
\begin{equation}\label{lptformula}
    \left\|
        \left(\sum_J|\mathcal L_J^*g|^2\right)^{1/2}
    \right\|_{L^q}
    \le A_q\|g\|_{L^q}.
\end{equation}
Then, for any family $\{\cT_J\}_J$ of bounded linear operators
on $L^p(\mathbb H^1)$ and any $f\in L^p(\mathbb H^1)$ with
$(\sum_J|\mathcal T_Jf|^2)^{1/2}\in L^p$, the series
$\sum_J\mathcal L_J\mathcal T_Jf$ converges in $L^p$ and satisfies
\begin{equation}\label{LP-duality-estimate}
    \left\|\sum_J\mathcal L_J\mathcal T_Jf\right\|_{L^p}
    \le A_q
    \left\|
        \left(\sum_J|\mathcal T_Jf|^2\right)^{1/2}
    \right\|_{L^p}.
\end{equation}
\end{lemma}

\begin{proof}
For $g\in L^q$, Cauchy--Schwarz, H\"older's inequality,
and \eqref{lptformula} give
\begin{align*}
    \sum_J|\langle\mathcal T_Jf,\mathcal L_J^*g\rangle|
    &\le
    \left\|
        \left(\sum_J|\mathcal T_Jf|^2\right)^{1/2}
    \right\|_{L^p}
    \left\|
        \left(\sum_J|\mathcal L_J^*g|^2\right)^{1/2}
    \right\|_{L^q}\\
    &\le A_q
    \left\|
        \left(\sum_J|\mathcal T_Jf|^2\right)^{1/2}
    \right\|_{L^p}
    \|g\|_{L^q}.
\end{align*}
Duality gives \eqref{LP-duality-estimate}, and the same estimate
applied to tails gives convergence in $L^p$.
\end{proof}

\subsection{Dyadic decomposition}

To prove Theorems~\ref{thm:A} and~\ref{thm:B} and the sufficient direction of
Corollary~\ref{cor:C}, we first express the double Hilbert transform in polarized coordinates.
We have
\begin{align*}
\cH^{P_{\Lambda}}f(x,x_3)
&=\int f(x-t,x_3-P_{\Lambda}(t)-2\langle x,Jt\rangle)\frac{dt}{t}
\\
&=\int f(x-t,x_3-(P_{\Lambda}(t)+2t_1t_2)+2t_1t_2-2\langle x,Jt\rangle)
\frac{dt}{t}.
\end{align*}
We relabel $P_{\Lambda}(t)+2t_1t_2$ as $P_{\Lambda'}(t)$ and, instead of
$\cH^{P_{\Lambda}}$, work with the operator $\cH^{P_{\Lambda'}}$ defined by
\begin{align}
\begin{split}\label{DH-Polar}
\cH^{P_{\Lambda'}}f(x_1,x_2,x_3)
&=H^{P_{\Lambda'}}*_{\bH}f(x_1,x_2,x_3),
\\
H^{P_{\Lambda'}}(x_1,x_2,x_3)
&=\frac{1}{x_1}\frac{1}{x_2}
\delta(x_3-P_{\Lambda'}(x_1,x_2)+2x_1x_2).
\end{split}
\end{align}
Since the relabeling only changes the coefficient of the monomial $t_1t_2$, corresponding to the exponent $(1,1)$, the relabeled exponent set $\Lambda'$ still satisfies
\[
(0,0),(1,0),(0,1)\notin\Lambda'.
\]

We take $\Lambda'$ to be the set of exponents with nonzero
coefficients in $P_\Lambda+2t_1t_2$. In particular, $(1,1)\notin\Lambda'$
if the coefficient of $t_1t_2$ in $P_\Lambda$ is $-2$.
Nevertheless, the augmented polygons agree:
\[
 \operatorname{conv}(\Lambda'\cup\{(1,1)\})
 =\operatorname{conv}(\Lambda\cup\{(1,1)\}).
\]
The point $(1,1)$ is retained in the Heisenberg Newton
polygon even when $(1,1)\notin\Lambda'$.
Thus, the conditions of Theorem~\ref{thm:A} are unchanged
for the relabeled exponent set $\Lambda'$.

Under the sufficient condition of Corollary~\ref{cor:C}, the exponent set
of the original polynomial does not contain $(1,1)$. Its coefficient in the
polarized polynomial is then exactly $2$, and hence $(1,1)\in\Lambda'$.

From now on, we write $\Lambda$ for the exponent set $\Lambda'$
and use the kernel in \eqref{DH-Polar}.

Let $k_{s}(x)=\frac{\chi_{s}(x)}{x}$ where $\chi_{s}(x)=\chi(\frac{x}{2^s})$ for $s\in\Z$ and $\sum_{s\in\Z}\chi_s(x)\equiv1$ for $x\neq 0$. For $J=(j_1,j_2)\in\Z^2$, we define the dyadic piece $H^{P_{\Lambda}}_J$ of the convolution kernel $H^{P_{\Lambda}}$ by
\begin{equation}
H_{J}^{P_{\Lambda}}(x_1,x_2,x_3)=k_{j_1}(x_1)k_{j_2}(x_2)\delta(x_3-P_{\Lambda}(x_1,x_2)+2x_1x_2).\label{Hilbertkernel}
\end{equation}
Then, 
\[
\mathcal{H}^{P_{\Lambda}}f=\sum_{J\in\Z^2}\mathcal{H}^{P_{\Lambda}}_Jf:=\sum_{J\in\Z^2}H^{P_{\Lambda}}_J *_{\mathbb{H}}f.
\]
Applying the group Fourier transform formula \eqref{GFTF}, we obtain
\[\left[\widehat{H^{P_{\Lambda}}_{J}}(\lambda)\phi\right](x)=\int k_{j_1}(x-y)\int e^{-2\pi i\lambda\left[yt+\frac{1}{4}P_{\Lambda}(x-y,t)\right] } k_{j_2}(t)dt\phi(y)dy,\]
for $\phi\in L^2(\R)$.

To estimate the dyadic operators $\widehat{H^{P_{\Lambda}}_J}(\lambda)$,
we regard the term $yt=y(x-y)^0t^1$ as a monomial of exponent $e_2=(0,1)$ in the variables
$(x-y,t)$, with coefficient $y$. Set
\[
\Phi_{\Lambda\sqcup\{e_2\}}(s_1,s_2;y)=ys_2+\frac{1}{4}P_{\Lambda}(s_1,s_2).
\]
In particular,
\begin{equation*}
\Phi_{\Lambda\sqcup\{e_2\}}(x-y,t;y)=yt+\frac{1}{4}P_{\Lambda}(x-y,t),
\end{equation*}
and hence
\begin{equation*}
\left[\widehat{H^{P_{\Lambda}}_J}(\lambda)\phi\right](x)
=
\int k_{j_1}(x-y)
\int e^{-2\pi i\lambda \Phi_{\Lambda\sqcup\{e_2\}}(x-y,t;y)}
k_{j_2}(t)dt\phi(y)dy.
\end{equation*}

The representation of $\cH^{P_{\Lambda}}_J$ in terms of
$\Phi_{\Lambda\sqcup\{e_2\}}(\cdot,\cdot;y)$ leads to the following
operators $\cH^{\Gamma}_J$ for index sets
$\Gamma\subseteq\N_0^2\setminus\{0,e_1\}$, where $e_2$ is allowed to belong
to $\Gamma$.

Let $\Gamma\subseteq\N_0^2\setminus\{0,e_1\}$ be finite, and fix
$c_{\mathbf m}\in\R\setminus\{0\}$ for
$\mathbf m\in\Gamma\setminus\{e_2\}$.
For $\mathbf m=(m_1,m_2)$, write $s^{\mathbf m}=s_1^{m_1}s_2^{m_2}$.
For each fixed $y\in\R$, define the augmented polynomial phase
\begin{align}\label{augpoly}
\Phi_{\Gamma}(s_1,s_2;y)
:=
\begin{cases}
ys_2+\displaystyle\sum_{\mathbf m\in\Gamma\setminus\{e_2\}}
c_{\mathbf m}s^{\mathbf m},
&\text{if } e_2\in\Gamma,
\\[1ex]
\displaystyle\sum_{\mathbf m\in\Gamma}
c_{\mathbf m}s^{\mathbf m},
&\text{if } e_2\notin\Gamma.
\end{cases}
\end{align}
When $e_2\in\Gamma$, its coefficient is $y$, and $e_2$ remains
in the fixed index set $\Gamma$ even when $y=0$.

Define $\widehat{H^\Gamma_J}(\lambda)$ by
\begin{align}\label{Hilbertkernel*}
\left[\widehat{H^{\Gamma}_J}(\lambda)\phi\right](x)
&=
\int k_{j_1}(x-y)
\int e^{-2\pi i \lambda \Phi_{\Gamma}(x-y,t;y)}k_{j_2}(t)dt
\phi(y)dy.
\end{align}
By the Fourier inversion formula \eqref{FIF}, the corresponding convolution
kernel $H^\Gamma_J$ is given by
\begin{align}\label{HK-space}
H^\Gamma_J(x_1,x_2,x_3)
:=
\begin{cases}
k_{j_1}(x_1)k_{j_2}(x_2)
\delta\bigl(x_3-4\displaystyle\sum_{\mathbf m\in\Gamma\setminus\{e_2\}}
c_{\mathbf m}x^{\mathbf m}+2x_1x_2\bigr) 
&\text{if } e_2\in \Gamma, 
\\
k_{j_1}(x_1)\delta(x_2)
\displaystyle\int\delta\bigl(x_3-4\displaystyle\sum_{\mathbf m\in\Gamma}
c_{\mathbf m}x_1^{m_1}t^{m_2}\bigr)k_{j_2}(t)dt 
&\text{if } e_2\notin \Gamma.
\end{cases}
\end{align}

We define the corresponding operators by
$\cH^\Gamma_Jf=H^\Gamma_J*_{\bH}f$. With this notation,
\begin{equation*}
H^{P_{\Lambda}}_J
=
H^{\Gamma}_J
\quad\text{and}\quad
\cH^{P_{\Lambda}}_J
=
\cH^{\Gamma}_J,\quad \text{where}\quad \Gamma=\Lambda\sqcup\{e_2\}
\end{equation*}
and
\begin{equation*}
P_{\Lambda}(x_1,x_2)
=
4\sum_{\mathbf m\in\Lambda}
c_{\mathbf m}x_1^{m_1}x_2^{m_2}.
\end{equation*}

Similarly, we introduce the corresponding notation for the maximal operator
$\mathfrak M^{P_{\Lambda}}$. Let
$\Gamma\subseteq\N_0^2\setminus\{0,e_1\}$ and $J=(j_1,j_2)\in\Z^2$.
Define $\widehat{M^\Gamma_J}(\lambda)$ by
\begin{align}\label{Maximalkernel*}
\left[
\widehat{M^\Gamma_J}(\lambda)\phi
\right](x)
&=
\int |k_{j_1}(x-y)|
\int e^{-2\pi i\lambda\Phi_\Gamma(x-y,t;y)}
|k_{j_2}(t)|dt\phi(y)dy.
\end{align}
Let $M^\Gamma_J$ denote the corresponding convolution kernel obtained by
the Fourier inversion formula \eqref{FIF}. We then define
\begin{align}\label{Maximaldf}
\cM^\Gamma_Jf
&:=M^\Gamma_J*_{\bH}f
\quad\text{and}\quad
\mathfrak M^\Gamma f
:=
\sup_{J\in\Z^2}
\left|\cM^\Gamma_Jf\right|.
\end{align}
In particular, when $\Gamma=\Lambda\sqcup\{e_2\}$, we have
\begin{equation*}
\begin{split}
\mathfrak M^{\Gamma}f(x,x_3)
=
\sup_{J\in\Z^2}
\bigg|
\int
f\bigl(x-t,
x_3-P_{\Lambda}(t)+2t_1t_2-2\langle x,Jt\rangle\bigr)
|k_{j_1}(t_1)k_{j_2}(t_2)|
\,dt_1dt_2
\bigg|.
\end{split}
\end{equation*}
By a standard dyadic discretization, it suffices for
Theorem~\ref{thm:B} to prove the $L^p$ bound for $\mathfrak M^\Gamma$,
with $\Gamma=\Lambda\sqcup\{e_2\}$ as above.

\subsection{Difference operators}

In this subsection, we suppress a fixed dyadic index $J$.
Let $\Gamma\subseteq\N_0^2\setminus\{0,e_1\}$ be an index set, and let
$T^\Gamma=H^\Gamma$ or $M^\Gamma$. For $\mathbf n\in\Gamma$, we define
the deletion operator $\cC^{\mathbf n}$ and the difference operator
$\cD^{\mathbf n}$ by
\begin{equation*}
\cC^{\mathbf n}T^\Gamma
:=
T^{\Gamma\setminus\{\mathbf n\}}
\quad\text{and}\quad
\cD^{\mathbf n}T^\Gamma
:=
T^\Gamma-\cC^{\mathbf n}T^\Gamma
=
T^\Gamma-T^{\Gamma\setminus\{\mathbf n\}}.
\end{equation*}
For $\mathbf n\notin\Gamma$, the same formulas give
$\cC^{\mathbf n}T^\Gamma=T^\Gamma$ and $\cD^{\mathbf n}T^\Gamma=0$.
For a nonempty subset $\Omega\subseteq\Gamma$, write
\begin{equation*}
\cD^\Omega T^\Gamma
:=
\prod_{\mathbf n\in\Omega}\cD^{\mathbf n}T^\Gamma,
\end{equation*}
where the product denotes the composition of the difference operators, and
we set 
\[
\cD^\emptyset T^\Gamma
:=
T^\Gamma.
\]

Let $\mathcal T^\Gamma$ be the convolution operator defined by
\begin{equation*}
\mathcal T^\Gamma f
:=
T^\Gamma*_{\bH}f,
\end{equation*}
where $T^\Gamma=H^\Gamma$ or $M^\Gamma$. Thus,
$\mathcal T^\Gamma=\cH^\Gamma$ or $\cM^\Gamma$ according as
$T^\Gamma=H^\Gamma$ or $M^\Gamma$.
We then define the action of $\cC^{\mathbf n}$ and $\cD^{\mathbf n}$
on $\mathcal T^\Gamma$ by
\begin{equation*}
\cC^{\mathbf n}\mathcal T^\Gamma f
:=
\left(\cC^{\mathbf n}T^\Gamma\right)*_{\bH}f
\quad\text{and}\quad
\cD^{\mathbf n}\mathcal T^\Gamma f
:=
\left(\cD^{\mathbf n}T^\Gamma\right)*_{\bH}f.
\end{equation*}
For $\Omega\subseteq\Gamma$, we similarly define
\begin{equation*}
\cD^\Omega\mathcal T^\Gamma f
:=
\left(\cD^\Omega T^\Gamma\right)*_{\bH}f.
\end{equation*}

These operators satisfy the following identities.

\begin{lemma}\label{diffidentity}
Let $\Omega\subseteq\Gamma\subseteq\N_0^2\setminus\{0,e_1\}$ and
$\mathbf m,\mathbf n\in\Gamma$. Then,
\begin{itemize}
\item[(a)]
$\cD^{\mathbf n}\cC^{\mathbf m}\mathcal{T}^\Gamma
=
\cC^{\mathbf m}\cD^{\mathbf n}\mathcal{T}^\Gamma$,
\item[(b)]
$\displaystyle
\mathcal{T}^\Gamma
=
\sum_{\Theta\subseteq\Omega}
\cD^\Theta
\mathcal{T}^{(\Gamma\setminus\Omega)\cup\Theta}$.
\end{itemize}
\end{lemma}

\begin{proof}
For (a), note that
\begin{align*}
\cD^{\mathbf n}\cC^{\mathbf m}\mathcal{T}^\Gamma
=
\cD^{\mathbf n}
\mathcal{T}^{\Gamma\setminus\{\mathbf m\}}
=
\mathcal{T}^{\Gamma\setminus\{\mathbf m\}}-\mathcal{T}^{\Gamma\setminus\{\mathbf m,\mathbf n\}}
=
\cC^{\mathbf m}
\left(
\mathcal{T}^\Gamma-\mathcal{T}^{\Gamma\setminus\{\mathbf n\}}
\right)
=
\cC^{\mathbf m}\cD^{\mathbf n}\mathcal{T}^\Gamma.
\end{align*}

To prove (b), observe that
\begin{equation*}
(\cD^{\mathbf n}+\cC^{\mathbf n})\mathcal{T}^\Gamma
=
\mathcal{T}^\Gamma
\end{equation*}
for every $\mathbf n\in\Omega$. Using the commutativity in (a) and expanding the product by the binomial formula, we obtain
\begin{align*}
\mathcal{T}^\Gamma
&=
\prod_{\mathbf n\in\Omega}
(\cD^{\mathbf n}+\cC^{\mathbf n})\mathcal{T}^\Gamma
\\
&=
\sum_{\Theta\subseteq\Omega}
\prod_{\mathbf n\in\Theta}\cD^{\mathbf n}
\prod_{\mathbf m\in\Omega\setminus\Theta}\cC^{\mathbf m}
\mathcal{T}^\Gamma
\\
&=
\sum_{\Theta\subseteq\Omega}
\cD^\Theta
\mathcal{T}^{(\Gamma\setminus\Omega)\cup\Theta},
\end{align*}
which proves (b).
\end{proof}

\subsection{Low- and high-phase decomposition}

We decompose according to the size of the monomials in the phase. Fix
$\Gamma\subseteq\N_0^2\setminus\{0,e_1\}$ and the corresponding polynomial
phase
\begin{align*}
\Phi_{\Gamma}(s_1,s_2;y)
:=
\begin{cases}
ys_2+\displaystyle\sum_{\mathbf m\in\Gamma\setminus\{e_2\}}
c_{\mathbf m}s^{\mathbf m},
&\text{if } e_2\in\Gamma,
\\[1ex]
\displaystyle\sum_{\mathbf m\in\Gamma}
c_{\mathbf m}s^{\mathbf m},
&\text{if } e_2\notin\Gamma,
\end{cases}
\end{align*}
where $s^{\mathbf m}=s_1^{m_1}s_2^{m_2}$ as in \eqref{augpoly}.

For each $\mathbf n\in\Gamma$, we define the low- and high-frequency
projections $\cP^{\mathbf n}_J$ and $\cQ^{\mathbf n}_J$ by
\begin{equation*}
\cP^{\mathbf n}_Jf
=
P^{\mathbf n}_J*_{\bH}f
\quad \text{and}\quad
\cQ^{\mathbf n}_Jf
=
Q^{\mathbf n}_J*_{\bH}f,
\end{equation*}
where the kernels $P^{\mathbf n}_J$ and $Q^{\mathbf n}_J$ are defined
by their group Fourier transforms:
\begin{align*}
\left[\widehat{P^{\mathbf n}_J}(\lambda)\phi\right](x)
&=
\begin{cases}
\left[
\widehat{L^{3,\mathrm{lo}}_{-\mathbf n\cdot J-\log_2|c_{\mathbf n}|}}
(\lambda)\phi
\right](x)
=
\psi\left(\lambda c_{\mathbf n}2^{\mathbf n\cdot J}\right)\phi(x),
&\text{if } \mathbf n\neq e_2,
\\[1ex]
\left[
\widehat{L^{2,\mathrm{lo}}_{-j_2}}(\lambda)\phi
\right](x)
=
\psi\left(\lambda x2^{j_2}\right)\phi(x),
&\text{if } \mathbf n=e_2,
\end{cases}
\\
\left[\widehat{Q^{\mathbf n}_J}(\lambda)\phi\right](x)
&=
\left[
\left(I-\widehat{P^{\mathbf n}_J}(\lambda)\right)\phi
\right](x).
\end{align*}
Here, $I$ denotes the identity operator. By the Fourier inversion formula
\eqref{FIF},
\begin{equation*}
\cP^{\mathbf n}_J+\cQ^{\mathbf n}_J=I.
\end{equation*}

For a subset $U\subseteq\Gamma$, we further define
\begin{equation*}
\cP^U_J
:=
\prod_{\mathbf n\in U}\cP^{\mathbf n}_J
\quad\text{and}\quad
\cQ^U_J
:=
\prod_{\mathbf n\in U}\cQ^{\mathbf n}_J.
\end{equation*}
Since each factor in $\cP^U_J$ and $\cQ^U_J$ is expressed in terms of
Littlewood--Paley pieces of the form $\cL^3_j$ or $\cL^2_j$, the factors may
be arranged in any order by the commutation relations in Lemma~\ref{LPcopy}.

For $\cT_J^\Gamma=\cH_J^\Gamma$ or $\cM_J^\Gamma$ and each fixed
$J\in\Z^2$, we have
\begin{equation*}
\mathcal{T}^{\Gamma}_J
=
\mathcal{T}^{\Gamma}_J
\prod_{\mathbf n\in\Gamma}
(\cP^{\mathbf n}_J+\cQ^{\mathbf n}_J)
=
\sum_{U\sqcup V=\Gamma}
\mathcal{T}^{\Gamma}_J\cP^U_J\cQ^V_J.
\end{equation*}
Here $V$ indexes the exponents corresponding to the
high-frequency terms of the polynomial phase
$\lambda\Phi_\Gamma(x-y,t;y)$ in the integral kernel of $\mathcal{T}^{\Gamma}_J\cP^U_J\cQ^V_J$. More precisely, for
$\mathbf n\in V\setminus\{e_2\}$,
\begin{equation*}
|\lambda c_{\mathbf n}2^{\mathbf n\cdot J}|\gtrsim1,
\end{equation*}
while, if $e_2\in V$, the coefficient of the $e_2$-monomial is $y$, and,
in view of \eqref{LP-GFT-formula}, the corresponding high-frequency condition is
\begin{equation*}
|\lambda y2^{j_2}|\gtrsim1.
\end{equation*}
Similarly, $U$ indexes the exponents corresponding to the
low-frequency terms.

Fix $U\sqcup V=\Gamma$. Applying Lemma~\ref{diffidentity}(b)
with $\Omega=U$ gives
\begin{align*}
\cT_J^\Gamma\cP_J^U\cQ_J^V
=
\sum_{A\subseteq U}
\cD^A
\cT_J^{V\sqcup A}
\cP_J^U
\cQ_J^V.
\end{align*}
Consequently,
\begin{align}\label{VUApiece}
\cT_J^\Gamma
=
\sum_{U\sqcup V=\Gamma}
\sum_{A\subseteq U}
\cD^A
\cT_J^{V\sqcup A}
\cP_J^U
\cQ_J^V.
\end{align}
Here the exponents in $V$ remain in the phase in the ranges where their
corresponding quantities have size $\gtrsim1$, the exponents in $A$
remain through the difference operators, and the exponents in
$U\setminus A$ are removed. Thus every phase in the finite expansion of
$\cD^A\cH_J^{V\sqcup A}$ is indexed by a subset of $V\sqcup A$.

Finally, for the Hilbert transform $\cH^{\Gamma}_J$, take
$\Gamma=\Lambda\cup\{e_2\}$. Since
$\cR_{j_1+2}^{1,\mathrm{lo}}
+\cR_{j_1+2}^{1,\mathrm{hi}}=I$, we have
\begin{align*}
\cH_J^\Gamma
=
\cH_J^\Gamma\cR_{j_1+2}^{1,\mathrm{lo}}
+
\cH_J^\Gamma\cR_{j_1+2}^{1,\mathrm{hi}}.
\end{align*}
By \eqref{LP-GFT-formula} and \eqref{flgdec}, the first term
vanishes unless $|y|\leq2^{j_1+3}$, while the second vanishes unless
$|y|\geq2^{j_1+2}$.
The angular normalization used from now on is
\begin{align}\label{angular-normalization}
\begin{split}
[\widehat{R^{1,\mathrm{lo}}_{j_1+2}}(\lambda)\phi](y)
 &=\psi(2^{-j_1-2}y)\phi(y),\\
[\widehat{R^{1,\mathrm{hi}}_{j_1+2}}(\lambda)\phi](y)
 &=(1-\psi(2^{-j_1-2}y))\phi(y).
 \end{split}
\end{align}
Applying \eqref{VUApiece} to the second term and summing in $J$ gives
\begin{align}\label{main-decomposition}
\cH^{\Gamma}
&=
\sum_{J\in\Z^2}
\cH_J^\Gamma
\cR_{j_1+2}^{1,\mathrm{lo}}+
\sum_{U\sqcup V=\Gamma}
\sum_{A\subseteq U}
\sum_{J\in\Z^2}
\cD^A
\cH_J^{V\sqcup A}
\cP_J^U
\cQ_J^V
\cR_{j_1+2}^{1,\mathrm{hi}},
\end{align}
for $\Gamma=\Lambda\cup\{e_2\}.$

\subsection{Outline of the proof of sufficiency}

We estimate the terms in \eqref{main-decomposition} according to
$\operatorname{rank}(V\sqcup A)$. Sections~\ref{sec:L2} and
\ref{sec:rank-one} give the Littlewood--Paley pieces and their
single-piece $L^2$ estimates.
The estimates in Sections~\ref{sec:L2} and~\ref{nonoddrank1}
are common to Theorem~\ref{thm:A} and Corollary~\ref{cor:C}.
Propositions~\ref{rank1-vertex-rank2-L2} and~\ref{diagonal-square-L2}
provide the additional single-piece $L^2$ estimates for
Theorem~\ref{thm:A}. For Corollary~\ref{cor:C}, we use the
coefficient-uniform estimate in Remark~\ref{diagonal-corollary-uniform}.

Section~\ref{sec:Lp} sums these pieces and proves the $L^p$ bounds,
including $p=2$.
The cases $V\sqcup A=\{e_2\}$ and those with summable decay in $J$
are treated directly in Section~\ref{sec:rank-one}.

\section{$L^2$ estimates: the low-angular part and the global rank-two case}\label{sec:L2}

\begingroup
In this section, we establish the localized $L^2$ estimates
needed for the low-angular part and the high-angular terms with
$\operatorname{rank}(V\sqcup A)=2$ in
\eqref{main-decomposition}. The corresponding
$L^p$ bounds to be proved in Section~\ref{sec:Lp} are
\begin{align}
\left\|
\sum_{J\in\Z^2}
\cH_J^\Gamma
\cR_{j_1+2}^{1,\mathrm{lo}}
\right\|_{L^p\to L^p}
&\leq C_{\Gamma,p},
\label{lo-angular-target-estimate}
\\
\left\|
\sum_{J\in\Z^2}
\cD^A
\cH_J^{V\sqcup A}
\cP_J^U
\cQ_J^V
\cR_{j_1+2}^{1,\mathrm{hi}}
\right\|_{L^p\to L^p}
&\leq C_{\Gamma,p}.
\label{rank2-target-estimate}
\end{align}
Here $U$, $V$, and $A$ are fixed, and the finite sums over these
sets are absorbed into $C_{\Gamma,p}$.

We collect the preliminary estimates in
Subsection~\ref{sec:L2-prelim}.
In Subsections~\ref{sec:L2-low-angular} and~\ref{sec:L2-rank-two},
we construct the Littlewood--Paley decompositions and prove
decay estimates for the localized pieces of the low-angular
and rank-two terms, respectively.
We combine these estimates in Section~\ref{sec:Lp} to obtain
\eqref{lo-angular-target-estimate} and \eqref{rank2-target-estimate}.
\par\endgroup

\subsection{Preliminary estimates}\label{sec:L2-prelim}
We begin with polynomial decay and mean-value estimates. Fix
$\Gamma=\Lambda\cup\{e_2\}$ and the coefficients of
$\Phi_\Gamma$ in \eqref{augpoly}. For $\Omega\subseteq\Gamma$, write
\begin{align}\label{sub-augpoly}
\begin{split}
\Phi_{\Omega}(s_1,s_2;y)
&=
\begin{cases}
\displaystyle
\sum_{\mathbf m\in\Omega}
c_{\mathbf m}s^{\mathbf m},
&\text{if } e_2\notin\Omega,
\\[1ex]
ys_2+\displaystyle\sum_{\mathbf m\in\Omega\setminus\{e_2\}}
c_{\mathbf m}s^{\mathbf m},
&\text{if } e_2\in\Omega,
\end{cases}
\\
\Phi_{\Gamma\setminus\Omega}
&=
\Phi_{\Gamma}-\Phi_{\Omega}.
\end{split}
\end{align}

\subsection*{Polynomial decay}

\begin{proposition}\label{Polydec}
Let $\Omega\subseteq\N_0^2\setminus\{0,e_1\}$ be finite and nonempty,
and let
$T^\Omega_J=H^\Omega_J$ or $M^\Omega_J$, where $H^\Omega_J$ and
$M^\Omega_J$ are defined in \eqref{Hilbertkernel*} and
\eqref{Maximalkernel*}, respectively, using 
$\Phi_\Omega$ in \eqref{sub-augpoly}. Then there are constants $c,C>0$,
depending only on $\Omega$, such that
\begin{align}
\left\|\widehat{T^\Omega_J}(\lambda)\right\|_{L^2\rightarrow L^2}
\leq
C\min\left\{
1,
|\lambda c_{\mathbf m}2^{\mathbf m\cdot J}|^{-c}
\right\},
\label{Edecay}
\end{align}
for every $\mathbf m\in\Omega\setminus\{e_2\}$. The constants $c$ and $C$
are independent of $J$, $\lambda$, and the coefficients
$\{c_{\mathbf m}:\mathbf m\in\Omega\setminus\{e_2\}\}$.

Moreover, if $e_2\in\Omega$, then
\begin{align}
\begin{split}
\left\|\widehat{T^\Omega_J}(\lambda)\right\|_{L^2\rightarrow L^2}
&\leq
C|\lambda 2^{(1,1)\cdot J}|^{-c},
\\
\left\|
\widehat{T^\Omega_J}(\lambda)
\widehat{L^2_{\ell-j_2}}(\lambda)
\right\|_{L^2\rightarrow L^2}
&\leq
C2^{-c\ell},
\label{Hdecay}
\end{split}
\end{align}
for every $\ell\in\N_0$, where $L^2_{\ell-j_2}$ denotes the
Littlewood--Paley projection defined in \eqref{fdec}, whose group Fourier
transform is given by
\begin{equation*}
\left[
\widehat{L^2_{\ell-j_2}}(\lambda)\phi
\right](x)
=
\chi\left(
\frac{\lambda x2^{j_2}}{2^\ell}
\right)\phi(x).
\end{equation*}
The exponent $c$ may be chosen so that
\begin{equation*}
0<c<
\frac{1}{\max_{\mathbf m\in\Omega}|\mathbf m|}.
\end{equation*}
\end{proposition}

\begin{remark}
The second estimate in \eqref{Hdecay} is the analogue of
\eqref{Edecay} for the exponent $e_2=(0,1)$. Indeed, after the
Littlewood--Paley localization by $L^2_{\ell-j_2}$, it gives polynomial
decay in the coefficient $y$ of the monomial $yt$ in the
augmented phase $\Phi_{\Omega}$. 

The first estimate in \eqref{Hdecay} comes from the Heisenberg group law.
Even when $(1,1)\notin\Omega$, the term $yt$ yields polynomial decay
at the scale corresponding to $(1,1)$. This decay does not require a
monomial with exponent $(1,1)$ in $\Phi_\Omega$.
\end{remark}

To prove Proposition~\ref{Polydec}, we use the following two lemmas.

\begin{lemma}\label{sublevel}
Let \(P(x)=\sum_{k=0}^{d} a_k x^k\) be a real polynomial of degree \(\le d\), not identically zero, and let \(I\subset\mathbb R\) be a bounded interval.
Fix \(0<\varepsilon<1/d\). Then
\[
\int_I |P(x)|^{-\varepsilon}\,dx
\le C_{d,\varepsilon}\,|I|\,\|P\|_{L^\infty(I)}^{-\varepsilon}.
\]
Moreover, since \(\deg P\le d\), there exists a constant \(c_{d,I}>0\) such that
\[
c_{d,I}\max_{0\le k\le d}|a_k|\leq \|P\|_{L^\infty(I)}.
\]
\end{lemma}

\begin{lemma}\label{SteinWainger}
Let $P(t)=\sum_{|\alpha|=1}^d\lambda_{\alpha}t^{\alpha}$ be a polynomial in $\R^n$ of degree $\leq d$ with real coefficients and no constant term. Let $\varphi$ be a smooth function supported in the unit ball $B=\{t:|t|\leq1\}$. Then for any convex subset $\Omega\subset B$,
\begin{equation*}
\left|\int_{\Omega}e^{iP(t)}\varphi(t)dt\right|\leq c\min\left\{1,|\lambda|^{-1/d}\right\}\sup_{t\in B}\left(|\varphi(t)|+|\nabla\varphi(t)|\right)
\end{equation*}
where $|\lambda|=\sum_{|\alpha|=1}^d|\lambda_{\alpha}|$ and the constant $c$ depends only on $n$ and $d$, and not on $P,\varphi,$ or $\Omega$.
\end{lemma}
For the integrability estimate in Lemma~\ref{sublevel}, obtained from
sublevel-set bounds, and the oscillatory integral estimate in
Lemma~\ref{SteinWainger}, see Propositions~2.1 and~2.2 in
\cite{MR1879821}. The coefficient comparison in
Lemma~\ref{sublevel} follows from the equivalence of norms on the
finite-dimensional space $\mathcal P_d$ of polynomials of degree at most $d$.

\begin{proof}[\textbf{Proof of Proposition~\ref{Polydec}}] We first consider the case $T^\Omega_J=M^\Omega_J$. Define $D_{j_1}f(x)=2^{j_1/2}f(2^{j_1}x)$. Since $D_{j_1}$ is unitary on $L^2(\R)$, we have
\[\left\|\widehat{M^\Omega_J}(\lambda)\right\|_{L^2\to L^2}
=\left\|D_{j_1}\widehat{M^\Omega_J}(\lambda)D_{j_1}^{-1}\right\|_{L^2\to L^2}.\]
The conjugated operator \(\widetilde K_J^{\Omega}(\lambda):=D_{j_1}\widehat{M^\Omega_J}(\lambda)D_{j_1}^{-1}\) has kernel
\begin{align*}
    \widetilde K^{\Omega}_J(x,y,\lambda)
=|k(x-y)|\int_{\mathbb R}
e^{-2\pi i\lambda \Phi_\Omega\left(2^{j_1}(x-y),2^{j_2}t;\ 2^{j_1}y\right)}|k(t)|dt.
\end{align*}
Here, $k(x)=\frac{\chi(x)}{x}$ for $x\neq 0$.

We apply the $TT^*$ argument, first to the $t$-dependent monomials
with exponent
$\mathbf m=(m_1,m_2)\in\Omega\setminus\{e_2\}$ with $m_2\geq1$.
Consider the integral operator
$\left(\widetilde K_J^{\Omega}(\lambda)\right)^*
\widetilde K_J^{\Omega}(\lambda)$, whose kernel is
\[
L_J^{\Omega}(x,z,\lambda)
=
\int_{\mathbb R} |k(t_1)|
\mathcal I_J(x,z,t_1,\lambda)dt_1.
\]
After the change of variables $u=y-x$, we obtain
\begin{align}\label{TT*Polydeckernel}
\mathcal I_J(x,z,t_1,\lambda)
:=
\iint e^{-2\pi i\lambda\Psi_J(u,x,z,t_1,t_2)}
|k(u)k(u+x-z)k(t_2)|dudt_2,
\end{align}
where $\Psi_J(u,x,z,t_1,t_2):=\Phi_\Omega(2^{j_1}(u+x-z),2^{j_2}t_1;2^{j_1}z)-\Phi_\Omega(2^{j_1}u,2^{j_2}t_2;2^{j_1}x)$. 

Let $d:=\max_{\mathbf{m}\in \Omega}|\mathbf{m}|$. Note that the
first term in the definition of $\Psi_J$ is independent of $t_2$. Thus, when we apply
Lemma~\ref{SteinWainger} to the phase
$\lambda\Psi_J(u,x,z,t_1,t_2)$ in
\eqref{TT*Polydeckernel} with respect to the variables $(u,t_2)$, it suffices to consider 
$\lambda\Phi_\Omega(2^{j_1}u,2^{j_2}t_2;2^{j_1}x)$. By
\eqref{augpoly},
\begin{align*}
\lambda\Phi_\Omega
\left(
2^{j_1}u,2^{j_2}t_2;2^{j_1}x
\right)
=
\begin{cases}
\lambda x2^{(1,1)\cdot J}t_2
+\displaystyle\sum_{\mathbf m\in\Omega\setminus\{e_2\}}
\lambda c_{\mathbf m}2^{\mathbf m\cdot J}u^{m_1}t_2^{m_2},
&\text{if } e_2\in\Omega,
\\[1ex]
\displaystyle\sum_{\mathbf m\in\Omega}
\lambda c_{\mathbf m}2^{\mathbf m\cdot J}u^{m_1}t_2^{m_2},
&\text{if } e_2\notin\Omega.
\end{cases}
\end{align*}
For fixed $x$,
$\lambda x2^{(1,1)\cdot J}$ is treated as a constant coefficient of
$t_2$ when applying Lemma~\ref{SteinWainger}. 
Therefore, in the coefficient norm appearing in
Lemma~\ref{SteinWainger}, we may retain only the monomials from
\begin{equation*}
-\lambda\Phi_\Omega
\left(
2^{j_1}u,2^{j_2}t_2;2^{j_1}x
\right)
\end{equation*}
having positive $t_2$-exponent. These monomials have distinct
$(u,t_2)$-exponents, and hence the corresponding coefficients do not cancel.
Consequently,
\begin{align*}
&\left|L_J^{\Omega}(x,z,\lambda)\right|\\
&\qquad\lesssim
\begin{cases}
\displaystyle
\min\left\{
1,
\left(
\sum_{\substack{\mathbf m\in\Omega\setminus\{e_2\}\\ m_2\geq1}}
|\lambda c_{\mathbf m}2^{\mathbf m\cdot J}|
+
|\lambda x2^{(1,1)\cdot J}|
\right)^{-1/d}
\right\}
\mathbf 1_{\{|x-z|\lesssim1\}},
&\text{if } e_2\in\Omega,
\\[3ex]
\displaystyle
\min\left\{
1,
\left(
\sum_{\substack{\mathbf m\in\Omega\\ m_2\geq1}}
|\lambda c_{\mathbf m}2^{\mathbf m\cdot J}|
\right)^{-1/d}
\right\}
\mathbf 1_{\{|x-z|\lesssim1\}},
&\text{if } e_2\notin\Omega.
\end{cases}
\end{align*}
Schur's test in $x$ and $z$ yields
\eqref{Edecay} for every
$\mathbf m\in\Omega\setminus\{e_2\}$ with $m_2\geq1$.

Suppose now that $e_2\in\Omega$. The preceding estimate also gives
\begin{align*}
\left|L_J^{\Omega}(x,z,\lambda)\right|
&\lesssim
\min\left\{
1,
|\lambda x2^{(1,1)\cdot J}|^{-1/d}
\right\}
\mathbf 1_{\{|x-z|\lesssim1\}}
\\
&\leq
\begin{cases}
|\lambda2^{(1,1)\cdot J}|^{-1/d}
\mathbf 1_{\{|x-z|\lesssim1\}},
&\text{if } |x|\geq1,
\\[1ex]
\displaystyle
\min\left\{
1,
|\lambda x2^{(1,1)\cdot J}|^{-1/d}
\right\}
\mathbf 1_{\{|x|\lesssim1\}}
\mathbf 1_{\{|z|\lesssim1\}},
&\text{if } |x|<1.
\end{cases}
\end{align*}
Choose $0<\alpha<\min\{1,1/d\}$ and set
$a=|\lambda2^{(1,1)\cdot J}|$. For $a\geq1$, the preceding kernel bound gives
\[
 \sup_x\int|L_J^\Omega(x,z,\lambda)|\,dz\lesssim1
 \quad\text{and}\quad
 \sup_z\int|L_J^\Omega(x,z,\lambda)|\,dx\lesssim a^{-\alpha},
\]
since $|x|^{-\alpha}$ is integrable on bounded intervals, uniformly
over their translates of fixed length. Schur's test for the
$T^*T$ kernel and the trivial bound for $a<1$ yield
\begin{equation*}
 \left\|\widehat{T^\Omega_J}(\lambda)\right\|_{L^2\to L^2}
 \lesssim\min\{1,a^{-\alpha/4}\}.
\end{equation*}
This also covers $d=1$.

Finally, after inserting the cutoff
\begin{equation*}
\chi\left(
\frac{\lambda x2^{(1,1)\cdot J}}{2^\ell}
\right)
\end{equation*}
arising from $\widehat{L^2_{\ell-j_2}}(\lambda)D_{-j_1}$, the same argument gives
\begin{equation*}
\left\|
\widehat{T^\Omega_J}(\lambda)
\widehat{L^2_{\ell-j_2}}(\lambda)
\right\|_{L^2\rightarrow L^2}
=
\left\|
D_{j_1}\widehat{T^\Omega_J}(\lambda)
\widehat{L^2_{\ell-j_2}}(\lambda)D_{-j_1}
\right\|_{L^2\rightarrow L^2}
\lesssim
2^{-c\ell}
\end{equation*}
for some $0<c<1/d$.

It remains to treat the $t$-independent monomials,
with exponents $(m_1,0)\in\Omega$. Since $e_1\notin\Omega$,
every such monomial satisfies $m_1\geq2$. Applying
Lemma~\ref{SteinWainger} with $n=3$ to the $(u,t_1,t_2)$-integral defining
$L_J^\Omega(x,z,\lambda)$, we retain only the nonconstant $u$-dependent
part of the phase:
\begin{equation*}
Q_{x,z}(u,\lambda)
:=
\sum_{(m_1,0)\in\Omega}
\lambda c_{(m_1,0)}2^{(m_1,0)\cdot J}
\left((u+x-z)^{m_1}-u^{m_1}\right).
\end{equation*}
Expanding
\begin{equation*}
(u+x-z)^{m_1}-u^{m_1}
=
\sum_{r=0}^{m_1-1}
\binom{m_1}{r}(x-z)^{m_1-r}u^r,
\end{equation*}
we write
\begin{equation*}
Q_{x,z}(u,\lambda)
=
\sum_{r\geq0}P_r^\lambda(x-z)u^r,
\end{equation*}
where
\begin{equation*}
P_r^\lambda(x-z)
=
\sum_{\substack{(m_1,0)\in\Omega\\m_1\geq r+1}}
\lambda c_{(m_1,0)}2^{(m_1,0)\cdot J}
\binom{m_1}{r}(x-z)^{m_1-r}.
\end{equation*}
Hence, Lemma~\ref{SteinWainger} gives
\begin{equation*}
\left|L_J^\Omega(x,z,\lambda)\right|
\lesssim
\min\left\{
1,
\left(\sum_{r\geq1}|P_r^\lambda(x-z)|\right)^{-1/d}
\right\}
\lesssim
\min\left\{1,|P_1^\lambda(x-z)|^{-1/d}\right\}.
\end{equation*}

The factor $k(u)k(u+x-z)$ in \eqref{TT*Polydeckernel} restricts $x-z$ to
a fixed bounded interval $I$. Moreover,
\begin{equation*}
\deg P_1^\lambda
\leq
\max_{(m_1,0)\in\Omega}(m_1-1)
<d.
\end{equation*}
Thus, since $1/d<1/\deg P_1^\lambda$, Lemma~\ref{sublevel} yields
\begin{align*}
&\sup_x\int_{\mathbb R}|L_J^\Omega(x,z,\lambda)|\,dz
+
\sup_z\int_{\mathbb R}|L_J^\Omega(x,z,\lambda)|\,dx
\lesssim
\int_I |P_1^\lambda(w)|^{-1/d}\,dw
\lesssim
|I|\,\|P_1^\lambda\|_{L^\infty(I)}^{-1/d}.
\end{align*}

Since $m_1\geq2$, we have
\begin{equation*}
P_1^\lambda(w)
=
\sum_{(m_1,0)\in\Omega}
\lambda c_{(m_1,0)}2^{(m_1,0)\cdot J}
\binom{m_1}{1}w^{m_1-1}.
\end{equation*}
By the coefficient comparison in Lemma~\ref{sublevel},
\begin{equation*}
\max_{\substack{\mathbf m\in\Omega\\m_2=0}}
|\lambda c_{\mathbf m}2^{\mathbf m\cdot J}|
\lesssim
\|P_1^\lambda\|_{L^\infty(I)}.
\end{equation*}
Schur's test and the $TT^*$ argument now give
\eqref{Edecay} for every $\mathbf m\in\Omega$ with $m_2=0$.

The case $T_J^\Omega=H_J^\Omega$ follows by the same argument,
since $k$ and $|k|$ satisfy the same support and smoothness bounds.
\end{proof}

\subsection*{Mean-value estimates}

We next estimate differences of the form
$\cT_J^\Omega-\cT_J^{\Omega\setminus\Theta}$,
where $\cT=\cH$ or $\cM$.
For $\ell\in\Z$, $J\in\Z^2$, and
$\mathbf n\in\Gamma$, define
$\cL^{\mathbf n}_{\ell-\mathbf n\cdot J}$ by
\begin{align}\label{LP-piece}
\cL^{\mathbf n}_{\ell-\mathbf n\cdot J}
:=
\begin{cases}
\cL^2_{\ell-j_2},
&\text{if } \mathbf n=e_2,
\\
\cL^3_{\ell-\mathbf n\cdot J-\log_2|c_{\mathbf n}|},
&\text{if } \mathbf n\neq e_2.
\end{cases}
\end{align}
Here, $\cL^2_j$ and $\cL^3_j$ are the Littlewood--Paley pieces
defined in \eqref{fdec}. For $\mathbf n\neq e_2$, the Littlewood--Paley piece
$\cL^{\mathbf n}_{\ell-\mathbf n\cdot J}$ localizes
$|\lambda c_{\mathbf n}2^{\mathbf n\cdot J}|$ to size $2^\ell$;
for $\mathbf n=e_2$, it localizes to
$|\lambda y2^{j_2}|\sim2^\ell$ in the group Fourier representation.

\begin{lemma}\label{Mean-Value-Schur}
Let $\Omega\subseteq\Gamma$ and let
$\Phi_{\Omega}$
be the corresponding polynomial phase as in \eqref{sub-augpoly}.
For fixed $J\in\Z^2$ and $\Theta\subseteq\Omega$, define $\mathcal G^{\Omega,\Theta}_Jf=G^{\Omega,\Theta}_J*_{\bH}f$, where
\begin{equation*}
G^{\Omega,\Theta}_J
=
M^\Omega_J-M^{\Omega\setminus\Theta}_J
\quad\text{or}\quad
G^{\Omega,\Theta}_J
=
H^\Omega_J-H^{\Omega\setminus\Theta}_J.
\end{equation*}

Suppose that $\Theta\neq\emptyset$ and $e_2\notin\Theta$, and let
$\mathbf n\in\Theta$ satisfy
\begin{align}\label{MVS-max-term}
|c_{\mathbf n}2^{\mathbf n\cdot J}|
=
\max_{\mathbf m\in\Theta}
|c_{\mathbf m}2^{\mathbf m\cdot J}|.
\end{align}
Then,
\begin{align}\label{MVS}
\begin{split}
\left\|
\widehat{G^{\Omega,\Theta}_J}(\lambda)
\right\|_{L^2\rightarrow L^2}
&\leq
C_{\Omega}
|\lambda c_{\mathbf n}2^{\mathbf n\cdot J}|,
\\
\left\|
\cG^{\Omega,\Theta}_J
\cL^{\mathbf n}_{\ell-\mathbf n\cdot J}
\right\|_{L^2\rightarrow L^2}
&\leq
C_{\Omega}2^\ell.
\end{split}
\end{align}

If $\Theta=\{e_2\}$, then
\begin{align}\label{y-MVS}
\left\|
\cG^{\Omega,\Theta}_J
\cL^{e_2}_{\ell-e_2\cdot J}
\right\|_{L^2\rightarrow L^2}
\leq
C_{\Omega}2^\ell.
\end{align}
\end{lemma}

\begin{proof}
If $\Theta=\emptyset$, then $G^{\Omega,\Theta}_J=0$, so we may assume
that $\Theta\neq\emptyset$.
We first consider the case
$G^{\Omega,\Theta}_J=M^{\Omega}_J-M^{\Omega\setminus\Theta}_J$.
Note that
\begin{align*}
\left[
\widehat{M^{\Omega}_J}(\lambda)\phi
\right](x)
&=
\int |k_{j_1}(x-y)|
\int
e^{-2\pi i\lambda\Phi_{\Omega}(x-y,t;y)}
|k_{j_2}(t)|dt
\phi(y)dy,
\\
\left[
\widehat{G^{\Omega,\Theta}_J}(\lambda)\phi
\right](x)
&=
\int |k_{j_1}(x-y)|
\int
e^{-2\pi i\lambda\Phi_{\Omega\setminus\Theta}(x-y,t;y)}
\\
&\qquad\qquad\times
\left(
e^{-2\pi i\lambda\Phi_{\Theta}(x-y,t;y)}-1
\right)
|k_{j_2}(t)|dt
\phi(y)dy.
\end{align*}
Here, as in \eqref{sub-augpoly},
\begin{align*}
\Phi_{\Theta}(s_1,s_2;y)
&=
\begin{cases}
\displaystyle
\sum_{\mathbf m\in\Theta}
c_{\mathbf m}s^{\mathbf m},
&\text{if } e_2\notin\Theta,
\\[1ex]
ys_2,
&\text{if } \Theta=\{e_2\},
\end{cases}
\\
\Phi_{\Omega\setminus\Theta}
&=
\Phi_{\Omega}-\Phi_{\Theta}.
\end{align*}

Suppose first that $e_2\notin\Theta$.
The mean-value estimate
$|e^{i\theta}-1|\lesssim|\theta|$ and \eqref{MVS-max-term} give
\begin{align*}
\left|
e^{-2\pi i\lambda\Phi_{\Theta}(x-y,t;y)}-1
\right|
\lesssim
|\lambda\Phi_{\Theta}(x-y,t;y)|
\lesssim
C_{\Omega}
|\lambda c_{\mathbf n}2^{\mathbf n\cdot J}|,
\end{align*}
on the support of $k_{j_1}(x-y)k_{j_2}(t)$. Therefore,
\begin{align}\label{explicitmean}
\left|
\left[
\widehat{G^{\Omega,\Theta}_J}(\lambda)\phi
\right](x)
\right|
\leq
C_{\Omega}
|\lambda c_{\mathbf n}2^{\mathbf n\cdot J}|
\int
|k_{j_1}(x-y)||\phi(y)|dy.
\end{align}
Since
\begin{equation*}
\sup_y\int |k_{j_1}(x-y)|dx
+
\sup_x\int |k_{j_1}(x-y)|dy
\lesssim1,
\end{equation*}
Schur's test gives the first inequality in \eqref{MVS}.

For the second inequality in \eqref{MVS}, by \eqref{LP-piece},
\begin{align*}
\left|
\left[
\widehat{G^{\Omega,\Theta}_J}(\lambda)
\widehat{L^{\mathbf n}_{\ell-\mathbf n\cdot J}}(\lambda)
\phi
\right](x)
\right|
&\leq
C_{\Omega}
\int
|\lambda c_{\mathbf n}2^{\mathbf n\cdot J}|
\chi\left(
\frac{\lambda c_{\mathbf n}2^{\mathbf n\cdot J}}{2^\ell}
\right)
|k_{j_1}(x-y)||\phi(y)|\,dy
\\
&\lesssim
C_{\Omega}2^\ell
\int
|k_{j_1}(x-y)||\phi(y)|\,dy.
\end{align*}
Again, Schur's test, together with \eqref{GFTOPNORM}, yields the second inequality in \eqref{MVS}.

It remains to prove \eqref{y-MVS}. Suppose that $\Theta=\{e_2\}$.
Then $\Phi_{\Theta}(x-y,t;y)=yt$, and hence
\begin{equation*}
\left|
e^{-2\pi i\lambda\Phi_{\Theta}(x-y,t;y)}-1
\right|
\lesssim
|\lambda y2^{j_2}|
\end{equation*}
on the support of $k_{j_2}(t)$. Hence,
\begin{align}\label{explicit-y-mean}
\begin{split}
\left|
\left[
\widehat{G^{\Omega,\Theta}_J}(\lambda)
\widehat{L^{e_2}_{\ell-e_2\cdot J}}(\lambda)
\phi
\right](x)
\right|
&\leq
C
\int
|\lambda y2^{j_2}|
\chi\left(
\frac{\lambda y2^{j_2}}{2^\ell}
\right)
|k_{j_1}(x-y)||\phi(y)|dy
\\
&\lesssim
2^\ell
\int
|k_{j_1}(x-y)||\phi(y)|dy.
\end{split}
\end{align}
Schur's test and \eqref{GFTOPNORM} give
\eqref{y-MVS}.

The case
$G^{\Omega,\Theta}_J=H^{\Omega}_J-H^{\Omega\setminus\Theta}_J$
follows by the same argument, since the proof uses only the support and size
properties of the kernels after taking absolute values.
\end{proof}

\subsection*{Fixed single-piece estimate}

Applying the preceding estimates to
$\cD^A\cT_J^{V\sqcup A}$ in \eqref{VUApiece},
we obtain the following single-piece $L^2$ bound.

\begin{lemma}\label{Single-L2}
Let $U\sqcup V=\Gamma$ and $A\subseteq U$.
Let $T^{V\sqcup A}_J=H^{V\sqcup A}_J$ or $M^{V\sqcup A}_J$, and let
$\cT^{V\sqcup A}_Jf=T^{V\sqcup A}_J*_{\bH}f$.
Then, for every $\mathbf n\in V\sqcup A$ and $\ell\in\Z$,
\begin{align}\label{Single-L2-N}
\left\|
\cD^A\cT^{V\sqcup A}_J
\cP^U_J\cQ^V_J
\cL^{\mathbf n}_{\ell-\mathbf n\cdot J}
\right\|_{L^2\rightarrow L^2}
\leq
C_{\Gamma}2^{-c|\ell|}.
\end{align}
Here, $c$ and $C_{\Gamma}$ are independent of the coefficients
appearing in the phase $\Phi_{\Gamma}$.
\end{lemma}

\begin{proof}
To prove \eqref{Single-L2-N}, fix $\mathbf n\in V\sqcup A$. For
$C\subseteq A$, note that
\begin{equation}\label{diff-to-single}
\cD^AT^{V\sqcup A}_J
=
\cD^C\cD^{A\setminus C}T^{V\sqcup A}_J
=
\sum_{V\sqcup C\subseteq B\subseteq V\sqcup A}
c_B\cD^C T^B_J,
\end{equation}
where $c_B\in\{1,-1\}$. Since the number of sets $B$ satisfying 
$V\sqcup C\subseteq B\subseteq V\sqcup A$
is bounded by $2^{|\Gamma|+2}$, uniformly in $C\subseteq A$, it suffices
to estimate each term in \eqref{diff-to-single} in the $L^2$ operator norm
with an appropriate choice of $C$. We take $C=\emptyset$ when
$\mathbf n\in V$ and $C=\{\mathbf n\}$ when $\mathbf n\in A$.

Moreover, $\cP_J^U$, $\cQ_J^V$, and
$\cL^{\mathbf n}_{\ell-\mathbf n\cdot J}$ are composed of
Littlewood--Paley pieces of the form $\cL^2_j$ or $\cL^3_j$, and hence
commute with each other by Lemma~\ref{LPcopy}. Since the individual
Littlewood--Paley pieces are uniformly bounded on $L^2$, we also have
\begin{equation*}
\|\cP_J^U\|_{L^2\rightarrow L^2}
+
\|\cQ_J^V\|_{L^2\rightarrow L^2}
\leq C_{\Gamma}.
\end{equation*}
Thus, in proving \eqref{Single-L2-N}, we may commute these projections and
bound the remaining $\cP_J^U$- and $\cQ_J^V$-factors by
$C_{\Gamma}$.

Suppose first that $\mathbf n\in V$. Taking $C=\emptyset$ in \eqref{diff-to-single}, it suffices to
prove
\begin{equation*}
\sup_{V\subseteq B\subseteq V\sqcup A}
\left\|
\cT^B_J\cQ_J^{\mathbf n}
\cL^{\mathbf n}_{\ell-\mathbf n\cdot J}
\right\|_{L^2\rightarrow L^2}
\leq
C_{\Gamma}2^{-c|\ell|}.
\end{equation*}
Since every such $B$ contains $\mathbf n$, Proposition~\ref{Polydec}
yields the above estimate for $\ell\geq0$. For $\ell<0$, the frequency
supports of $\cQ_J^{\mathbf n}$ and
$\cL^{\mathbf n}_{\ell-\mathbf n\cdot J}$ are disjoint for all
sufficiently negative $\ell$, while the desired estimate for the remaining finitely many values of $\ell$
follows from the trivial $L^2$ bound.
Hence, \eqref{Single-L2-N} follows for $\mathbf n\in V$.

Now suppose that $\mathbf n\in A$. Taking $C=\{\mathbf n\}$ in \eqref{diff-to-single}, it suffices to
prove
\begin{equation*}
\sup_{V\sqcup\{\mathbf n\}\subseteq B\subseteq V\sqcup A}
\left\|
\left(
\cT^B_J-\cT^{B\setminus\{\mathbf n\}}_J
\right)
\cP_J^{\mathbf n}
\cL^{\mathbf n}_{\ell-\mathbf n\cdot J}
\right\|_{L^2\rightarrow L^2}
\leq
C_{\Gamma}2^{-c|\ell|}.
\end{equation*}
For $\ell<0$, Lemma~\ref{Mean-Value-Schur} with
$\Omega=B$ and $\Theta=\{\mathbf n\}$, together with
Proposition~\ref{H2}, yields the required $2^{c\ell}$ bound.
For
$\ell\geq0$, the frequency supports of $\cP_J^{\mathbf n}$ and
$\cL^{\mathbf n}_{\ell-\mathbf n\cdot J}$ are disjoint for all
sufficiently large $\ell$, while the desired estimate for the remaining finitely many values of $\ell$
follows from the trivial $L^2$ bound.
Hence, \eqref{Single-L2-N} follows for $\mathbf n\in A$.
\end{proof}

\begin{remark*}
Lemma~\ref{Single-L2}
also applies to $\mathbf n=e_2$, for which the relevant scale is
$|\lambda y2^{j_2}|$.
For $\mathbf n\in(V\sqcup A)\setminus\{e_2\}$, the same proof gives
\begin{equation}\label{Single-L2-rep}
    \left\|
    \widehat{\cD^A T^{V\sqcup A}_J}(\lambda)
    \widehat{P_J^U}(\lambda)
    \widehat{Q_J^V}(\lambda)
    \right\|_{L^2\to L^2}
    \leq
    C_\Gamma
    \min\left\{
    |\lambda c_{\mathbf n}2^{\mathbf n\cdot J}|^c,
    |\lambda c_{\mathbf n}2^{\mathbf n\cdot J}|^{-c}
    \right\}
\end{equation}
for $\lambda\neq0$, where $0<c<1$ and $C_\Gamma$
are independent of the coefficients.
Here, $P_J^U$ and $Q_J^V$ denote the convolution kernels
of $\cP_J^U$ and $\cQ_J^V$, respectively.
\end{remark*}

\subsection*{Marcinkiewicz multiplier theorem}

We also use the following multiplier theorem; see Theorem~4
and Lemma~3 of \cite{MR1924572}.
\begin{proposition}[Marcinkiewicz multiplier theorem]\label{MMT}
Suppose that $m$ is smooth off the coordinate planes and, for every
multiindex $\alpha\in\mathbb N_0^3$,
\begin{equation}\label{MMC}
 \sup_{\xi_1\xi_2\xi_3\ne0}
 |\xi_1^{\alpha_1}\xi_2^{\alpha_2}\xi_3^{\alpha_3}
       \partial^\alpha m(\xi)|\leq C_\alpha.
\end{equation}
If $K(x)=[\mathcal F^{-1}m](x_1,x_2,x_3-2x_1x_2)$, then
$K*_{\mathbb H}$ is bounded on $L^p$, $1<p<\infty$.
For fixed $p$ its norm is controlled by finitely many of the constants
$C_\alpha$.
\end{proposition}

For the applications in Sections~\ref{sec:rank-one} and
\ref{sec:Lp}, we use the following representation of
$\widehat K(\lambda)$ for $\lambda\neq0$:
\begin{equation}\label{GFT-multiplier-representation}
 [\widehat K(\lambda)\phi](x)
 =\iint e^{2\pi i(x-y)\xi_1}
      m(\xi_1,\lambda x,\lambda/4)\phi(y)\,d\xi_1\,dy.
\end{equation}
The integrals are understood in the sense of tempered distributions.
Indeed,
\[
\mathcal F^{2,3}K(s,\eta,\tau)
=\int e^{2\pi is\xi_1}m(\xi_1,\eta+2s\tau,\tau)\,d\xi_1,
\]
and \eqref{GFTF} gives the formula, since $\eta+2s\tau=\lambda x$ at
$(s,\eta,\tau)=(x-y,\lambda(x+y)/2,\lambda/4)$.

\subsection{The low-angular part}\label{sec:L2-low-angular}

To prove \eqref{lo-angular-target-estimate}, we consider
$\mathcal H_J^\Gamma\cR_{j_1+2}^{1,\mathrm{lo}}$
in \eqref{main-decomposition}.
We first observe that $\cH^\Omega_J$ vanishes whenever the exponent set
$\Omega$ is contained in the $x$-axis.

\begin{lemma}\label{Suff-x}
Let $\Omega\subseteq\operatorname{span}\{e_1\}\cap\N_0^2$ be finite.
Then $\cH^\Omega_J=0$.
\end{lemma}
\begin{proof}
Since $e_2\notin\Omega$, \eqref{HK-space} gives
\[
H^\Omega_J(x)
=\left(\int k_{j_2}(t)\,dt\right)k_{j_1}(x_1)\delta(x_2)
\delta\left(x_3-4\sum_{(m,0)\in\Omega}c_{(m,0)}x_1^m\right)=0.
\qedhere
\]
\end{proof}

We now give a Littlewood--Paley decomposition of
$\cH_J^\Gamma\cR_{j_1+2}^{1,\mathrm{lo}}$. Set
\[
\Gamma_1:=\{(m,0)\in\Gamma\},\qquad
\Gamma_1^c:=\Gamma\setminus\Gamma_1.
\]
Here $\mathbf1=(1,1)$, and we set $c_{\mathbf1}=0$ if
$\mathbf1\notin\Gamma$. For $\mathbf n\in(\Gamma_1^c\setminus\{e_2\})\cup\{\mathbf1\}$, put
\[
d_{\mathbf n}:=
\begin{cases}
|c_{\mathbf n}|,&\text{if }\mathbf n\neq\mathbf1,\\
\max\{1,|c_{\mathbf1}|\},&\text{if }\mathbf n=\mathbf1.
\end{cases}
\]
We partition $\Z^2$ into disjoint sets $\mathcal J_{\mathbf n}$ on which
\begin{equation}\label{sizeofJn}
d_{\mathbf n}2^{\mathbf n\cdot J}
=\max_{\mathbf m\in(\Gamma_1^c\setminus\{e_2\})\cup\{\mathbf1\}}d_{\mathbf m}2^{\mathbf m\cdot J}.
\end{equation}

For a fixed $\mathbf n\in(\Gamma_1^c\setminus\{e_2\})\cup\{\mathbf1\}$, define
\begin{align}\label{low-angular-LP-piece}
\mathcal C_{J,\ell_3}
:=\mathcal L^3_{\ell_3-\mathbf n\cdot J-\log_2d_{\mathbf n}}
\quad\text{and}\quad
\mathcal L^{\mathbf n,e_1}_{J,\ell,\ell_3}
:=\mathcal C_{J,\ell_3}\mathcal R^1_{j_1-\ell}.
\end{align}
We use tildes for the fixed enlargements of these factors. For
$L=(\ell_1,\ell_2,\ell_3)$, set
\begin{equation}\label{low-angular-localized-piece}
\mathcal A^{\mathrm{lo}}_{J,L}
:=\widetilde{\mathcal C}_{J,\ell_3}\mathcal R^1_{j_1-\ell_2}
\mathcal H_J^\Gamma
\mathcal C_{J,\ell_3}\mathcal R^1_{j_1-\ell_1}.
\end{equation}
By \eqref{LP-GFT-formula}, $\mathcal C_{J,\ell_3}$ commutes with
$\mathcal H_J^\Gamma$. Thus
Lemma~\ref{LPcopy} gives
\begin{align}\label{low-angular-copies}
\mathcal A^{\mathrm{lo}}_{J,L}
&=\mathcal A^{\mathrm{lo}}_{J,L}
\widetilde{\mathcal L}^{\mathbf n,e_1}_{J,\ell_1,\ell_3}
=\widetilde{\mathcal L}^{\mathbf n,e_1}_{J,\ell_2,\ell_3}
\mathcal A^{\mathrm{lo}}_{J,L}.
\end{align}
Here
$\widetilde{\mathcal L}^{\mathbf n,e_1}_{J,\ell,\ell_3}
=\widetilde{\mathcal C}_{J,\ell_3}\widetilde{\mathcal R}^1_{j_1-\ell}$.
The index pair $(j_1,\mathbf n\cdot J)$ has rank two, since $n_2>0$.
Hence, these families and their enlargements satisfy square-function
estimates uniformly in $L$ and $d_{\mathbf n}$; see
Lemma~\ref{Lp-LP-factors}.

On the support of
$\widehat{H_J^\Gamma}(\lambda)
\widehat{R^{1,\mathrm{lo}}_{j_1+2}}(\lambda)$, we have
$|x-y|\leq2^{j_1+1}$ and $|y|\leq2^{j_1+3}$, so
$|x|<2^{j_1+4}$. Thus $\psi(x/2^{j_1+4})=1$ there.
Using \eqref{local-decomp} for the angular cutoffs on both sides,
and $\sum_{\ell_3}\mathcal C_{J,\ell_3}=I$, we obtain
\begin{equation}\label{low-angular-reconstruction}
\mathcal H_J^\Gamma\mathcal R^{1,\mathrm{lo}}_{j_1+2}
=\sum_{\ell_1\geq-2}\sum_{\ell_2\geq-4}\sum_{\ell_3\in\Z}
\mathcal A^{\mathrm{lo}}_{J,L}.
\end{equation}

We now prove the required $L^2$ decay.

\begin{proposition}\label{low-angular-L2}
For $J\in\mathcal J_{\mathbf n}$, $\ell_1\geq-2$,
$\ell_2\geq-4$, and $\ell_3\in\Z$, we have
\begin{equation}\label{low-angular-single-L2}
\left\|\mathcal A^{\mathrm{lo}}_{J,L}\right\|_{L^2\to L^2}
\leq C_\Gamma2^{-c(\ell_1+\ell_2+|\ell_3|)}.
\end{equation}
The constants $c>0$ and $C_\Gamma$ are independent of the coefficients.
\end{proposition}
\begin{proof}
For $\ell_3\geq0$, Proposition~\ref{Polydec} gives
\[
\left\|\mathcal H_J^\Gamma\mathcal C_{J,\ell_3}\right\|_{L^2\to L^2}
\leq C_\Gamma2^{-c\ell_3}.
\]
When $\mathbf n=\mathbf1$ and $|c_{\mathbf1}|<1$, we use the first
estimate in \eqref{Hdecay}; in the other cases, we use \eqref{Edecay}.

Suppose that $\ell_3<0$. By Lemma~\ref{Suff-x},
\[
\mathcal H_J^\Gamma
=\left(\mathcal H_J^\Gamma-
\mathcal H_J^{\Gamma_1\sqcup\{e_2\}}\right)
+\left(\mathcal H_J^{\Gamma_1\sqcup\{e_2\}}-
\mathcal H_J^{\Gamma_1}\right).
\]
The first difference removes the monomials whose exponents belong to $\Gamma_1^c\setminus \{e_2\}$. By \eqref{sizeofJn}, all their coefficients
after the $J$-dilation are bounded by
$d_{\mathbf n}2^{\mathbf n\cdot J}$. The proof of \eqref{MVS} therefore gives
\[
\left\|\left(\mathcal H_J^\Gamma-
\mathcal H_J^{\Gamma_1\sqcup\{e_2\}}\right)
\mathcal C_{J,\ell_3}\right\|_{L^2\to L^2}
\leq C_\Gamma2^{\ell_3}.
\]
For the second difference, the angular cutoff
$\mathcal R^1_{j_1-\ell_1}$ on the right gives
$|y|\leq2^{j_1-\ell_1+1}\leq2^{j_1+3}$. Hence, on the support
of the cutoffs,
\[
|\lambda y2^{j_2}|
\lesssim|\lambda2^{(1,1)\cdot J}|
\leq|\lambda d_{\mathbf n}2^{\mathbf n\cdot J}|
\sim2^{\ell_3}.
\]
The mean-value argument in \eqref{explicit-y-mean} gives
\[
\left\|\left(\mathcal H_J^{\Gamma_1\sqcup\{e_2\}}-
\mathcal H_J^{\Gamma_1}\right)
\mathcal C_{J,\ell_3}\mathcal R^1_{j_1-\ell_1}
\right\|_{L^2\to L^2}
\leq C_\Gamma2^{\ell_3}.
\]
Since $\widetilde{\mathcal C}_{J,\ell_3}$ and
$\mathcal R^1_{j_1-\ell_i}$, $i=1,2$, are uniformly bounded on $L^2$,
the preceding estimates give
\begin{equation}\label{locall2}
\left\|\mathcal A^{\mathrm{lo}}_{J,L}\right\|_{L^2\to L^2}
\leq C_\Gamma2^{-c|\ell_3|}.
\end{equation}

For $\lambda\neq0$, we have
\[
\left|\left[\widehat{\mathcal A^{\mathrm{lo}}_{J,L}}(\lambda)\phi\right](x)\right|
\leq C\chi\left(\frac{x}{2^{j_1-\ell_2}}\right)
\int |k_{j_1}(x-y)|
\chi\left(\frac{y}{2^{j_1-\ell_1}}\right)|\phi(y)|\,dy.
\]
Since $|k_{j_1}(x-y)|\lesssim2^{-j_1}$, the integrals of the kernel
$\chi(x/2^{j_1-\ell_2})|k_{j_1}(x-y)|\chi(y/2^{j_1-\ell_1})$
in $y$ and $x$ are bounded by $C2^{-\ell_1}$ and $C2^{-\ell_2}$,
respectively.
Schur's test and \eqref{GFTOPNORM} give
\[
\left\|\mathcal A^{\mathrm{lo}}_{J,L}\right\|_{L^2\to L^2}
\lesssim2^{-(\ell_1+\ell_2)/2}.
\]
Taking the geometric mean with \eqref{locall2}, and using
$\ell_1+\ell_2\geq-6$, proves \eqref{low-angular-single-L2}, after decreasing
$c>0$ if necessary.
\end{proof}

\subsection{Rank-two estimates}\label{sec:L2-rank-two}

To prove \eqref{rank2-target-estimate},
we first construct a Littlewood--Paley decomposition of
$\cD^A\cH_J^{V\sqcup A}\cP_J^U\cQ_J^V
\cR_{j_1+2}^{1,\mathrm{hi}}$,
appearing in the second sum of \eqref{main-decomposition}.

Suppose that $\operatorname{rank}(V\sqcup A)=2$
and choose linearly
independent $\mathbf n,\mathbf m\in V\sqcup A$. For
$L=(\ell_1,\ell_2)\in\Z^2$, set
\begin{equation}\label{rank2-LP-piece}
\mathcal L_{J,L}^{\mathbf n,\mathbf m}
:=\mathcal L^{\mathbf n}_{\ell_1-\mathbf n\cdot J}
\mathcal L^{\mathbf m}_{\ell_2-\mathbf m\cdot J}.
\end{equation}
We write $\widetilde{\mathcal L}_{J,L}^{\mathbf n,\mathbf m}$ for
the product of the enlarged factors. 

For
$\mathcal T_J^{V\sqcup A}=\mathcal H_J^{V\sqcup A}$ or
$\mathcal M_J^{V\sqcup A}$, define
\begin{equation}\label{rank2-localized-piece}
\mathcal K_{J,L}
:=\mathcal D^A\mathcal T_J^{V\sqcup A}
\mathcal P_J^U\mathcal Q_J^V
\mathcal L_{J,L}^{\mathbf n,\mathbf m}
\mathcal R^{1,\mathrm{hi}}_{j_1+2}.
\end{equation}
All the factors to the right of $\mathcal D^A\mathcal T_J^{V\sqcup A}$
commute. If neither exponent is $e_2$, both Littlewood--Paley
factors have the form $\mathcal L^3_k$ and commute with
$\mathcal D^A\mathcal T_J^{V\sqcup A}$. If one exponent is $e_2$, we use
\eqref{L2copyeq} for every term in the difference expansion.
Thus
\begin{equation}\label{rank2-copy}
\mathcal K_{J,L}
=\widetilde{\mathcal L}_{J,L}^{\mathbf n,\mathbf m}\mathcal K_{J,L}
\quad\text{and}\quad
\mathcal K_{J,L}
=\mathcal K_{J,L}\widetilde{\mathcal L}_{J,L}^{\mathbf n,\mathbf m}.
\end{equation}
The two partitions also give
\begin{equation}\label{two-parameter-reconstruction}
\mathcal D^A\mathcal T_J^{V\sqcup A}
\mathcal P_J^U\mathcal Q_J^V\mathcal R^{1,\mathrm{hi}}_{j_1+2}
=\sum_{L\in\Z^2}\mathcal K_{J,L}.
\end{equation}
The families $\{\mathcal L_{J,L}^{\mathbf n,\mathbf m}\}_J$ and their
fixed enlargements satisfy the Littlewood--Paley square-function estimates
by Lemma~\ref{lpt} and the linear independence of
$\mathbf n$ and $\mathbf m$.

\begin{proposition}\label{rank2-square-L2}
For every $J,L\in\Z^2$,
\begin{equation}\label{rank2-single-L2}
\left\|\mathcal K_{J,L}\right\|_{L^2\to L^2}
\leq C_\Gamma2^{-c(|\ell_1|+|\ell_2|)}.
\end{equation}
The same estimate holds with the angular factor omitted.
The constants are independent of the coefficients.
\end{proposition}
\begin{proof}
Apply Lemma~\ref{Single-L2} separately to $\mathbf n$ and $\mathbf m$.
The remaining Littlewood--Paley and angular factors commute and
have uniformly bounded $L^2$ norms. Hence
\[
\left\|\mathcal K_{J,L}\right\|_{L^2\to L^2}
\leq C_\Gamma\min\{2^{-c|\ell_1|},2^{-c|\ell_2|}\}
\leq C_\Gamma2^{-c'(|\ell_1|+|\ell_2|)}
\]
for $c'=c/2$. The proof is unchanged when the angular factor is
omitted.
\end{proof}

When the angular factor $\mathcal R^{1,\mathrm{hi}}_{j_1+2}$ is omitted,
the second identity in
\eqref{rank2-copy} and the corresponding decomposition still
hold. We use them to prove the $L^p$ bound for
$\mathfrak M^\Gamma$ in Section~\ref{sec:Lp}.

\section{Rank-one estimates}\label{sec:rank-one}

We now consider the remaining rank-one terms in
\eqref{main-decomposition}. For $1<p<\infty$, it remains to prove
\begin{align}\label{suff-rank1-tg}
    \left\|
        \sum_{J\in\Z^2}
        \cD^A\cH_J^{V\sqcup A}
        \cP_J^U\cQ_J^V
        \cR_{j_1+2}^{1,\mathrm{hi}}f
    \right\|_{L^p}
    &\leq C\|f\|_{L^p}
\end{align}
for the remaining terms in \eqref{main-decomposition} with
$\operatorname{rank}(V\sqcup A)=1$, where
$U\sqcup V=\Gamma$ and $A\subseteq U$ are fixed.
As in the rank-two case, the finite sums over $U\sqcup V=\Gamma$
and $A\subseteq U$ contribute only a factor depending on $\Gamma$,
which is absorbed into $C$.
We first prove $L^2$ estimates for individual pieces when
$V\sqcup A$ contains no odd--odd point. We then treat the remaining
rank-one cases under the hypotheses of Theorem~\ref{thm:A}.
The Littlewood--Paley pieces and the $L^2$ estimates below will be
used in Section~\ref{sec:Lp}. We prove \eqref{suff-rank1-tg} directly
when $V\sqcup A=\{e_2\}$ and when decay in $J$ is available.
Throughout this section, put
$U_0=U\setminus\{e_2\}$ and $V_0=V\setminus\{e_2\}$.

The cases
$V\sqcup A\subseteq\operatorname{span}\{e_1\}$
are covered by Lemma~\ref{Suff-x}.
Henceforth we assume that
$V\sqcup A\nsubseteq\operatorname{span}\{e_1\}$.

\subsection{Rank-one estimates without odd--odd points}
\label{nonoddrank1}

We distinguish three cases:
$e_2\notin V\sqcup A$, $V\sqcup A=\{e_2\}$, and
$e_2\in V\sqcup A$ with $V\sqcup A\neq\{e_2\}$.

\subsubsection{\textbf{The case $e_2\notin V\sqcup A$}}

Choose $\mathbf n=(n_1,n_2)\in V\sqcup A$ with $n_2>0$.
For $L=(\ell_1,\ell_2)\in\Z^2$, set
\[
 \cL_{J,L}^{e_1,\mathbf n}
 :=\cL^1_{\ell_1-j_1}
   \cL^{\mathbf n}_{\ell_2-\mathbf n\cdot J}.
\]
The second factor is defined in \eqref{LP-piece}, with the
coefficient dependence specified there. Since $e_1$ and $\mathbf n$ are linearly
independent, these pieces and their adjoints satisfy
the square-function estimate \eqref{lptformula}, uniformly in $L$
and the coefficients of $\Phi_{\Gamma}$.

As in \eqref{diff-to-single},
\begin{equation*}
    \cD^A\cH_J^{V\sqcup A}
    =
    \sum_{V\subseteq B\subseteq V\sqcup A}c_B\cH_J^B,
\end{equation*}
where $c_B\in\{1,-1\}$.
For every $V\subseteq B\subseteq V\sqcup A$, we have
$e_2\notin B$. Hence,
\begin{align*}
    \left[\widehat{H_J^B}(\lambda)\phi\right](x)
    &=
    \int_{\R} k_{j_1}(x-y)
    \int_{\R} e^{-2\pi i\lambda\Phi_B(x-y,t)}
    k_{j_2}(t)\,dt\,\phi(y)\,dy\\
    &=
    \int_{\R}E_J^B(x-y,\lambda)\phi(y)\,dy
    =
    \bigl(E_J^B(\cdot,\lambda)\ast\phi\bigr)(x),
\end{align*}
where
\begin{align*}
    E_J^B(s,\lambda)
    &:=
    k_{j_1}(s)\int_{\R}
    e^{-2\pi i\lambda\Phi_B(s,t)}k_{j_2}(t)\,dt,\\
    \Phi_B(s,t)
    &:=
    \sum_{\mathbf m=(m_1,m_2)\in B}
    c_{\mathbf m}s^{m_1}t^{m_2}.
\end{align*}
Here $c_{\mathbf m}$ are the coefficients of
$\Phi_\Gamma$ in \eqref{augpoly}.

Since $\widehat{H_J^B}(\lambda)$ is convolution in $x$,
it commutes with $\widehat{L^1_{\ell_1-j_1}}(\lambda)$.
The identity $\widetilde\chi\chi=\chi$ therefore gives
\[
 \cH_J^B\cL^1_{\ell_1-j_1}
 =\widetilde{\cL}^1_{\ell_1-j_1}\cH_J^B\cL^1_{\ell_1-j_1}.
\]
Summing over $B$ yields
\begin{equation}\label{L1copy}
 \cD^A\cH_J^{V\sqcup A}\cL^1_{\ell_1-j_1}
 =\widetilde{\cL}^1_{\ell_1-j_1}
   \cD^A\cH_J^{V\sqcup A}\cL^1_{\ell_1-j_1}.
\end{equation}
Since $\cL^{\mathbf n}_{\ell_2-\mathbf n\cdot J}$ is of the
form $\cL^3_k$, its commutation and support properties also give
\begin{align}\label{rank1-noodd-left-copy}
\begin{split}
 &\cD^A\cH_J^{V\sqcup A}\cL_{J,L}^{e_1,\mathbf n}
   \cP_J^U\cQ_J^V\cR_{j_1+2}^{1,\mathrm{hi}}\\
 &\qquad=\widetilde{\cL}_{J,L}^{e_1,\mathbf n}
 \cD^A\cH_J^{V\sqcup A}\cL_{J,L}^{e_1,\mathbf n}
   \cP_J^U\cQ_J^V\cR_{j_1+2}^{1,\mathrm{hi}}.
   \end{split}
\end{align}
Here $\widetilde{\cL}_{J,L}^{e_1,\mathbf n}$ is obtained by
enlarging each factor of $\cL_{J,L}^{e_1,\mathbf n}$.
The two partitions give
\begin{align}\label{rank1-noodd-reconstruction}
\begin{split}
 &\cD^A\cH_J^{V\sqcup A}\cP_J^U\cQ_J^V\cR_{j_1+2}^{1,\mathrm{hi}}\\
 &\qquad=\sum_{L\in\Z^2}\cD^A\cH_J^{V\sqcup A}
 \cL_{J,L}^{e_1,\mathbf n}\cP_J^U\cQ_J^V\cR_{j_1+2}^{1,\mathrm{hi}}.
 \end{split}
\end{align}
Define
\begin{equation}\label{rank1-noodd-piece}
 \mathcal B_{J,L}
 :=\cD^A\cH_J^{V\sqcup A}\cL_{J,L}^{e_1,\mathbf n}
   \cP_J^{U_0}\cQ_J^{V_0}.
\end{equation}
The multipliers of $\cP_J^{U_0}$ and $\cQ_J^{V_0}$ depend only on
$\lambda$, so these operators commute with the Littlewood--Paley factors. Hence
\begin{align}\label{rank1-noodd-factorization}
\begin{split}
 &\cD^A\cH_J^{V\sqcup A}\cL_{J,L}^{e_1,\mathbf n}
   \cP_J^U\cQ_J^V\cR_{j_1+2}^{1,\mathrm{hi}}\\
 &\qquad=\mathcal B_{J,L}\widetilde{\cL}_{J,L}^{e_1,\mathbf n}
   \cP_J^{U\cap\{e_2\}}\cQ_J^{V\cap\{e_2\}}
   \cR_{j_1+2}^{1,\mathrm{hi}}.
   \end{split}
\end{align}

\begin{proposition}\label{rank1-noodd-L2}
For every $J,L\in\Z^2$,
\begin{equation}\label{rank1-piece-L2}
 \|\mathcal B_{J,L}\|_{L^2\to L^2}
 \leq C_\Gamma2^{-c(|\ell_1|+|\ell_2|)},
\end{equation}
where $c,C_\Gamma>0$ are independent of $J,L$ and the coefficients.
\end{proposition}
\begin{proof}
Expand the difference as in \eqref{diff-to-single}. For each
$V\subseteq B\subseteq V\sqcup A$, the definition of $E_J^B$ gives
\[
\mathcal F[E_J^B(\cdot,\lambda)](\xi)
=\int_{\R^2}e^{-2\pi i(s\xi+\lambda\Phi_B(s,t))}
k_{j_1}(s)k_{j_2}(t)\,ds\,dt.
\]
After the change of variables $(s,t)\mapsto(2^{j_1}s,2^{j_2}t)$,
the coefficient of the monomial $s$ in the phase is $2^{j_1}\xi$,
since $e_1\notin\Gamma$. Lemma~\ref{SteinWainger} gives
\begin{equation}\label{j1-decay}
 |\mathcal F[E_J^B(\cdot,\lambda)](\xi)|
 \leq C_\Gamma|\xi2^{j_1}|^{-c}.
\end{equation}

The rank-one and parity assumptions imply that, for some fixed
$i\in\{1,2\}$, $m_i$ is even for every $\mathbf m\in B$.
Thus $\Phi_B$ is even in the corresponding variable, and the oddness
of $k_{j_i}$ gives $\mathcal F[E_J^B(\cdot,\lambda)](0)=0$.
Using this cancellation and
$|e^{-2\pi i s\xi}-1|\lesssim|\xi|2^{j_1}$ on the support of
$k_{j_1}$, we obtain
\begin{equation}\label{j1-decay-mean}
 |\mathcal F[E_J^B(\cdot,\lambda)](\xi)|
 \leq C_\Gamma\min\{|\xi2^{j_1}|,|\xi2^{j_1}|^{-c}\}.
\end{equation}
Plancherel's theorem and the finite difference expansion yield
\begin{equation}\label{L1-direction-norm}
 \|\cD^A\cH_J^{V\sqcup A}\cL^1_{\ell_1-j_1}\|_{L^2\to L^2}
 \leq C_\Gamma2^{-c|\ell_1|}.
\end{equation}

For decay in $\ell_2$, we argue as in the proof of
Lemma~\ref{Single-L2} to obtain
\[
 \|\mathcal B_{J,L}\|_{L^2\to L^2}
 \leq C_\Gamma2^{-c|\ell_2|}.
\]
Taking the geometric mean with \eqref{L1-direction-norm} proves
\eqref{rank1-piece-L2}.
\end{proof}

\subsubsection{\textbf{The case $V\sqcup A=\{e_2\}$}}

If $A=\varnothing$, then $\cD^A\cH_J^{\{e_2\}}=\cH_J^{\{e_2\}}$.
If $A=\{e_2\}$, Lemma~\ref{Suff-x} gives
\[
 \cD^A\cH_J^{\{e_2\}}
 =\cH_J^{\{e_2\}}-\cH_J^\varnothing
 =\cH_J^{\{e_2\}}.
\]
We therefore estimate the sum involving $\cH_J^{\{e_2\}}$
directly on $L^p$ by the Marcinkiewicz multiplier theorem.

\begin{proposition}\label{rank1-e2-Lp}
For every $1<p<\infty$,
\begin{equation}\label{rank1-e2-est}
 \left\|\sum_J\cH_J^{\{e_2\}}
 \cP_J^U\cQ_J^V\cR_{j_1+2}^{1,\mathrm{hi}}f\right\|_{L^p}
 \leq C_{\Gamma,p}\|f\|_{L^p}.
\end{equation}
The constant is independent of the polynomial coefficients.
\end{proposition}
\begin{proof}
Write
\begin{align}\label{rank1-rho}
 \rho_J(y,\lambda)
 ={}&[1-\psi(2^{-j_1-2}y)]
 \prod_{\mathbf m\in U_0}\psi(\lambda c_{\mathbf m}2^{\mathbf m\cdot J})
 \prod_{\mathbf m\in V_0}[1-\psi(\lambda c_{\mathbf m}2^{\mathbf m\cdot J})]
 \nonumber\\
 &\quad\times
 \begin{cases}
 \psi(\lambda y2^{j_2}),&\text{if }e_2\in U,\\
 1-\psi(\lambda y2^{j_2}),&\text{if }e_2\in V.
 \end{cases}
\end{align}
Then, for $\lambda\neq0$,
\[
 \left[\widehat{\cP_J^U\cQ_J^V\cR_{j_1+2}^{1,\mathrm{hi}}}(\lambda)
 \phi\right](x)=\rho_J(x,\lambda)\phi(x).
\]
Thus, for the $J$th summand in \eqref{rank1-e2-est},
\[
 \left[\widehat{\cH_J^{\{e_2\}}\cP_J^U\cQ_J^V
 \cR_{j_1+2}^{1,\mathrm{hi}}}(\lambda)\phi\right](x)
 =\int k_{j_1}(x-y)\widehat{k_{j_2}}(\lambda y)
       \rho_J(y,\lambda)\phi(y)\,dy.
\]
Here every exponent other than $e_2$ belongs to $U$.
Since $k_j$ is real and odd, taking the adjoint of the sum in
\eqref{rank1-e2-est} gives the multiplication factor
$\widehat{k_{j_2}}(\lambda x)\rho_J(x,\lambda)$ in each term
and yields \eqref{GFT-multiplier-representation} with multiplier
\begin{equation}\label{e2-multiplier}
 m(\xi_1,\xi_2,\xi_3)
 =\sum_J\widehat{k_{j_1}}(\xi_1)
  \widehat{k_{j_2}}(\xi_2)
  \rho_J(\xi_2/(4\xi_3),4\xi_3).
\end{equation}
Cancellation at zero and integration by parts give
\[
 |(u\partial_u)^a\widehat{k_0}(u)|
 \leq C_{a,N}\min\{|u|,|u|^{-N}\}
 \quad\text{for } u\neq0,\ a\geq0,\ \text{and }N\geq1.
\]
Consequently,
$\sum_j|(u\partial_u)^a\widehat{k_j}(u)|\leq C_{a,N}$.
The weighted derivatives of
$\rho_J(\xi_2/(4\xi_3),4\xi_3)$ are uniformly bounded,
including those of the factor depending on $\xi_2/\xi_3$.
Leibniz's rule therefore gives \eqref{MMC}.
Apply Proposition~\ref{MMT} to the adjoint on $L^{p'}$ and use
duality to obtain \eqref{rank1-e2-est}.
\end{proof}

\subsubsection{\textbf{The case $e_2\in V\sqcup A$ with $V\sqcup A\neq\{e_2\}$}}

Choose $\mathbf n=(0,n)\in(V\sqcup A)\setminus\{e_2\}$,
where $n>1$. If $e_2\in A$, then
\[
 \cD^A\cH_J^{V\sqcup A}
 =\cD^{A\setminus\{e_2\}}\cH_J^{V\sqcup A}
  -\cD^{A\setminus\{e_2\}}
     \cH_J^{(V\sqcup A)\setminus\{e_2\}}.
\]
The second term
$\cD^{A\setminus\{e_2\}}\cH_J^{(V\sqcup A)\setminus\{e_2\}}$
is treated as in the case $e_2\notin V\sqcup A$,
with $A$ replaced by $A\setminus\{e_2\}$ and the original
$\cP_J^U\cQ_J^V\cR_{j_1+2}^{1,\mathrm{hi}}$ retained.
Thus, whether $e_2\in V$ or $e_2\in A$, it remains to estimate
$\cD^{A\setminus\{e_2\}}\cH_J^{V\sqcup A}$.
Decompose it as
\[
 \cD^{A\setminus\{e_2\}}\cH_J^{V\sqcup A}
 =\sum_{\ell_1\in\Z}(\cD_J^{\ell_1}+\cE_J^{\ell_1}),
\]
where
\begin{align*}
 \cD_J^{\ell_1}
 &:=\cL^1_{\ell_1-j_1}
 \cD^{A\setminus\{e_2\}}\cH_J^{V\sqcup A}
 \sum_{|\ell_2-\ell_1|\leq10}\cL^1_{\ell_2-j_1},\\
 \cE_J^{\ell_1}
 &:=\cL^1_{\ell_1-j_1}
 \cD^{A\setminus\{e_2\}}\cH_J^{V\sqcup A}
 \sum_{|\ell_2-\ell_1|>10}\cL^1_{\ell_2-j_1}.
\end{align*}

We first consider $\cD_J^{\ell_1}$.
For $L=(\ell_1,\ell_3)\in\Z^2$, set
\[
 \cL_{J,L}^{e_1,\mathbf n}
 :=\left(\sum_{|\ell_2-\ell_1|\leq10}
           \cL^1_{\ell_2-j_1}\right)
   \cL^{\mathbf n}_{\ell_3-\mathbf n\cdot J}.
\]
Since $e_1$ and $\mathbf n$ are linearly independent, these pieces
and their fixed enlargements satisfy the Littlewood--Paley
square-function estimate
\eqref{lptformula}. Define
\begin{equation}\label{D-piece}
 \cD_J^{\ell_1,\ell_3}
 :=\cL^1_{\ell_1-j_1}
 \cD^{A\setminus\{e_2\}}\cH_J^{V\sqcup A}
 \cL_{J,L}^{e_1,\mathbf n}
 \cP_J^U\cQ_J^V\cR_{j_1+2}^{1,\mathrm{hi}}.
\end{equation}
The Littlewood--Paley decomposition and Lemma~\ref{LPcopy} give
\begin{align}
 \sum_{\ell_3\in\Z}\cD_J^{\ell_1,\ell_3}
 &=\cD_J^{\ell_1}\cP_J^U\cQ_J^V
   \cR_{j_1+2}^{1,\mathrm{hi}},\label{D-reconstruction}\\
 \cD_J^{\ell_1,\ell_3}
 &=\widetilde{\cL}_{J,L}^{e_1,\mathbf n}
   \cD_J^{\ell_1,\ell_3}.\label{D-left-copy}
\end{align}
Put
\begin{equation}\label{D-L2-piece}
 \mathcal B^D_{J,L}:=\cL^1_{\ell_1-j_1}
 \cD^{A\setminus\{e_2\}}\cH_J^{V\sqcup A}
 \cL_{J,L}^{e_1,\mathbf n}\cP_J^{U_0}\cQ_J^{V_0}.
\end{equation}
By the support properties of the Littlewood--Paley factors on the right,
\begin{equation}\label{D-factorization}
 \cD_J^{\ell_1,\ell_3}
 =\mathcal B^D_{J,L}\widetilde{\cL}_{J,L}^{e_1,\mathbf n}
 \cP_J^{U\cap\{e_2\}}\cQ_J^{V\cap\{e_2\}}
 \cR_{j_1+2}^{1,\mathrm{hi}}.
\end{equation}
The Fourier multiplier of the first factor in
$\widetilde{\cL}_{J,L}^{e_1,\mathbf n}$ equals one on
$\operatorname{supp}\chi_{\ell_2-j_1}$ whenever $|\ell_2-\ell_1|\leq10$.

\begin{proposition}\label{rank1-e2-diagonal-L2}
For every $J\in\Z^2$ and $L=(\ell_1,\ell_3)\in\Z^2$,
\begin{equation}\label{D-single-L2}
 \|\mathcal B^D_{J,L}\|_{L^2\to L^2}
 \leq C_\Gamma2^{-c(|\ell_1|+|\ell_3|)},
\end{equation}
where $c,C_\Gamma>0$ are independent of the coefficients.
\end{proposition}
\begin{proof}
Expand
\[
 \cD^{A\setminus\{e_2\}}\cH_J^{V\sqcup A}
 =\sum_{V\cup\{e_2\}\subseteq B\subseteq V\sqcup A}c_B\cH_J^B\quad\text{with }
 c_B\in\{-1,1\}.
\]
Every exponent in $B$ is vertical, and
\begin{align}\label{rank1-Fourier}
 \mathcal F[\widehat{H_J^B}(\lambda)\phi](\xi)
 =\widehat{k_{j_1}}(\xi)\int
 e^{-2\pi i\lambda\sum_{\mathbf m\in B\setminus\{e_2\}}
                         c_{\mathbf m}t^{m_2}}
 k_{j_2}(t)\widehat\phi(\xi+\lambda t)\,dt.
\end{align}
The factor $\cL^1_{\ell_1-j_1}$ on the left restricts $\xi$ to the region
$|\xi|2^{j_1}\sim2^{\ell_1}$, where
$|\widehat{k_{j_1}}(\xi)|\leq C2^{-|\ell_1|}$.
For $\lambda\neq0$, set $\eta=\xi+\lambda t$ in
\eqref{rank1-Fourier}. The kernel $K_\lambda(\xi,\eta)$ of
$\mathcal F\widehat{\cL^1_{\ell_1-j_1}\cH_J^B}(\lambda)\mathcal F^{-1}$
satisfies
\[
 |K_\lambda(\xi,\eta)|
 \leq C2^{-|\ell_1|}\frac{1}{|\lambda|}
 \left|k_{j_2}\!\left(\frac{\eta-\xi}{\lambda}\right)\right|.
\]
Thus
\[
 \sup_\xi\int |K_\lambda(\xi,\eta)|\,d\eta
 +\sup_\eta\int |K_\lambda(\xi,\eta)|\,d\xi
 \leq C2^{-|\ell_1|}.
\]
Schur's test and Plancherel's theorem give
\[
 \left\|\widehat{\cL^1_{\ell_1-j_1}\cH_J^B}(\lambda)
 \right\|_{L^2\to L^2}\leq C2^{-|\ell_1|}.
\]
Summing over $B$ and using \eqref{GFTOPNORM}, together with the
uniform $L^2$ bounds for the remaining factors, we obtain
\[
 \|\mathcal B^D_{J,L}\|_{L^2\to L^2}
 \leq C_\Gamma2^{-|\ell_1|}.
\]

For decay in $\ell_3$, we use the argument in the proof of
Lemma~\ref{Single-L2} for $\mathbf n\in(V\sqcup A)\setminus\{e_2\}$
and $\ell=\ell_3$. Together with the uniform $L^2$ bounds for
the remaining factors, this yields
\[
 \|\mathcal B^D_{J,L}\|_{L^2\to L^2}
 \leq C_\Gamma2^{-c|\ell_3|}.
\]
Taking the geometric mean gives
\[
 \|\mathcal B^D_{J,L}\|_{L^2\to L^2}
 \leq C_\Gamma2^{-c(|\ell_1|+|\ell_3|)}.
\]
\end{proof}

We next consider $\cE_J^{\ell_1}$. Expand the difference as above
and fix $V\cup\{e_2\}\subseteq B\subseteq V\sqcup A$.
Define
\begin{align*}
 \cE_J^{\ell_1,\ell_3}
 &:=\cL^1_{\ell_1-j_1}\cH_J^B
    \left(\sum_{\ell_2>\ell_1+10}\cL^1_{\ell_2-j_1}\right)
    \cL^3_{\ell_3-j_1-j_2},\\
 \cE_J^{\ell_1,\ell_2,\ell_3}
 &:=\cL^1_{\ell_1-j_1}\cH_J^B
    \cL^1_{\ell_2-j_1}\cL^3_{\ell_3-j_1-j_2}
    \quad\text{for }\ell_2<\ell_1-10.
\end{align*}
Here $\cL^3_{\ell_3-j_1-j_2}$ restricts $\lambda$ to the region
$|\lambda|2^{j_1+j_2}\sim2^{\ell_3}$. Then, we have
\begin{align}\label{E-reconstruction}
\begin{split}
 \sum_{\ell_3}\cE_J^{\ell_1,\ell_3}
 &=\cL^1_{\ell_1-j_1}\cH_J^B
   \sum_{\ell_2>\ell_1+10}\cL^1_{\ell_2-j_1},\\
 \sum_{\ell_3}\cE_J^{\ell_1,\ell_2,\ell_3}
 &=\cL^1_{\ell_1-j_1}\cH_J^B\cL^1_{\ell_2-j_1}.
\end{split} 
\end{align}
Summing over $B$ with signs $c_B$, and also over
$\ell_2<\ell_1-10$ in the second identity, recovers $\cE_J^{\ell_1}$.

For $L=(\ell,\ell_3)\in\Z^2$, set
\[
 \cL_{J,L}^{e_1,(1,1)}
 :=\cL^1_{\ell-j_1}\cL^3_{\ell_3-j_1-j_2}.
\]
Since $e_1$ and $(1,1)$ are linearly independent, these pieces and
their adjoints satisfy \eqref{lptformula}.
For $L=(\ell_1,\ell_3)$, Lemma~\ref{LPcopy} gives
\begin{equation}\label{E-left-copy}
 \cE_J^{\ell_1,\ell_3}
 =\widetilde{\cL}_{J,L}^{e_1,(1,1)}\cE_J^{\ell_1,\ell_3}
 \quad\text{and}\quad
 \cE_J^{\ell_1,\ell_2,\ell_3}
 =\widetilde{\cL}_{J,L}^{e_1,(1,1)}\cE_J^{\ell_1,\ell_2,\ell_3}.
\end{equation}

By \eqref{rank1-Fourier}, with $\eta=\xi+\lambda t$ and $\lambda\neq0$,
we have
\begin{equation}\label{E-Fourier-action}
\begin{aligned}
 &\mathcal F\!\left[
 \widehat{\cL^1_{\ell_1-j_1}\cH_J^B
 \cL^1_{\ell_2-j_1}\cL^3_{\ell_3-j_1-j_2}}(\lambda)\phi
 \right](\xi)
 =\chi_{\ell_1-j_1}(\xi)
 \chi_{\ell_3-j_1-j_2}(\lambda)\widehat{k_{j_1}}(\xi)\\
 &\qquad\quad\times\int
 e^{-2\pi i\lambda\sum_{\mathbf m\in B\setminus\{e_2\}}
 c_{\mathbf m}((\eta-\xi)/\lambda)^{m_2}}
 k_{j_2}\!\left(\frac{\eta-\xi}{\lambda}\right)
 \chi_{\ell_2-j_1}(\eta)\widehat\phi(\eta)\,\frac{d\eta}{|\lambda|}.
\end{aligned}
\end{equation}
The supports of the three Littlewood--Paley factors and $k_{j_2}$ imply
\begin{equation}\label{sizeDIAG}
 |\xi|\sim2^{\ell_1-j_1},\quad
 |\eta|\sim2^{\ell_2-j_1},\quad\text{and}\quad
 |\eta-\xi|\sim|\lambda|2^{j_2}\sim2^{\ell_3-j_1}.
\end{equation}
If $\ell_2>\ell_1+10$, then $|\eta|\sim|\eta-\xi|$, so
$|\ell_2-\ell_3|\leq C_0$ for a fixed constant $C_0$.
The enlarged Littlewood--Paley factor
$\widetilde{\cL}^1_{\ell_3-j_1}$ therefore gives the identity
\begin{align}\label{upper-E-localization}
 \cE_J^{\ell_1,\ell_3}
 ={}&\cL^1_{\ell_1-j_1}\cH_J^B
 \left(\sum_{\ell_2>\ell_1+10}\cL^1_{\ell_2-j_1}\right)
 \widetilde{\cL}^1_{\ell_3-j_1}
 \cL^3_{\ell_3-j_1-j_2}.
\end{align}
In particular, the original sum over $\ell_2>\ell_1+10$ is retained.
The corresponding identities on the right are
\begin{align}\label{E-right-copy}
\begin{split}
 \cE_J^{\ell_1,\ell_3}
 &=\cE_J^{\ell_1,\ell_3}
   \widetilde{\cL}^1_{\ell_3-j_1}
   \widetilde{\cL}^3_{\ell_3-j_1-j_2},\\
 \cE_J^{\ell_1,\ell_2,\ell_3}
 &=\cE_J^{\ell_1,\ell_2,\ell_3}
   \widetilde{\cL}^1_{\ell_2-j_1}
   \widetilde{\cL}^3_{\ell_3-j_1-j_2}.
\end{split}
\end{align}
Multiplication on the right by
$\cP_J^U\cQ_J^V\cR_{j_1+2}^{1,\mathrm{hi}}$ preserves these
identities, with the enlarged pieces to the left of this product.

\begin{proposition}\label{rank1-E-L2}\label{rank1-e2-offdiagonal-L2}
For every $J\in\Z^2$ and $\ell_1,\ell_3\in\Z$,
\begin{align}
 \|\cE_J^{\ell_1,\ell_3}\|_{L^2\to L^2}
 &\leq C_\Gamma2^{-c(|\ell_1|+|\ell_3|)},\label{E-upper-single-L2}\\
 \|\cE_J^{\ell_1,\ell_2,\ell_3}\|_{L^2\to L^2}
 &\leq C_\Gamma2^{-c(|\ell_1|+|\ell_3|+\ell_1-\ell_2)},
 \quad\ell_2<\ell_1-10.\label{E-lower-single-L2}
\end{align}
The constants $c,C_\Gamma>0$ are independent of the coefficients.
\end{proposition}
\begin{proof}
The cancellation and smoothness of $k_{j_1}$ give
\[
 \left|\chi(2^{j_1-\ell_1}\xi)\widehat{k_{j_1}}(\xi)\right|
 \leq C2^{-|\ell_1|}.
\]
Since $\sum_{\ell_2>\ell_1+10}\chi_{\ell_2-j_1}(\eta)$ is uniformly
bounded, Schur's test applied to \eqref{E-Fourier-action}, together
with Plancherel's theorem and \eqref{GFTOPNORM}, gives
\begin{equation}\label{offdigl1}
 \|\cE_J^{\ell_1,\ell_3}\|_{L^2\to L^2},\quad
 \|\cE_J^{\ell_1,\ell_2,\ell_3}\|_{L^2\to L^2}
 \leq C2^{-|\ell_1|}.
\end{equation}
If $\ell_3>0$, Proposition~\ref{Polydec} gives
$\|\cH_J^B\cL^3_{\ell_3-j_1-j_2}\|_{L^2\to L^2}
\leq C_\Gamma2^{-c\ell_3}$ because $e_2\in B$.
All remaining Littlewood--Paley factors have uniformly bounded
$L^2$ norms. If $\ell_3\leq0$, the support conditions in
\eqref{sizeDIAG} for $\ell_2>\ell_1+10$ give
$\ell_1\leq\ell_3+C_0$, and the right-hand side of
\eqref{offdigl1} is at most $C2^{\ell_3}$.
Taking geometric means yields
\begin{equation}\label{offdig-l+}
 \|\cE_J^{\ell_1,\ell_3}\|_{L^2\to L^2}
 \leq C_\Gamma2^{-c(|\ell_1|+|\ell_3|)}.
\end{equation}

If $\ell_2<\ell_1-10$, then \eqref{sizeDIAG} gives
$|\ell_1-\ell_3|\leq C_0$.
Thus \eqref{offdigl1} bounds the norm by
$C2^{-(|\ell_1|+|\ell_3|)/2}$.
For decay in $\ell_1-\ell_2$, use $|k_{j_2}|\leq C2^{-j_2}$
and the support condition $|\lambda|2^{j_1+j_2}\sim2^{\ell_3}$.
Since the remaining factors are uniformly bounded, the kernel in
\eqref{E-Fourier-action} is bounded in absolute value by
\[
 \frac{C2^{-j_2}}{|\lambda|}\leq C2^{j_1-\ell_3}.
\]
By \eqref{sizeDIAG}, the integrals of its
absolute value in $\eta$ and $\xi$ are at most $C2^{\ell_2-\ell_3}$ and
$C2^{\ell_1-\ell_3}$, respectively. Schur's test, Plancherel's
theorem, and \eqref{GFTOPNORM} therefore give
\[
 \|\cE_J^{\ell_1,\ell_2,\ell_3}\|_{L^2\to L^2}
 \leq C2^{(\ell_1+\ell_2)/2-\ell_3}
 \leq C2^{-(\ell_1-\ell_2)/2}.
\]
Combining the two bounds yields
\begin{equation}\label{offdig-l-}
 \|\cE_J^{\ell_1,\ell_2,\ell_3}\|_{L^2\to L^2}
 \leq C_\Gamma2^{-c(|\ell_1|+|\ell_3|+\ell_1-\ell_2)}.
\end{equation}

This proves both estimates.
\end{proof}

\subsection{Rank-one estimates for Theorem~\ref{thm:A}}

Throughout this subsection we assume the sufficient conditions of
Theorem~\ref{thm:A}.
To treat the remaining cases, we introduce
the Heisenberg Newton polygon.

\begin{definition}
The convex hull of a finite nonempty set $X\subseteq\R^2$
is the set of all convex combinations of points in $X$:
\begin{align*}
    \operatorname{conv}(X)
    :=
    \left\{
    \sum_{i=1}^k\theta_i p_i:
    k\in\N,\ p_i\in X,\ \theta_i\geq0,\ 
    \sum_{i=1}^k\theta_i=1
    \right\}.
\end{align*}
A point $\mathbf v\in X$ is called a vertex of
$\operatorname{conv}(X)$ if
\[
    \mathbf v\notin
    \operatorname{conv}(X\setminus\{\mathbf v\}),
\]
where we use the convention
$\operatorname{conv}(\varnothing)=\varnothing$.
\end{definition}

For the polarized polynomial $P_\Lambda$, define the Heisenberg
Newton polygon by
\[
    N_{\bH}(\Lambda)
    :=
    \operatorname{conv}\bigl(\Lambda\cup\{(1,1)\}\bigr).
\]
Since $\operatorname{rank}(V\sqcup A)=1$, the set $V\sqcup A$
lies on a line through the origin.

Suppose that $V\sqcup A$ is contained in a non-diagonal edge
of $N_{\bH}(\Lambda)$ whose extension passes through the origin.
Then the hypotheses of Theorem~\ref{thm:A} imply that
$V\sqcup A$ contains no odd--odd point.
This case was treated in Section~\ref{nonoddrank1}. We therefore assume that
$V\sqcup A$ contains an odd--odd point.

\begin{samepage}
It remains to consider the following two cases:
\begin{itemize}
    \item[(1)]
    $V\sqcup A\neq\{(1,1)\}$ and $V\sqcup A$ is not
    contained in any edge of $N_{\bH}(\Lambda)$ whose
    extension passes through the origin.

    \item[(2)]
    $V\sqcup A=\{(1,1)\}$ or $V\sqcup A$ is contained
    in a diagonal edge of $N_{\bH}(\Lambda)$.
\end{itemize}
\end{samepage}

\subsubsection{\textbf{Case (1): Estimates on dual cones}}
We introduce the dual cone
associated with a vertex of a convex hull.

\begin{definition}
Let $X\subseteq\R^2$ be a finite nonempty set.
For a vertex $\mathbf v$ of $\operatorname{conv}(X)$,
its dual cone is defined by
\begin{equation}
    \mathbf v^*
    :=
    \left\{
    \mathbf x\in\R^2:
    \langle\mathbf v-\mathbf w,\mathbf x\rangle\geq0
    \quad\text{for all }\mathbf w\in\operatorname{conv}(X)
    \right\}.
\end{equation}
\end{definition}

The following lemma shows that the dual cones associated with
the vertices of $\operatorname{conv}(X)$ cover $\R^2$.

\begin{lemma}\label{Jdecom1}
Let $X\subseteq\R^2$ be a finite nonempty set, and let $V(X)$
denote the set of vertices of $\operatorname{conv}(X)$.
Then
\[
    \R^2=\bigcup_{\mathbf v\in V(X)}\mathbf v^*.
\]
\end{lemma}

\begin{proof}
Fix $\mathbf x\in\R^2$ and define
$F_{\mathbf x}(\mathbf s):=\langle\mathbf s,\mathbf x\rangle$.
Since $X$ is finite and $F_{\mathbf x}$ is linear,
\[
    M:=\max_{\mathbf w\in X}F_{\mathbf x}(\mathbf w)
    =
    \max_{\mathbf w\in\operatorname{conv}(X)}
    F_{\mathbf x}(\mathbf w).
\]
Set
\[
    Y:=\{\mathbf w\in X:F_{\mathbf x}(\mathbf w)=M\}.
\]
Then $Y$ is finite and nonempty.
The convex hull $\operatorname{conv}(Y)$ has a vertex.
Indeed, otherwise we could successively remove all points of $Y$
without changing its convex hull, contradicting
$\operatorname{conv}(Y)\neq\varnothing$.
Choose such a vertex $\mathbf v\in Y$.

We claim that $\mathbf v$ is also a vertex of
$\operatorname{conv}(X)$.
Otherwise, we could write
\[
    \mathbf v=\sum_{i=1}^n\theta_i\mathbf w_i
    \quad\text{with }
    \mathbf w_i\in X\setminus\{\mathbf v\},
    \quad \theta_i>0,
    \quad\text{and}\quad \sum_{i=1}^n\theta_i=1.
\]
Since
\[
    M=F_{\mathbf x}(\mathbf v)
    =\sum_{i=1}^n\theta_iF_{\mathbf x}(\mathbf w_i)
\]
and $F_{\mathbf x}(\mathbf w_i)\leq M$ for every $i$,
we have $F_{\mathbf x}(\mathbf w_i)=M$ for every $i$.
Thus, all $\mathbf w_i$ belong to $Y$, which gives
\[
    \mathbf v\in\operatorname{conv}(Y\setminus\{\mathbf v\}).
\]
This contradicts the choice of $\mathbf v$.
Hence, $\mathbf v\in V(X)$.

Finally, since $\mathbf v\in Y$,
\[
    \langle\mathbf v-\mathbf w,\mathbf x\rangle
    =
    M-F_{\mathbf x}(\mathbf w)
    \geq0
    \qquad
    \text{for all }\mathbf w\in\operatorname{conv}(X).
\]
Therefore, $\mathbf x\in\mathbf v^*$, proving the lemma.
\end{proof}

By Lemma~\ref{Jdecom1},
\[
    \Z^2
    =
    \bigcup_{\mathbf m\in V(\Lambda\cup\{(1,1)\})}
    \bigl(\mathbf m^*\cap\Z^2\bigr).
\]
Fix an ordering of the vertices
$\mathbf m\in V(\Lambda\cup\{(1,1)\})$.
Let $Z_{\mathbf m}$ consist of the lattice points in $\mathbf m^*$
which do not belong to any earlier cone. Then
$\Z^2=\bigsqcup_{\mathbf m}Z_{\mathbf m}$.
All sums over the dual cones below are restricted to these sets.

Since $N_{\bH}(\Lambda)$ has at most $|\Lambda|+1$ vertices,
it suffices in case (1) to prove
\begin{equation}\label{Suff-A-Inter}
    \left\|
    \sum_{J\in Z_{\mathbf m}}
    \cD^A\cH^{V\sqcup A}_J
    \cP_J^U\cQ_J^V
    \cR^{1,\mathrm{hi}}_{j_1+2}
    \right\|_{L^p\to L^p}
    \leq C_{P_\Lambda}
\end{equation}
for each $\mathbf m\in V(\Lambda\cup\{(1,1)\})$.
Here, the constant $C_{P_\Lambda}$ may depend on the nonzero
coefficients of $P_\Lambda$ and on $p$.

Fix such a vertex $\mathbf m$.
By the definition of the dual cone,
\begin{equation}\label{dual-size}
    \mathbf n\cdot J\leq\mathbf m\cdot J
\end{equation}
for every $J\in\mathbf m^*$ and
$\mathbf n\in N_{\bH}(\Lambda)$.

Since $\operatorname{rank}(V\sqcup A)=1$ and $V\sqcup A$ contains
an odd--odd point,
we have $e_2\notin V\sqcup A$, and hence $e_2\in U$.
Thus, on the common support of the multipliers of $\cP_J^{e_2}$
and $\cR^{1,\mathrm{hi}}_{j_1+2}$, we have
\begin{equation}\label{localyrest}
    |\lambda2^{(1,1)\cdot J}|
    \lesssim|\lambda y2^{j_2}|
    \lesssim1.
\end{equation}

Let $T_J$
be the convolution kernel of
\[
    \cT_J
    :=
    \cD^A\cH^{V\sqcup A}_J
    \cP_J^U\cQ_J^V
    \cR^{1,\mathrm{hi}}_{j_1+2},
\]
so that $\cT_Jf=T_J*_{\bH}f$.
For the vertex $\mathbf m\in \Lambda\cup\{(1,1)\}$ and every
$\mathbf n\in V\sqcup A$, we have
\begin{equation}\label{nonedge}
    \|\widehat{T_J}(\lambda)\|_{L^2\to L^2}
    \leq
    C_{P_\Lambda}
    \min\left\{
        1,
        |\lambda2^{\mathbf n\cdot J}|^c,
        |\lambda2^{\mathbf m\cdot J}|^{-c}
    \right\}
\end{equation}
for some $0<c<1$.

Since $e_2\notin V\sqcup A$, \eqref{Single-L2-rep}
and the trivial $L^2$ bound for
$\cR^{1,\mathrm{hi}}_{j_1+2}$ give the first two bounds
and also the third when $\mathbf m\in V$,
with the coefficient dependence absorbed into $C_{P_\Lambda}$.
If $\mathbf m=(1,1)$, the third bound follows from
\eqref{localyrest} and the trivial $L^2$ bound.

It remains to obtain the third bound
when $\mathbf m\in U\setminus\{(1,1)\}$.
The cutoff $\cP_J^{\mathbf m}$ gives
$\widehat{T_J}(\lambda)=0$ unless
\[
    |\lambda c_{\mathbf m}2^{\mathbf m\cdot J}|\leq2.
\]
Since $c_{\mathbf m}\neq0$, the trivial $L^2$ bound yields the desired bound.

Suppose first that
$\operatorname{rank}((V\sqcup A)\cup\{\mathbf m\})=2$.
Choose $\mathbf n\in V\sqcup A$.
Then $\mathbf n$ and $\mathbf m$ are linearly independent.
For $L=(\ell_1,\ell_2)\in\Z^2$, set
\begin{equation}\label{vertex-LP-piece}
 \cL_{J,L}:=\cL^3_{\ell_1-\mathbf n\cdot J}
             \cL^3_{\ell_2-\mathbf m\cdot J}.
\end{equation}
The scales of these pieces do not involve the coefficients. Linear independence gives
\eqref{lptformula}, uniformly in $L$.
Both factors have the form $\cL^3_k$ and commute with $\cT_J$.
Lemma~\ref{LPcopy} therefore gives
\begin{align}\label{vertex-rank2-copy}
 \cT_J\cL_{J,L}
 =\widetilde{\cL}_{J,L}\cT_J\cL_{J,L}
 =\cT_J\cL_{J,L}\widetilde{\cL}_{J,L}.
\end{align}
The two partitions also give
\begin{equation}\label{vertex-reconstruction}
 \cT_J=\sum_{L\in\Z^2}\cT_J\cL_{J,L}.
\end{equation}

\begin{proposition}\label{rank1-vertex-rank2-L2}
For $J\in Z_{\mathbf m}$ and $L\in\Z^2$,
\begin{equation}\label{intermediate-rank2}
 \|\cT_J\cL_{J,L}\|_{L^2\to L^2}
 \leq C_{P_\Lambda}2^{-c(|\ell_1|+|\ell_2|)}.
\end{equation}
\end{proposition}
\begin{proof}
By \eqref{dual-size}, the operator vanishes unless
$\ell_1\leq\ell_2+C_0$ for a fixed $C_0$.
By the support conditions of the factors in
\eqref{vertex-LP-piece}, \eqref{nonedge} gives
\begin{align*}
 \|\cT_J\cL_{J,L}\|_{L^2\to L^2}
 &\leq C_{P_\Lambda}
 \min\{1,2^{c\ell_1},2^{-c\ell_2}\}
 \mathbf1_{\{\ell_1\leq\ell_2+C_0\}}\\
 &\lesssim C_{P_\Lambda}
 2^{-\frac c2(|\ell_1|+|\ell_2|)}.
\end{align*}
Decreasing $c$ gives \eqref{intermediate-rank2}.
\end{proof}

\begin{proposition}\label{rank1-vertex-rank1-Lp}
If $\operatorname{rank}((V\sqcup A)\cup\{\mathbf m\})=1$, then
\[
 \left\|\sum_{J\in Z_{\mathbf m}}\cT_J\right\|_{L^p\to L^p}
 \leq C_{p,P_\Lambda}\quad\text{for } 1<p<\infty.
\]
\end{proposition}
\begin{proof}
Choose $\mathbf n\in(V\sqcup A)\setminus\{\mathbf m\}$.
Such a choice is possible: otherwise
$V\sqcup A=\{\mathbf m\}$, and since this set contains
an odd--odd point, the vertex condition in
Theorem~\ref{thm:A} would force $\mathbf m=(1,1)$,
contrary to case (1).

We claim that for every $J\in\mathbf m^*$ with $J\neq0$,
\begin{equation}\label{strictdual}
    (\mathbf m-\mathbf n)\cdot J>0.
\end{equation}
Suppose that $(\mathbf m-\mathbf n)\cdot J=0$
for some $J\in\mathbf m^*\setminus\{0\}$.
Since $\mathbf m$ and $\mathbf n$ are distinct and lie
on the same line through the origin, we have
$\mathbf m\cdot J=\mathbf n\cdot J=0$.
The line $E_J=\{\mathbf v:\mathbf v\cdot J=0\}$
therefore contains $V\sqcup A$.
Since $J\in\mathbf m^*$, \eqref{dual-size} gives
\[
    \mathbf v\cdot J\leq\mathbf m\cdot J=0
    \quad
    \text{for every }\mathbf v\in N_{\bH}(\Lambda).
\]
Thus, $N_{\bH}(\Lambda)$ lies in the closed half-plane
$\{\mathbf v:\mathbf v\cdot J\leq0\}$, whose boundary is $E_J$.

Since $N_{\bH}(\Lambda)$ is convex and compact,
$E_J\cap N_{\bH}(\Lambda)$ is either a point or a line segment.
The intersection $E_J\cap N_{\bH}(\Lambda)$ contains the distinct points
$\mathbf m$ and $\mathbf n$, so it is an edge of $N_{\bH}(\Lambda)$.
The edge $E_J\cap N_{\bH}(\Lambda)$ contains $V\sqcup A$, and its containing line
$E_J$ passes through the origin, contrary to case (1).
Together with \eqref{dual-size}, this contradiction proves
\eqref{strictdual}.

By \eqref{strictdual}, the function
$J\mapsto(\mathbf m-\mathbf n)\cdot J$
has a positive minimum on the compact set
$\{J\in\mathbf m^*:\|J\|_1=1\}$.
Since there are only finitely many possible choices of
$\mathbf m$ and $\mathbf n$, these minima have a common
positive lower bound $d_\Lambda$.
For $J\in\mathbf m^*\setminus\{0\}$, applying this bound
to $J/\|J\|_1$ and multiplying by $\|J\|_1$ gives
\begin{equation}\label{Inter-tg-5}
    (\mathbf m-\mathbf n)\cdot J
    \geq d_\Lambda\|J\|_1
    =d_\Lambda(|j_1|+|j_2|).
\end{equation}
The same estimate holds trivially for $J=0$.

By \eqref{nonedge}, we have
\begin{align*}
    \|\widehat{T_J}(\lambda)\|_{L^2\to L^2}
    \leq
    C_{P_\Lambda}
    \left(
    |\lambda2^{\mathbf m\cdot J}|^{-c}
    |\lambda2^{\mathbf n\cdot J}|^c
    \right)^{1/2}
    =
    C_{P_\Lambda}2^{-\frac c2(\mathbf m-\mathbf n)\cdot J}.
\end{align*}
Proposition~\ref{H2} and \eqref{Inter-tg-5} therefore yield
\begin{equation}\label{Inter-tg-3}
    \|\cT_J\|_{L^2\to L^2}
    \leq
    C_{P_\Lambda}
    2^{-\frac c2(\mathbf m-\mathbf n)\cdot J}
    \leq
    C_{P_\Lambda}2^{-c'(|j_1|+|j_2|)},
\end{equation}
where $c'=cd_\Lambda/2>0$. The trivial bounds
$\|\cT_J\|_{L^q\to L^q}\leq C_{\Gamma,q}$
hold uniformly in $J$ for every $1<q<\infty$.
Interpolating these bounds with \eqref{Inter-tg-3} gives
\[
    \|\cT_J\|_{L^p\to L^p}
    \leq
    C_{P_\Lambda}2^{-c_p(|j_1|+|j_2|)}
\]
for some $c_p>0$.
Therefore,
\[
    \left\|
    \sum_{J\in Z_{\mathbf m}}\cT_J
    \right\|_{L^p\to L^p}
    \leq
    C_{P_\Lambda}
    \sum_{J\in Z_{\mathbf m}}
    2^{-c_p(|j_1|+|j_2|)}
    \lesssim C_{P_\Lambda},
\]
which proves \eqref{Suff-A-Inter}.
\end{proof}

\subsubsection{\textbf{Case (2): The diagonal case}}\label{SD}

Choose $\mathbf n=(n,n)\in V\sqcup A$ with $n$ odd.
If $\mathbf1\in V\sqcup A$, take $n=1$; the construction and
estimates below then require no edge assumption.
For $L=(\ell_1,\ell_2)\in\Z^2$, set
\begin{equation}\label{diagonal-LP-piece}
    \cL_{J,L}
    :=\cL^3_{\ell_1-\mathbf n\cdot J}\cL^2_{\ell_2-j_2}.
\end{equation}
Let $S_{J,L}$ be the convolution kernel of
\[
    \cD^A\cH^{V\sqcup A}_J
    \cP_J^U\cQ_J^V
    \cL_{J,L}
    \cR^{1,\mathrm{hi}}_{j_1+2},
\]
and define
\[
    \cS_{J,L}f:=S_{J,L}*_{\bH}f.
\]
By \eqref{localyrest}, $\cS_{J,L}=0$ unless
$\ell_2\leq C_0$ for some fixed $C_0>0$.

Since $\mathbf n$ and $e_2$ are linearly independent,
these pieces and their fixed enlargements satisfy \eqref{lptformula}.
Lemma~\ref{LPcopy} gives
\begin{equation}\label{diagonal-copy}
 \cS_{J,L}=\widetilde{\cL}_{J,L}\cS_{J,L}
          =\cS_{J,L}\widetilde{\cL}_{J,L}.
\end{equation}
For the identity on the left, apply \eqref{L2copyeq} to the
$\cL^2$ factor.  The other projection factors to the right of $\cD^A\cH^{V\sqcup A}_J$  act by
multiplication in $y$ and preserve the same support.
Also,
\begin{equation}\label{diagonal-reconstruction}
 \cD^A\cH_J^{V\sqcup A}\cP_J^U\cQ_J^V
 \cR_{j_1+2}^{1,\mathrm{hi}}
 =\sum_{L\in\Z^2}\cS_{J,L}.
\end{equation}

\begin{proposition}\label{diagonal-square-L2}
There exist $c_1,c_2>0$ such that, for every $J,L\in\Z^2$
with $\ell_2\leq C_0$,
\begin{equation}\label{Diagonal-tg-1}
 \|\cS_{J,L}\|_{L^2\to L^2}
 \leq C_{P_\Lambda}2^{-c_1|\ell_1|+c_2\ell_2}.
\end{equation}
\end{proposition}

\begin{remark}\label{diagonal-corollary-uniform}
For $n=1$, \eqref{Single-L2-rep} and the proof below give
constants depending only on $\Gamma$ and $c_{\mathbf1}$.
Under the sufficient condition of Corollary~\ref{cor:C}, the
original polynomial $P$ has no odd--odd exponent. Thus
$P(t)+2t_1t_2$ has $\mathbf1$ as its only odd--odd exponent,
with coefficient $2$ by \eqref{DH-Polar}, so
$c_{\mathbf1}=1/2$ in \eqref{augpoly}.
For the remaining rank-one sets $V\sqcup A$, Section~\ref{nonoddrank1} applies
when $\mathbf1\notin V\sqcup A$; otherwise, \eqref{Diagonal-tg-1}
holds with $C_\Gamma$ in place of $C_{P_\Lambda}$, uniformly in
the coefficients of $P$.

Allowing odd--odd diagonal exponents other than $\mathbf1$ in
the original polynomial $P$ also requires uniform estimates for
terms containing such an exponent but not $\mathbf1$; these are
not covered by Section~\ref{nonoddrank1}.
In fact, when an odd--odd exponent is allowed, the necessity
argument in Section~\ref{sec:corollary-necessity} shows that
no bound can hold uniformly in the coefficients of $P$.
\end{remark}

\begin{proof}[Proof of Proposition~\ref{diagonal-square-L2}]
Using the trivial $L^2$ bounds in \eqref{Edecay}, we may decrease the decay
exponents in Lemma~\ref{Single-L2}, \eqref{Single-L2-rep},
and Proposition~\ref{Polydec} to a common exponent
$0<c<1$, depending only on $\Lambda$.
We fix this $c$ throughout the proof.

The decay in $\ell_1$ follows from
Lemma~\ref{Single-L2} with $\mathbf n\in V\sqcup A$:
\begin{equation}\label{digell1}
    \|\cS_{J,L}\|_{L^2\to L^2}
    \leq C_{P_\Lambda}2^{-c|\ell_1|},
\end{equation}
where the coefficient dependence is absorbed into $C_{P_\Lambda}$.
We next establish decay as $\ell_2\to-\infty$.

If $n=1$, the frequency localization of $\cL_{J,L}$
and \eqref{localyrest} imply
$\ell_1\leq\ell_2+C_0$, after increasing $C_0$ if necessary.
Thus, \eqref{digell1} gives
\[
    \|\cS_{J,L}\|_{L^2\to L^2}
    \leq C_{P_\Lambda}2^{-c|\ell_1|}\mathbf 1_{\{\ell_1\leq\ell_2+C_0\}}
    \leq C_{P_\Lambda}2^{c\ell_1}\mathbf 1_{\{\ell_1\leq\ell_2+C_0\}}
    \lesssim C_{P_\Lambda}2^{c\ell_2}.
\]
Combining this with \eqref{digell1} proves
\eqref{Diagonal-tg-1} with $c_1=c_2=c/2$.

Suppose now that $n>1$.
Then $V\sqcup A$ is contained in a diagonal edge with
endpoints $(1,1)$ and $\mathbf M=(M,M)$.
The vertex condition in Theorem~\ref{thm:A} implies that
$M$ is even.
Since $n$ is odd, we have $n<M$.

We claim that
\begin{equation}\label{maxenddia}
    \|\widehat{S_{J,L}}(\lambda)\|_{L^2\to L^2}
    \leq C_{P_\Lambda}|\lambda2^{\mathbf M\cdot J}|^{-c}.
\end{equation}
Indeed, $\mathbf M\in\Lambda\subseteq U\sqcup V$.
If $\mathbf M\in V$, \eqref{maxenddia} follows from
Proposition~\ref{Polydec}.
If $\mathbf M\in U$, the cutoff $\cP_J^{\mathbf M}$
restricts $\lambda$-support to the region   $|\lambda c_{\mathbf M}2^{\mathbf M\cdot J}|\leq2$.
Since $c_{\mathbf M}\neq0$, the trivial $L^2$ bound
yields \eqref{maxenddia}.

Set
\[
    \theta:=\frac{M-1}{M+n-2}\in(0,1)
    \quad\text{and}\quad
    \delta:=\frac{c(M-n)}{M+n-2}>0.
\]
By \eqref{localyrest} and the localization of $\cL^2_{\ell_2-j_2}$,
\[
 \widehat{S_{J,L}}(\lambda)=0
 \quad\text{unless}\quad
 |\lambda2^{(1,1)\cdot J}|\leq C2^{\ell_2},
\]
where $C>0$ is fixed.
Combining this support condition with \eqref{maxenddia}
and \eqref{Single-L2-rep}, we obtain
\begin{align*}
    \|\widehat{S_{J,L}}(\lambda)\|_{L^2\to L^2}
    &\leq
    C_{P_\Lambda}
    |\lambda2^{\mathbf n\cdot J}|^{c\theta}
    |\lambda2^{\mathbf M\cdot J}|^{-c(1-\theta)}
    \mathbf{1}_{\{
        |\lambda2^{(1,1)\cdot J}|\leq C2^{\ell_2}
    \}}
    \\
    &=
    C_{P_\Lambda}
    |\lambda2^{(1,1)\cdot J}|^\delta
    \mathbf{1}_{\{
        |\lambda2^{(1,1)\cdot J}|\leq C2^{\ell_2}
    \}}
    \\
    &\lesssim
    C_{P_\Lambda}2^{\delta\ell_2}.
\end{align*}
Proposition~\ref{H2} therefore gives
\[
    \|\cS_{J,L}\|_{L^2\to L^2}
    \leq C_{P_\Lambda}2^{\delta\ell_2}.
\]
Together with \eqref{digell1}, this proves
\eqref{Diagonal-tg-1} with
$c_1=c/2$ and $c_2=\delta/2$.
\end{proof}

\section{$L^p$ estimates }\label{sec:Lp}

In the preceding sections, we decomposed the operator $\cH^\Gamma$ into dyadic pieces and established $L^2$ decay
estimates for their frequency-localized components.
In this section, we combine these estimates to obtain
the desired $L^p$ bounds for the sums of the dyadic
pieces.

We first describe a common summation argument before
applying it to the individual cases. Let
$\mathcal A_{J,L}$ denote one of the localized operators
introduced in the preceding sections, with
$J\in Z\subseteq\mathbb Z^2$ and $L\in\mathscr L$.
Let $\widetilde{\mathcal L}_{J,L}$ be the corresponding
enlarged Littlewood--Paley projection.

In each case, we have the copying identity
\begin{align}\label{Lp-framework-left-copy}
\mathcal A_{J,L}
=
\widetilde{\mathcal L}_{J,L}\mathcal A_{J,L}.
\end{align}
Moreover, the enlarged
Littlewood--Paley projections satisfy
\begin{align}\label{Lp-framework-adjoint-LP}
\left\|
\left(
\sum_{J\in Z}
|\widetilde{\mathcal L}_{J,L}^{*}g|^2
\right)^{1/2}
\right\|_{L^{p'}}
\lesssim_{p'}\|g\|_{L^{p'}},
\end{align}
uniformly in $L$.

Copying identities of the form
\eqref{Lp-framework-left-copy} were established in the
preceding sections (see \eqref{low-angular-copies},
\eqref{rank2-copy},
\eqref{rank1-noodd-left-copy},
\eqref{D-left-copy},
\eqref{E-left-copy},
\eqref{vertex-rank2-copy}, and
\eqref{diagonal-copy}), while the Littlewood--Paley
estimate above will be proved in
Lemma~\ref{Lp-LP-factors}.

Fix $1<q<p<2$ and choose $0<\theta<1$ such that
\[
\frac1p=\frac{1-\theta}{q}+\frac{\theta}{2}.
\]
The argument follows the chain of inequalities below:

\begin{align}
\left\|
\sum_{L\in\mathscr L}\sum_{J\in Z}
\mathcal A_{J,L}f
\right\|_{L^p}
&\underset{\text{\scriptsize\bfseries(a)}}{\leq}
\sum_{L\in\mathscr L}
\left\|
\left(\sum_{J\in Z}
|\mathcal A_{J,L}f|^2
\right)^{1/2}
\right\|_{L^p}
\sup_{\|g\|_{p'}=1}
\left\|
\left(\sum_{J\in Z}
|\widetilde{\mathcal L}_{J,L}^{*}g|^2
\right)^{1/2}
\right\|_{L^{p'}}
\notag\\
&\underset{\text{\scriptsize\bfseries(b)}}{\lesssim}
\sum_{L\in\mathscr L}
\left\|
\left(\sum_{J\in Z}
|\mathcal A_{J,L}f|^2
\right)^{1/2}
\right\|_{L^p}
\notag\\
&\underset{\text{\scriptsize\bfseries(c)}}{\lesssim}
\sum_{L\in\mathscr L}
\left[
\left\|
\{\mathcal A_{J,L}\}_{J\in Z}
\right\|_{L^q\to L^q(\ell^2)}
\right]^{1-\theta}
\left[
\left\|
\{\mathcal A_{J,L}\}_{J\in Z}
\right\|_{L^2\to L^2(\ell^2)}
\right]^\theta
\|f\|_{L^p}
\label{Lp-framework-chain}\\
&\underset{\text{\scriptsize\bfseries(d)}}{\lesssim}
\sum_{L\in\mathscr L}
1^{1-\theta}a_L^\theta
\|f\|_{L^p}
\notag\\
&\lesssim
\|f\|_{L^p}.
\notag
\end{align}
The last inequality uses $\sum_{L\in\mathscr L}a_L^\theta<\infty.$

Here, (a) follows from the copying identity
\eqref{Lp-framework-left-copy}, duality, and
Cauchy--Schwarz. Step (b) follows from
\eqref{Lp-framework-adjoint-LP}, while (c) follows
by interpolation. To justify (d), we establish
\begin{align}
\|\{\mathcal A_{J,L}\}_{J\in Z}\|_{L^q\to L^q(\ell^2)}
&\lesssim_{\Gamma,q}1,
\label{Lp-framework-Lq}\\
\|\{\mathcal A_{J,L}\}_{J\in Z}\|_{L^2\to L^2(\ell^2)}
&\lesssim a_L.
\label{Lp-framework-L2}
\end{align}
We prove \eqref{Lp-framework-Lq} after the maximal
estimate \eqref{Max-est}. We first verify
\eqref{Lp-framework-L2} for the operators
$\mathcal A_{J,L}$ specified below.

For the second estimate, we use the identity
\begin{align}\label{Lp-framework-right}
\mathcal A_{J,L}
=\mathcal G_{J,L}\mathcal W_{J,L},
\end{align}
where $\mathcal G_{J,L}$ is the operator
for which a single-piece $L^2$ estimate is available,
and $\mathcal W_{J,L}$ is a product of
Littlewood--Paley projections, possibly composed
on the right with phase and angular cutoffs. We assume that
$\|\mathcal G_{J,L}\|_{L^2\to L^2}\lesssim a_L$
and
$\|\{\mathcal W_{J,L}f\}_{J\in Z}\|_{L^2(\ell^2)}
\lesssim\|f\|_2$.
Then
\begin{align*}
\|\{\mathcal A_{J,L}f\}_{J\in Z}\|_{L^2(\ell^2)}^2
&=\sum_{J\in Z}
\|\mathcal G_{J,L}\mathcal W_{J,L}f\|_2^2\\
&\lesssim a_L^2
\sum_{J\in Z}\|\mathcal W_{J,L}f\|_2^2\\
&\lesssim a_L^2\|f\|_2^2.
\end{align*}
Thus \eqref{Lp-framework-L2} follows.

We specify the choices of
$\mathcal A_{J,L}$, $\mathcal G_{J,L}$,
$\mathcal W_{J,L}$, and $a_L$
for each localized family below.

For the operators $\mathcal A^{\mathrm{lo}}_{J,L}$
in \eqref{low-angular-reconstruction}, fix $\mathbf n\in(\Gamma_1^c\setminus\{e_2\})\cup\{\mathbf1\}$
and take $Z=\mathcal J_{\mathbf n}$.
For $L=(\ell_1,\ell_2,\ell_3)$ with
$\ell_1\geq-2$, $\ell_2\geq-4$, and $\ell_3\in\Z$, set
\begin{align*}
 \mathcal A_{J,L}=\mathcal G_{J,L}
 &=\mathcal A^{\mathrm{lo}}_{J,L},
 &
 \widetilde{\mathcal L}_{J,L}
 &=\widetilde{\mathcal L}^{\mathbf n,e_1}_{J,\ell_2,\ell_3},\\
 \mathcal W_{J,L}
 &=\widetilde{\mathcal L}^{\mathbf n,e_1}_{J,\ell_1,\ell_3}.
\end{align*}
The identities in \eqref{low-angular-copies}
and the estimate \eqref{low-angular-single-L2}
verify the required conditions with
$a_L=2^{-c(\ell_1+\ell_2+|\ell_3|)}$.
Since $\sum_La_L^\theta<\infty$,
\eqref{Lp-framework-chain},
\eqref{low-angular-reconstruction}, and
the partition by $\mathcal J_{\mathbf n}$ give
\begin{align}\label{Lp-low-target}
 \left\|\sum_J\mathcal H_J^\Gamma
 \mathcal R^{1,\mathrm{lo}}_{j_1+2}f\right\|_p
 \leq C_{\Gamma,p}\|f\|_p.
\end{align}

We next estimate
\[
\sum_J\mathcal D^A\mathcal H_J^{V\sqcup A}
\mathcal P_J^U\mathcal Q_J^V
\mathcal R^{1,\mathrm{hi}}_{j_1+2}f,
\]
where $U\sqcup V=\Gamma$ and $A\subseteq U$.
The terms with
$V\sqcup A\subseteq\operatorname{span}\{e_1\}$
vanish by Lemma~\ref{Suff-x}.

\medskip
\noindent\textit{Case 1: Rank two.}
Suppose that $\operatorname{rank}(V\sqcup A)=2$
and choose linearly independent
$\mathbf n,\mathbf m\in V\sqcup A$.
For $Z=\Z^2$ and $L=(\ell_1,\ell_2)\in\Z^2$, take
\begin{align*}
 \mathcal A_{J,L}=\mathcal G_{J,L}
 &=\mathcal K_{J,L},
 &
 \widetilde{\mathcal L}_{J,L}
 =\mathcal W_{J,L}
 &=\widetilde{\mathcal L}_{J,L}^{\mathbf n,\mathbf m},
\end{align*}
where $\mathcal K_{J,L}$ is defined in
\eqref{rank2-localized-piece} with
$\mathcal T_J^{V\sqcup A}=\mathcal H_J^{V\sqcup A}$.
By \eqref{rank2-copy} and
\eqref{rank2-single-L2}, the required
conditions hold with
$a_L=2^{-c(|\ell_1|+|\ell_2|)}$.

\medskip
\noindent\textit{Case 2: Rank one without odd--odd points.}
Suppose that $e_2\notin V\sqcup A$ and
$V\sqcup A$ contains no odd--odd point.
Choose $\mathbf n=(n_1,n_2)\in V\sqcup A$
with $n_2>0$.
For $Z=\Z^2$ and $L=(\ell_1,\ell_2)\in\Z^2$, take
\begin{align*}
 \mathcal A_{J,L}
 &=\mathcal D^A\mathcal H_J^{V\sqcup A}
   \mathcal L_{J,L}^{e_1,\mathbf n}
   \mathcal P_J^U\mathcal Q_J^V
   \mathcal R^{1,\mathrm{hi}}_{j_1+2},\\
 \widetilde{\mathcal L}_{J,L}
 &=\widetilde{\mathcal L}_{J,L}^{e_1,\mathbf n},\\
 \mathcal G_{J,L}
 &=\mathcal B_{J,L},\\
 \mathcal W_{J,L}
 &=\widetilde{\mathcal L}_{J,L}^{e_1,\mathbf n}
   \mathcal P_J^{U\cap\{e_2\}}
   \mathcal Q_J^{V\cap\{e_2\}}
   \mathcal R^{1,\mathrm{hi}}_{j_1+2}.
\end{align*}
Here $\mathcal B_{J,L}$ is defined in
\eqref{rank1-noodd-piece}.
The identities
\eqref{rank1-noodd-left-copy} and
\eqref{rank1-noodd-factorization},
together with \eqref{rank1-piece-L2},
give the required estimates with
$a_L=2^{-c(|\ell_1|+|\ell_2|)}$.

\medskip
\noindent\textit{Case 3: Vertical rank one.}
Suppose that $e_2\in V\sqcup A$ and
$V\sqcup A\neq\{e_2\}$.
Choose $\mathbf n=(0,n)\in
(V\sqcup A)\setminus\{e_2\}$ with $n>1$.
If $e_2\in A$, use the decomposition
\[
 \mathcal D^A\mathcal H_J^{V\sqcup A}
 =\mathcal D^{A\setminus\{e_2\}}
  \mathcal H_J^{V\sqcup A}
 -\mathcal D^{A\setminus\{e_2\}}
  \mathcal H_J^{(V\sqcup A)\setminus\{e_2\}}.
\]
The second term is covered by Case 2,
with the original
$\mathcal P_J^U\mathcal Q_J^V
\mathcal R^{1,\mathrm{hi}}_{j_1+2}$
retained.

For the terms with $|\ell_2-\ell_1|\leq10$, let
$Z=\Z^2$, $L=(\ell_1,\ell_3)\in\Z^2$, and take
\begin{align*}
 \mathcal A_{J,L}
 &=\mathcal D_J^{\ell_1,\ell_3},
 &
 \widetilde{\mathcal L}_{J,L}
 &=\widetilde{\mathcal L}_{J,L}^{e_1,\mathbf n},\\
 \mathcal G_{J,L}
 &=\mathcal B^D_{J,L},
 &
 \mathcal W_{J,L}
 &=\widetilde{\mathcal L}_{J,L}^{e_1,\mathbf n}
   \mathcal P_J^{U\cap\{e_2\}}
   \mathcal Q_J^{V\cap\{e_2\}}
   \mathcal R^{1,\mathrm{hi}}_{j_1+2}.
\end{align*}
Here $\mathcal D_J^{\ell_1,\ell_3}$ and
$\mathcal B^D_{J,L}$ are defined in
\eqref{D-piece} and \eqref{D-L2-piece}.
By \eqref{D-left-copy},
\eqref{D-factorization}, and
\eqref{D-single-L2}, we take
$a_L=2^{-c(|\ell_1|+|\ell_3|)}$.

For the operators $\mathcal E_J^{\ell_1,\ell_3}$
and $\mathcal E_J^{\ell_1,\ell_2,\ell_3}$,
fix
$V\cup\{e_2\}\subseteq B\subseteq V\sqcup A$.
For the sum over $\ell_2>\ell_1+10$,    
let $L=(\ell_1,\ell_3)\in\Z^2$ and take
\begin{align*}
 \mathcal A_{J,L}
 &=\mathcal E_J^{\ell_1,\ell_3}
   \mathcal P_J^U\mathcal Q_J^V
   \mathcal R^{1,\mathrm{hi}}_{j_1+2},\\
 \mathcal G_{J,L}
 &=\mathcal E_J^{\ell_1,\ell_3},\\
 \mathcal W_{J,L}
 &=\widetilde{\mathcal L}^1_{\ell_3-j_1}
   \widetilde{\mathcal L}^3_{\ell_3-j_1-j_2}
   \mathcal P_J^U\mathcal Q_J^V
   \mathcal R^{1,\mathrm{hi}}_{j_1+2}.
\end{align*}

For $\ell_2<\ell_1-10$,
let $L=(\ell_1,\ell_2,\ell_3)$ and take
\begin{align*}
 \mathcal A_{J,L}
 &=\mathcal E_J^{\ell_1,\ell_2,\ell_3}
   \mathcal P_J^U\mathcal Q_J^V
   \mathcal R^{1,\mathrm{hi}}_{j_1+2},\\
 \mathcal G_{J,L}
 &=\mathcal E_J^{\ell_1,\ell_2,\ell_3},\\
 \mathcal W_{J,L}
 &=\widetilde{\mathcal L}^1_{\ell_2-j_1}
   \widetilde{\mathcal L}^3_{\ell_3-j_1-j_2}
   \mathcal P_J^U\mathcal Q_J^V
   \mathcal R^{1,\mathrm{hi}}_{j_1+2}.
\end{align*}
In both cases, take
$\widetilde{\mathcal L}_{J,L}$
to be the enlargement
$\widetilde{\mathcal L}_{J,(\ell_1,\ell_3)}^{e_1,(1,1)}$
appearing in \eqref{E-left-copy}.
The identities \eqref{E-left-copy} and
\eqref{E-right-copy}, together with
\eqref{E-upper-single-L2} and
\eqref{E-lower-single-L2}, give
\[
a_{(\ell_1,\ell_3)}
=2^{-c(|\ell_1|+|\ell_3|)}
\quad\text{and}\quad
a_{(\ell_1,\ell_2,\ell_3)}
=2^{-c(|\ell_1|+|\ell_3|+\ell_1-\ell_2)}
\quad\text{for }\ell_2<\ell_1-10.
\]
\medskip
\noindent\textit{Case 4: Rank one with an odd--odd point.}
Assume the sufficient conditions of
Theorem~\ref{thm:A}.
We use the two cases in
Section~\ref{sec:rank-one}.

For the first case, fix a vertex
$\mathbf m$ and take $Z=Z_{\mathbf m}$.
If $\operatorname{rank}((V\sqcup A)
\cup\{\mathbf m\})=2$, choose
$\mathbf n\in V\sqcup A$ linearly
independent of $\mathbf m$.
For $L=(\ell_1,\ell_2)\in\Z^2$, take
\begin{align*}
 \mathcal A_{J,L}=\mathcal G_{J,L}
 &=\mathcal T_J\mathcal L_{J,L},
 &
 \mathcal W_{J,L}
 &=\widetilde{\mathcal L}_{J,L},
\end{align*}
where $\mathcal T_J$, $\mathcal L_{J,L}$,
and its enlargement $\widetilde{\mathcal L}_{J,L}$
are defined in \eqref{vertex-LP-piece}
and the preceding construction.
By \eqref{vertex-rank2-copy}
and \eqref{intermediate-rank2},
we take $a_L=2^{-c(|\ell_1|+|\ell_2|)}$.
If $\operatorname{rank}((V\sqcup A)
\cup\{\mathbf m\})=1$, we instead use
Proposition~\ref{rank1-vertex-rank1-Lp}
directly.

For the diagonal case, choose
$\mathbf n=(n,n)\in V\sqcup A$
with $n$ odd, taking $n=1$
when $\mathbf1\in V\sqcup A$.
For $Z=\Z^2$ and
$L=(\ell_1,\ell_2)$ with $\ell_2\leq C_0$, take
\begin{align*}
 \mathcal A_{J,L}=\mathcal G_{J,L}
 &=\mathcal S_{J,L},
 &
 \mathcal W_{J,L}
 &=\widetilde{\mathcal L}_{J,L},
\end{align*}
where $\mathcal S_{J,L}$ and
$\widetilde{\mathcal L}_{J,L}$ are
defined in \eqref{diagonal-LP-piece}
and \eqref{diagonal-copy}.
By \eqref{diagonal-copy}
and \eqref{Diagonal-tg-1}, we take
$a_L=2^{-c_1|\ell_1|+c_2\ell_2}$.

Finally, the case $V\sqcup A=\{e_2\}$
is treated directly by
Proposition~\ref{rank1-e2-Lp}.

Thus, the copying identities and the
single-piece $L^2$ estimates have been
established for all localized families.
Together with Lemma~\ref{Lp-LP-factors},
they give \eqref{Lp-framework-adjoint-LP}
and \eqref{Lp-framework-L2}.
Moreover, $\sum_{L\in\mathscr L}a_L^\theta<\infty$
in every case.

Assuming \eqref{Lp-framework-Lq},
the framework \eqref{Lp-framework-chain} together with
\eqref{low-angular-reconstruction},
\eqref{two-parameter-reconstruction},
\eqref{rank1-noodd-reconstruction},
\eqref{D-reconstruction},
\eqref{E-reconstruction},
\eqref{vertex-reconstruction}, and
\eqref{diagonal-reconstruction}
gives \eqref{Lp-low-target} and
\eqref{Lp-high-target} for $1<p<2$.

We now establish the auxiliary estimates
needed to verify \eqref{Lp-framework-Lq}.

\subsection{Auxiliary estimates}
\label{sec:Lp-auxiliary}

We establish the maximal and Littlewood--Paley
estimates used in \eqref{Lp-framework-chain}.
These estimates will be used in the proof
of the maximal estimate and in the
verification of \eqref{Lp-framework-Lq}.

We recall a version of the vector-valued inequality
of Duoandikoetxea and Rubio de Francia;
see \cite[Lemma 2.13]{MR2400397}
and \cite[Lemma 6]{MR2490209}.

\begin{lemma}\label{3BST}
Let $1<s\leq2$ and let $\zeta_J$ be nonnegative finite measures.
Assume that $\sup_J\zeta_J(\mathbb H^1)\leq C_2$ and
$\|\sup_J|\zeta_J*_{\mathbb H}f|\|_s\leq C_1\|f\|_s$.
Then, for $2s/(s+1)\leq q\leq2$,
\begin{align}\label{bst3}
 \|\{\zeta_J*_{\mathbb H}f_J\}_J\|_{L^q(\ell^2)}
 \leq C_{s,q,C_1,C_2}\|\{f_J\}_J\|_{L^q(\ell^2)}.
\end{align}
\end{lemma}
\begin{proof}
The map $\{f_J\}\mapsto\{\zeta_J*_{\mathbb H}f_J\}$ has norm at most
$C_2$ on $L^1(\ell^1)$ and at most $C_1$ on $L^s(\ell^\infty)$, since
$\sup_J|\zeta_J*_{\mathbb H}f_J|\leq
\sup_J\zeta_J*_{\mathbb H}(\sup_I|f_I|)$.
Interpolation with parameter $1/2$ gives norm at most
$(C_1C_2)^{1/2}$ on $L^{2s/(s+1)}(\ell^2)$.
Also,
$\sum_J\|\zeta_J*_{\mathbb H}f_J\|_2^2
\leq C_2^2\sum_J\|f_J\|_2^2$.
Interpolation proves \eqref{bst3}.
\end{proof}

\begin{lemma}\label{PQ-max-square}
Let $\Gamma$ be finite and let $U,V\subseteq\Gamma$ be disjoint.
For $1<r<\infty$,
\begin{align}
 \|\sup_J|\mathcal P_J^U\mathcal Q_J^Vf|\|_r
 &\leq C_{\Gamma,r}\|f\|_r,\label{PQ-max}\\
 \|\{\mathcal P_J^U\mathcal Q_J^Vf_J\}_J\|_{L^r(\ell^2)}
 &\leq C_{\Gamma,r}\|\{f_J\}_J\|_{L^r(\ell^2)}.
 \label{PQ-square}
\end{align}
The constants are independent of the nonzero coefficients defining the
projections.
\end{lemma}
\begin{proof}
Let $M_3$ be the one-dimensional Hardy--Littlewood maximal operator in
$x_3$, and define
\[
 M_{2,\mathbb H}f(x)=\sup_{a>0}\frac1{2a}\int_{|t|<a}
 |f(x_1,x_2-t,x_3-2x_1t)|\,dt.
\]
For $h(x_1,x_2,x_3)=f(x_1,x_2,x_3+2x_1x_2)$, this is
$M_2h(x_1,x_2,x_3-2x_1x_2)$. Since the shears have Jacobian one, $M_3$ and $M_{2,\mathbb H}$
are bounded on $L^r$ and $L^r(\ell^2)$.

The absolute values of the dilates of $\mathcal F^{-1}\psi$ are bounded by
$Ca^{-1}(1+|t|/a)^{-2}$. Summing over $|t|<a$ and
$2^ha\leq|t|<2^{h+1}a$, $h\geq0$, gives
$|\mathcal P_J^{\mathbf n}f|\leq CM_3f$ for
$\mathbf n\neq e_2$, and
$|\mathcal P_J^{e_2}f|\leq CM_{2,\mathbb H}f$, uniformly in all
scales. Applying these majorants successively and using their scalar
and vector-valued bounds proves \eqref{PQ-max} and \eqref{PQ-square}
for products of $\mathcal P$'s. For the remaining factors, use
\[
 \mathcal P_J^U\mathcal Q_J^V
 =\sum_{E\subseteq V}(-1)^{|E|}\mathcal P_J^{U\cup E}.
\]
There are at most $2^{|\Gamma|}$ terms, each with at most $|\Gamma|$
factors. This proves \eqref{PQ-max} and \eqref{PQ-square}.
\end{proof}

We now collect the Littlewood--Paley estimates
needed for the previous argument.

\begin{lemma}\label{Lp-LP-factors}
Let $1<r<\infty$ and fix $L$.
For the choices of $\mathcal W_{J,L}$ and
$\widetilde{\mathcal L}_{J,L}$ in the preceding
reduction, we have
\begin{align}
\|\{\mathcal W_{J,L}f\}_{J\in Z}\|_{L^r(\ell^2)}
&\leq C_{\Gamma,r}\|f\|_r,
\label{Lp-LP-W-square}\\
\|\{\widetilde{\mathcal L}_{J,L}^*g\}_{J\in Z}
\|_{L^r(\ell^2)}
&\leq C_{\Gamma,r}\|g\|_r.
\label{Lp-LP-adjoint-square}
\end{align}

We also have the following bounds for the
compositions $\mathcal W_{J,L}$ occurring in the proof of
\eqref{Lp-framework-Lq}:
\begin{align}\label{Lp-LP-square}
\begin{split}
\|\{\mathcal C_{J,\ell_3}
\mathcal R^1_{j_1-\ell_1}f\}_{J\in Z}\|_{L^r(\ell^2)}
&\leq C_{\Gamma,r}\|f\|_r,\\
\|\{\mathcal P_J^U\mathcal Q_J^V
\mathcal L_{J,L}^{\mathbf n,\mathbf m}
\mathcal R^{1,\mathrm{hi}}_{j_1+2}f
\}_{J\in Z}\|_{L^r(\ell^2)}
&\leq C_{\Gamma,r}\|f\|_r,\\
\|\{\mathcal L^1_{\ell_1-j_1}
\mathcal L^3_{\ell_2-\mathbf n\cdot J-b}
\mathcal P_J^U\mathcal Q_J^V
\mathcal R^{1,\mathrm{hi}}_{j_1+2}f
\}_{J\in Z}\|_{L^r(\ell^2)}
&\leq C_{\Gamma,r}\|f\|_r.
\end{split}
\end{align}
Here $\mathcal C_{J,\ell_3}$ is defined in
\eqref{low-angular-LP-piece}, with $n_2>0$.
In the second estimate, $\mathbf n,\mathbf m$
are linearly independent. In the third,
$\mathbf n=(n_1,n_2)$ satisfies $n_2>0$
and $b\in\mathbb R$ is fixed.

The same estimates hold for fixed enlargements
and finite sums of adjacent Littlewood--Paley
projections, as in \eqref{D-piece}.
The second estimate in \eqref{Lp-LP-square}
also holds with $\mathcal R^{1,\mathrm{hi}}_{j_1+2}$
omitted. The corresponding estimates hold for
the projection products in
\eqref{vertex-LP-piece},
\eqref{diagonal-LP-piece}, and the projection
factors to the right of $\mathcal H_J^B$
in \eqref{upper-E-localization},
with $\mathcal P_J^U\mathcal Q_J^V
\mathcal R^{1,\mathrm{hi}}_{j_1+2}$
composed on the right.

Finally, for $i\in\{1,2,3\}$, any
integer-valued function $k(J)$, and
any fixed $b\in\mathbb R$, we have
\begin{align}\label{Lp-LP-vector}
\|\{\mathcal L^i_{k(J)+b}f_J\}_J\|_{L^r(\ell^2)}
+
\|\{\mathcal R^1_{k(J)}f_J\}_J\|_{L^r(\ell^2)}
\leq C_r\|\{f_J\}_J\|_{L^r(\ell^2)}.
\end{align}
The same estimate holds for
$\widetilde{\mathcal L}^i_{k(J)+b}$,
$\widetilde{\mathcal R}^1_{k(J)}$,
$\mathcal L^{i,\mathrm{lo}}_{k(J)+b}$,
$\mathcal L^{i,\mathrm{hi}}_{k(J)+b}$,
$\mathcal R^{1,\mathrm{lo}}_{k(J)}$,
and $\mathcal R^{1,\mathrm{hi}}_{k(J)}$,
as well as their finite compositions.

All constants are independent of $L$,
the coefficients, and the restriction
$Z\subseteq\mathbb Z^2$.
\end{lemma}

\begin{proof}
We first prove \eqref{Lp-LP-vector}.
For fixed $b\in\mathbb R$, let
$\mathcal T_k=\mathcal L^i_{k+b}$,
$i\in\{1,2,3\}$, or
$\mathcal T_k=\mathcal R^1_{k}$.
By shifting the index, we may assume
$0\leq b<1$. Lemma~\ref{lpt} and Khintchine's
inequality give
\begin{align}\label{Lp-double-square}
\left\|
\left(
\sum_{J,k}|\mathcal T_kf_J|^2
\right)^{1/2}
\right\|_r
\lesssim_r
\|\{f_J\}_J\|_{L^r(\ell^2)}.
\end{align}
The constants are uniform in $b$,
and the estimate also holds for fixed
enlargements. Restricting the sum to
$k=k(J)$ proves \eqref{Lp-LP-vector}
for the individual projections.  For the low-frequency projections $\mathcal T_{k(J)}^{\mathrm{lo}}=\sum_{k\leq k(J)}\cT_k$,
Lemma~\ref{LPcopy} gives
\[
\sum_J
\langle
\mathcal T_{k(J)}^{\mathrm{lo}} f_J,
g_J
\rangle
=
\sum_J\sum_{k\leq k(J)}
\langle
\widetilde{\mathcal T}_kf_J,
\mathcal T_kg_J
\rangle.
\]

Cauchy--Schwarz, H\"older's inequality,
and \eqref{Lp-double-square} give
the desired vector-valued estimate
by duality. The high-frequency
estimate follows from $\mathcal T_k^{\mathrm{hi}}
=I-\mathcal T_k^{\mathrm{lo}}.$
Successive applications prove the
assertion for finite products without
changing their order.

We now prove the three estimates in \eqref{Lp-LP-square}.
For the first estimate, note that the vectors $e_1$ and
$\mathbf n$ are linearly independent since $n_2>0$.
Hence each pair of Littlewood--Paley indices
corresponds to at most a bounded number of $J$.
Set $k=\ell_3-\mathbf n\cdot J$ and
$j=j_1-\ell_1$.
Apply \eqref{Lp-double-square} with
\[
\mathcal T_k=\mathcal L^3_{k-\log_2d_{\mathbf n}}
\quad\text{and}\quad
f_j=\mathcal R^1_jf.
\]
Then apply Lemma~\ref{lpt} to
$\{\mathcal R^1_jf\}_j$ to obtain the first estimate.

For the second estimate, $\mathbf n$ and $\mathbf m$
are linearly independent. Lemma~\ref{lpt} therefore gives the
square-function estimate for
$\{\mathcal L_{J,L}^{\mathbf n,\mathbf m}f\}_J$.
Since $\mathcal P_J^U$, $\mathcal Q_J^V$,
and $\mathcal R^{1,\mathrm{hi}}_{j_1+2}$
commute with $\mathcal L_{J,L}^{\mathbf n,\mathbf m}$,
\eqref{PQ-square} and \eqref{Lp-LP-vector} give
\begin{align*}
\|\{\mathcal P_J^U\mathcal Q_J^V
\mathcal L_{J,L}^{\mathbf n,\mathbf m}
\mathcal R^{1,\mathrm{hi}}_{j_1+2}f\}_J
\|_{L^r(\ell^2)}
&=
\|\{\mathcal P_J^U\mathcal Q_J^V
\mathcal R^{1,\mathrm{hi}}_{j_1+2}
\mathcal L_{J,L}^{\mathbf n,\mathbf m}f\}_J
\|_{L^r(\ell^2)}
\\
&\lesssim
\|\{\mathcal L_{J,L}^{\mathbf n,\mathbf m}f\}_J
\|_{L^r(\ell^2)}
\lesssim_{\Gamma,r}\|f\|_r.
\end{align*}

The corresponding estimates for
\eqref{vertex-LP-piece} and
\eqref{diagonal-LP-piece} follow in the
same way, using the independent
index pairs $(\mathbf n\cdot J,\mathbf m\cdot J)$
and $(\mathbf n\cdot J,j_2)$, respectively.
The factors $\mathcal P_J^U$, $\mathcal Q_J^V$,
and $\mathcal R^{1,\mathrm{hi}}_{j_1+2}$
are controlled by \eqref{PQ-square}
and \eqref{Lp-LP-vector} wherever they occur
in these compositions.

For the third estimate, note that
$\mathcal L^1_{\ell_1-j_1}$ does not in general
commute with the phase projections
$\mathcal P_J^U\mathcal Q_J^V$.
We must therefore preserve the order of the factors.
To this end, we use a randomized multiplier argument.
Consider
\[
\mathcal L^1_{\ell_1-j_1}
\mathcal L^3_{\ell_2-\mathbf n\cdot J-b}
\mathcal P_J^U\mathcal Q_J^V
\mathcal R^{1,\mathrm{hi}}_{j_1+2}.
\]
Write
\[
[\widehat{\mathcal P_J^U\mathcal Q_J^V
\mathcal R^{1,\mathrm{hi}}_{j_1+2}}(\lambda)\phi](y)
=\rho_J(y,\lambda)\phi(y).
\]
As in \eqref{rank1-rho}, the factors of $\rho_J$
are $\psi$ or $1-\psi$ applied to
$\lambda c_{\mathbf m}2^{\mathbf m\cdot J}$,
$\lambda y2^{j_2}$, or $2^{-j_1-2}y$.

By \eqref{GFT-multiplier-representation},
the adjoint of the randomized sum has multiplier
\[
m_\varepsilon(\xi)
=\sum_J\varepsilon_J
\chi(2^{j_1-\ell_1}\xi_1)
\chi(2^{\mathbf n\cdot J+b-\ell_2}4\xi_3)
\rho_J\left(\frac{\xi_2}{4\xi_3},4\xi_3\right).
\]
Here $\varepsilon_J\in\{-1,1\}$.
On the support of the two Littlewood--Paley factors,
\[
\begin{aligned}
|j_1-\ell_1+\log_2|\xi_1||\leq C
\quad
\text{and}\quad
|\mathbf n\cdot J+b-\ell_2+\log_2|4\xi_3||
\leq C.
\end{aligned}
\]
Since $n_2>0$, for each fixed $\xi_1\xi_3\neq0$,
at most $C_{\mathbf n}$ indices $J$ contribute
to $m_\varepsilon(\xi)$.
Moreover, the weighted derivatives of both
$\chi$ factors and
$\rho_J(\xi_2/(4\xi_3),4\xi_3)$
are uniformly bounded, since $\rho_J$ consists
of products of $\psi$ and $1-\psi$
as described above. In particular, differentiation in $\xi_1$ acts only on
the first $\chi$ factor, and differentiation
preserves the Littlewood--Paley supports.
Consequently,
\[
\sup_{\xi_1\xi_2\xi_3\neq0}
|\xi^\alpha\partial^\alpha m_\varepsilon(\xi)|
\leq C_{\Gamma,\alpha}
\]
for every multiindex $\alpha$, uniformly in the signs, $L$, $b$,
and the polynomial coefficients.
Proposition~\ref{MMT}, duality, and Khintchine's
inequality give the third estimate in
\eqref{Lp-LP-square}. The same arguments apply to fixed enlargements
and finite sums of adjacent Littlewood--Paley
projections.

We next estimate the projection factors to the
right of $\mathcal H_J^B$ in
\eqref{upper-E-localization}, together with
$\mathcal P_J^U\mathcal Q_J^V
\mathcal R^{1,\mathrm{hi}}_{j_1+2}$.
Since $\sum_{\ell_2>\ell_1+10}\mathcal L^1_{\ell_2-j_1}
=\mathcal L^{1,\mathrm{hi}}_{\ell_1+10-j_1},$
the estimate \eqref{Lp-LP-vector} and the third estimate
in \eqref{Lp-LP-square} give
\begin{align*}
&\left\|
\left\{
\left(\sum_{\ell_2>\ell_1+10}
\mathcal L^1_{\ell_2-j_1}\right)
\widetilde{\mathcal L}^1_{\ell_3-j_1}
\mathcal L^3_{\ell_3-j_1-j_2}
\mathcal P_J^U\mathcal Q_J^V
\mathcal R^{1,\mathrm{hi}}_{j_1+2}f
\right\}_J
\right\|_{L^r(\ell^2)}\\
&\lesssim
\left\|
\left\{
\widetilde{\mathcal L}^1_{\ell_3-j_1}
\mathcal L^3_{\ell_3-j_1-j_2}
\mathcal P_J^U\mathcal Q_J^V
\mathcal R^{1,\mathrm{hi}}_{j_1+2}f
\right\}_J
\right\|_{L^r(\ell^2)}
\lesssim_{\Gamma,r}\|f\|_r.
\end{align*}
Here the last estimate uses $\mathbf n=(1,1)$
in \eqref{Lp-LP-square}.
We next verify \eqref{Lp-LP-adjoint-square}. The enlarged projections
appearing in
\eqref{low-angular-copies},
\eqref{rank2-copy},
\eqref{rank1-noodd-left-copy},
\eqref{D-left-copy},
\eqref{E-left-copy},
\eqref{vertex-rank2-copy}, and
\eqref{diagonal-copy}
all involve two independent
Littlewood--Paley indices.
Applying Lemma~\ref{lpt} to their
adjoints, with the order of
composition reversed, gives
\eqref{Lp-LP-adjoint-square}. 

Finally, \eqref{Lp-LP-W-square} follows
from the first estimate in \eqref{Lp-LP-square}
for the low-angular terms and from the two
independent Littlewood--Paley indices for
the rank-two, vertex, and diagonal terms.
For the remaining rank-one terms,
\eqref{Lp-LP-W-square} follows from
the extended form of the third estimate in
\eqref{Lp-LP-square}, applied to
\eqref{rank1-noodd-factorization},
\eqref{D-factorization}, and \eqref{E-right-copy}.
\end{proof}

\subsection{Proof of Theorem \ref{thm:B}}

In this subsection, we prove Theorem~\ref{thm:B}.
First, let $\Gamma\subseteq\N_0^2\setminus\{0,e_1\}$ be finite,
and let $\cM_J^\Gamma$ and $\mathfrak M^\Gamma$ be the averaging
and maximal operators defined in \eqref{Maximaldf}.
By \eqref{HK-space} and \eqref{Maximalkernel*},
\begin{align}\label{positive-domination}
 |\mathcal H_J^\Gamma f|&\leq\mathcal M_J^\Gamma|f|,
 &\int_{\mathbb H^1}dM_J^\Gamma
 &=\int_{\mathbb R^2}|k_{j_1}(t_1)k_{j_2}(t_2)|\,dt_1dt_2
 =\|k_0\|_1^2.
\end{align}
Consequently, $\|\mathcal H_J^\Gamma f\|_{L^1}\leq
\|\mathcal M_J^\Gamma|f|\|_{L^1}\leq C\|f\|_{L^1}$.

\begin{proposition}\label{maximal}
With the above notation, for $1<p\leq\infty$,
\begin{align}\label{Max-est}
 \|\mathfrak M^\Gamma f\|_p\leq C_{\Gamma,p}\|f\|_p,
\end{align}
independently of the polynomial coefficients.
\end{proposition}
\begin{proof}
We prove \eqref{Max-est} simultaneously for $X\subseteq\Gamma$.
By \eqref{VUApiece}, there are at most $3^{|\Gamma|}$ terms, so it
suffices to prove, for $U\sqcup V=X$ and $A\subseteq U$,
\begin{align}\label{maxtg}
 \|\sup_J|\mathcal D^A\mathcal M_J^{V\sqcup A}
             \mathcal P_J^U\mathcal Q_J^Vf|\|_p
 \leq C_{\Gamma,p}\|f\|_p.
\end{align}
If $\operatorname{rank}(V\sqcup A)\leq1$, positivity and
\eqref{diff-to-single} give
\[
 \sup_J|\mathcal D^A\mathcal M_J^{V\sqcup A}
                  \mathcal P_J^U\mathcal Q_J^Vf|
 \leq\sum_{V\subseteq B\subseteq V\sqcup A}
       \sup_J\mathcal M_J^B(\sup_I|\mathcal P_I^U\mathcal Q_I^Vf|).
\]
By \eqref{PQ-max}, it suffices to show
\begin{align}\label{rank1-tg-Max}
 \|\sup_J|\mathcal M_J^Bf|\|_p\leq C_{B,p}\|f\|_p
 \quad\text{when }\operatorname{rank}(B)\leq1.
\end{align}

Write $P_B^*(t)=\sum_{\mathbf n\in B\setminus\{e_2\}}
 c_{\mathbf n}t^{\mathbf n}$, with $P_\emptyset^*=0$, and put
\[
 K_{j_1}^{\emptyset}(x)=|k_{j_1}(x_1)|\delta(x_2)\delta(x_3).
\]
Then $M_J^\emptyset=\|k_0\|_1K_{j_1}^\emptyset$.
If $e_2\in B$, then $B\subseteq\operatorname{span}\{e_2\}$ and
\[
 M_J^B=K_{j_1}^\emptyset*_{\mathbb H}N_{j_2}^{B\setminus\{e_2\}},
 \quad
 N_{j_2}^{B\setminus\{e_2\}}(x)
 =\delta(x_1)|k_{j_2}(x_2)|
   \delta(x_3-4P_{B\setminus\{e_2\}}^*(x_2)).
\]
Indeed,
\begin{align*}
 [\widehat M_J^B(\lambda)\phi](x)
 &=\int |k_{j_1}(x-y)|
       \left(\int e^{-2\pi i\lambda(yt+P_{B\setminus\{e_2\}}^*(t))}
                    |k_{j_2}(t)|\,dt\right)\phi(y)\,dy\\
 &=[\widehat K_{j_1}^\emptyset(\lambda)
    \widehat N_{j_2}^{B\setminus\{e_2\}}(\lambda)\phi](x).
\end{align*}
Set $g(x)=f(x_1,x_2,x_3-2x_1x_2)$ and
$h(x)=f(x_1,x_2,x_3+2x_1x_2)$. For $e_2\notin B$,
\begin{align*}
 \mathcal M_J^Bf(x)
 &=\iint g(x_1-t_1,x_2,x_3+2x_1x_2-4P_B^*(t_1,t_2))
       |k_{j_1}(t_1)k_{j_2}(t_2)|\,dt_1dt_2.
\end{align*}
For $e_2\in B$,
\begin{align*}
 N_{j_2}^{B\setminus\{e_2\}}*_{\mathbb H}f(x)
 &=\int h(x_1,x_2-t_2,x_3-2x_1x_2
                   -4P_{B\setminus\{e_2\}}^*(t_2))
                   |k_{j_2}(t_2)|\,dt_2.
\end{align*}
The changes $x_3'=x_3+2x_1x_2$ and $x_3'=x_3-2x_1x_2$
have Jacobian one and preserve the $L^p$ norms, reducing
the two expressions to Euclidean polynomial averages.

The $L^p$ bound for
$\sup_{j_2}|N_{j_2}^{B\setminus\{e_2\}}*_{\mathbb H}f|$
follows from
\cite[Chapter~XI, Propositions~1--2, pp.~477--478]{MR1232192}.
To bound $\sup_J|\cM_J^Bf|$ in $L^p$ when $e_2\notin B$, we use
\cite[Theorem~7.1]{MR1182643} and linear transference
\cite[Chapter~XI, Section~2.4]{MR1232192}.
Here the monomial lifting is
$(t_1,t_2)\mapsto(t_1,(t_1^{n_1}t_2^{n_2})_{\mathbf n\in B})$,
with dilations $(z_0,(z_{\mathbf n}))\mapsto
(r_1z_0,(r_1^{n_1}r_2^{n_2}z_{\mathbf n}))$;
the coefficients enter only through the linear map
$(z_0,(z_{\mathbf n}))\mapsto(z_0,4\sum_{\mathbf n\in B}c_{\mathbf n}z_{\mathbf n})$.
Indeed, for $1\leq r_1,r_2\leq2$, the change of variables
$t_i=r_i u_i$ gives
\begin{align*}
|k_0(u_1)k_0(u_2)|du_1du_2
&=(r_1r_2)^{-1}|k_0(t_1/r_1)k_0(t_2/r_2)|dt_1dt_2\\
&\leq C\mathbf1_{\{1/2<|t_i|<4,\ i=1,2\}}dt_1dt_2.
\end{align*}
The pushforward of this majorant under the monomial map is a finite
positive measure dominating all local dilates, as required by
\cite[Theorem~7.1]{MR1182643}.

If every exponent in $B$ has second coordinate zero, integrate in
$t_2$ and apply \cite[Chapter~XI, Propositions~1--2, pp.~477--478]{MR1232192}.
For $B=\emptyset$, use the
one-dimensional Hardy--Littlewood estimate for $K_{j_1}^\emptyset$.
These Euclidean maximal estimates are uniform in the coefficients.
Finally, positivity gives
\[
 \sup_J\mathcal M_J^B|f|
 \leq\sup_{j_1}K_{j_1}^\emptyset*_{\mathbb H}
       (\sup_{j_2}N_{j_2}^{B\setminus\{e_2\}}*_{\mathbb H}|f|)
 \quad(e_2\in B).
\]
This proves \eqref{rank1-tg-Max} and then \eqref{maxtg} for rank at most one.

For rank two, choose independent $\mathbf n,\mathbf m\in V\sqcup A$.
For $L=(\ell_1,\ell_2)\in\Z^2$, use the projections
$\mathcal L_{J,L}^{\mathbf n,\mathbf m}$ defined in
\eqref{rank2-LP-piece}.
The two partitions and $\sup_J|u_J|\leq(\sum_J|u_J|^2)^{1/2}$ give
\begin{align}\label{rank2-max-LP}
 \|\sup_J|\mathcal D^A\mathcal M_J^{V\sqcup A}
                   \mathcal P_J^U\mathcal Q_J^Vf|\|_p
 \leq\sum_{L\in\mathbb Z^2}
 \|\{\mathcal D^A\mathcal M_J^{V\sqcup A}
       \mathcal P_J^U\mathcal Q_J^V\mathcal L_{J,L}^{\mathbf n,\mathbf m}f\}_J
       \|_{L^p(\ell^2)}.
\end{align}
Applying Lemma~\ref{Single-L2} with $\mathbf n$ and $\mathbf m$ gives
\begin{align*}
 \|\mathcal D^A\mathcal M_J^{V\sqcup A}
       \mathcal P_J^U\mathcal Q_J^V\mathcal L_{J,L}^{\mathbf n,\mathbf m}\|_{2\to2}
 &\leq C_\Gamma\min(2^{-c|\ell_1|},2^{-c|\ell_2|})\\
 &\leq C_\Gamma2^{-(c/2)(|\ell_1|+|\ell_2|)}.
\end{align*}
The identities
$\mathcal L_{J,L}^{\mathbf n,\mathbf m}
\widetilde{\mathcal L}_{J,L}^{\mathbf n,\mathbf m}
=\mathcal L_{J,L}^{\mathbf n,\mathbf m}$
and the commutation of
$\widetilde{\mathcal L}_{J,L}^{\mathbf n,\mathbf m}$
with $\mathcal P_J^U\mathcal Q_J^V$
allow composition on the right with
$\widetilde{\mathcal L}_{J,L}^{\mathbf n,\mathbf m}$
without changing the operator. Thus, after decreasing $c$,
\begin{align}\label{Max-Square-L2}
\begin{split}
 \sum_J\|\mathcal D^A\mathcal M_J^{V\sqcup A}
       \mathcal P_J^U\mathcal Q_J^V\mathcal L_{J,L}^{\mathbf n,\mathbf m}f\|_2^2
 &\leq C_\Gamma2^{-2c(|\ell_1|+|\ell_2|)}
              \sum_J\|\widetilde{\mathcal L}_{J,L}^{\mathbf n,\mathbf m}f\|_2^2\\
 &\leq C_\Gamma2^{-2c(|\ell_1|+|\ell_2|)}\|f\|_2^2.
\end{split}
\end{align}
The last inequality follows from \eqref{Lp-LP-square}.
By \eqref{rank2-max-LP}, summation in $L$ proves \eqref{Max-est}
at $p=2$ for every $X\subseteq\Gamma$.

Suppose \eqref{Max-est} holds at $1<s\leq2$ for every $X\subseteq\Gamma$.
For each $B\subseteq\Gamma$, the positive measures $M_J^B$
have mass $\|k_0\|_1^2$ by \eqref{positive-domination}, so
$\|\mathcal M_J^B\|_{L^1\to L^1}\leq\|k_0\|_1^2$.
Together with \eqref{Max-est} for $X=B$, this verifies the
hypotheses of Lemma~\ref{3BST} with $\zeta_J=M_J^B$.
For $2s/(s+1)<q\leq2$, expand the difference and apply
\eqref{bst3}, \eqref{PQ-square}, and \eqref{Lp-LP-square}:
\begin{align}\label{Max-Square-rough}
\begin{split}
 &\|\{\mathcal D^A\mathcal M_J^{V\sqcup A}
       \mathcal P_J^U\mathcal Q_J^V\mathcal L_{J,L}^{\mathbf n,\mathbf m}f\}_J\|_{L^q(\ell^2)}
\\
 &\leq\sum_{V\subseteq B\subseteq V\sqcup A}
 \|\{\mathcal M_J^B|\mathcal P_J^U\mathcal Q_J^V
                          \mathcal L_{J,L}^{\mathbf n,\mathbf m}f|\}_J\|_{L^q(\ell^2)}
 \leq C_{\Gamma,s,q}\|f\|_q.
\end{split}
\end{align}
For $2s/(s+1)<p<2$ choose $2s/(s+1)<q<p$.
Interpolating \eqref{Max-Square-rough} with \eqref{Max-Square-L2}
for the linear operator on their left-hand sides gives
\begin{align*}
 \|\{\mathcal D^A\mathcal M_J^{V\sqcup A}
       \mathcal P_J^U\mathcal Q_J^V\mathcal L_{J,L}^{\mathbf n,\mathbf m}f\}_J\|_{L^p(\ell^2)}
 &\leq C_{\Gamma,s,p,q}2^{-c\theta(|\ell_1|+|\ell_2|)}\|f\|_p,
\end{align*}
where $1/p=(1-\theta)/q+\theta/2$ and $0<\theta<1$.
Summation in $L$ and \eqref{rank2-max-LP} prove \eqref{Max-est}
at $p$ for every $X\subseteq\Gamma$.
Iterating this argument, starting from $p=2$, proves
\eqref{Max-est} for all $1<p\leq2$. The mass identity in
\eqref{positive-domination} gives \eqref{Max-est} at $p=\infty$;
interpolation with $p=2$ gives \eqref{Max-est} for $2<p<\infty$.
\end{proof}

\subsection{Completion of the $L^p$ estimates}

We first verify \eqref{Lp-framework-Lq},
which was left open in the preceding reduction.
Fix $1<q<2$ and choose
$1<s<\min\{2,q/(2-q)\}$.
For every $B\subseteq\Gamma$,
\eqref{positive-domination},
Proposition~\ref{maximal}, and
Lemma~\ref{3BST} give
\begin{align}\label{Lp-Hilbert-vector}
\begin{split}
\|\{\mathcal H_J^Bf_J\}_{J\in Z}\|_{L^q(\ell^2)}
&\leq
\|\{\mathcal M_J^B|f_J|\}_{J\in Z}\|_{L^q(\ell^2)}
\\
&\lesssim_{\Gamma,q}
\|\{f_J\}_{J\in Z}\|_{L^q(\ell^2)}.
\end{split}
\end{align}
By \eqref{diff-to-single}, the same
estimate holds for
$\mathcal D^A\mathcal H_J^{V\sqcup A}$
and
$\mathcal D^{A\setminus\{e_2\}}
\mathcal H_J^{V\sqcup A}$,
uniformly in $J$.

For the low-angular terms, applying
\eqref{Lp-LP-vector},
\eqref{Lp-Hilbert-vector}, and
\eqref{Lp-LP-square} successively gives
\begin{align*}
\|\{
\widetilde{\mathcal C}_{J,\ell_3}
\mathcal R^1_{j_1-\ell_2}
\mathcal H_J^\Gamma
\mathcal C_{J,\ell_3}
\mathcal R^1_{j_1-\ell_1}f
\}_{J\in\mathcal J_{\mathbf n}}
\|_{L^q(\ell^2)}
&\lesssim
\|\{
\mathcal H_J^\Gamma
\mathcal C_{J,\ell_3}
\mathcal R^1_{j_1-\ell_1}f
\}_{J\in\mathcal J_{\mathbf n}}
\|_{L^q(\ell^2)}\\
&\lesssim
\|\{
\mathcal C_{J,\ell_3}
\mathcal R^1_{j_1-\ell_1}f
\}_{J\in\mathcal J_{\mathbf n}}
\|_{L^q(\ell^2)}
\lesssim_{\Gamma,q}\|f\|_q.
\end{align*}

For the high-angular terms, we use
\eqref{Lp-Hilbert-vector} for
$\mathcal H_J^B$ and its finite differences.
The projection factors on the right
are controlled by \eqref{Lp-LP-square},
including the estimates for
\eqref{rank1-noodd-factorization},
\eqref{D-piece},
\eqref{upper-E-localization},
\eqref{E-right-copy},
\eqref{vertex-LP-piece}, and
\eqref{diagonal-LP-piece}.
The projection factors on the left
are controlled by \eqref{Lp-LP-vector}.
All these estimates preserve the order
of composition specified in the
preceding reduction.
Consequently,
\begin{align*}
\|\{\mathcal A_{J,L}f\}_{J\in Z}\|_{L^q(\ell^2)}
\lesssim_{\Gamma,q}\|f\|_q
\end{align*}
uniformly in $L$ for every localized
family considered above.
This proves \eqref{Lp-framework-Lq}.

We can now apply \eqref{Lp-framework-chain}
to all the localized families.
The reconstruction identities
\eqref{two-parameter-reconstruction},
\eqref{rank1-noodd-reconstruction},
\eqref{D-reconstruction},
\eqref{E-reconstruction},
\eqref{vertex-reconstruction}, and
\eqref{diagonal-reconstruction}
give
\begin{align}\label{Lp-high-target}
 \left\|\sum_J\mathcal D^A\mathcal H_J^{V\sqcup A}
 \mathcal P_J^U\mathcal Q_J^V
 \mathcal R^{1,\mathrm{hi}}_{j_1+2}f\right\|_p
 \leq C_{p,P_\Lambda}\|f\|_p
\end{align}
for $1<p<2$ under the sufficient
conditions of Theorem~\ref{thm:A}.
Here the finite sums over $B$ in
\eqref{E-reconstruction} are taken
with the signs from \eqref{diff-to-single}.
The exceptional rank-one cases are
covered by Propositions~\ref{rank1-e2-Lp}
and \ref{rank1-vertex-rank1-Lp}. At $p=2$, steps \textbf{(a)} and \textbf{(b)} of
\eqref{Lp-framework-chain}, followed by
\eqref{Lp-framework-L2}, give both
\eqref{Lp-low-target} and \eqref{Lp-high-target}
after reconstruction, since
$\sum_{L\in\mathscr L}a_L<\infty$ in each case.

Together with \eqref{Lp-low-target}
and the decomposition
\begin{align}\label{Lp-decomposition}
 \sum_J\mathcal H_J^\Gamma f
 &=\sum_J\mathcal H_J^\Gamma
 \mathcal R^{1,\mathrm{lo}}_{j_1+2}f
 +\sum_{U\sqcup V=\Gamma}
 \sum_{A\subseteq U}\sum_J
 \mathcal D^A\mathcal H_J^{V\sqcup A}
 \mathcal P_J^U\mathcal Q_J^V
 \mathcal R^{1,\mathrm{hi}}_{j_1+2}f,
\end{align}
this proves sufficiency in
Theorem~\ref{thm:A} for $1<p\leq2$.

Under the sufficient condition of
Corollary~\ref{cor:C}, the only odd--odd
exponent in the polarized polynomial is
$\mathbf1$. For every rank-one set
$V\sqcup A$ containing $\mathbf1$,
we use the diagonal decomposition
\eqref{diagonal-LP-piece} with
$\mathbf n=\mathbf1$, including the
terms belonging to case (1) of
Section~\ref{sec:rank-one}.
The proof of \eqref{Diagonal-tg-1}
for $n=1$ requires no diagonal-edge
assumption. By
Remark~\ref{diagonal-corollary-uniform},
the corresponding $L^2$ estimate is
uniform in the coefficients.
Thus, the coefficient-dependent estimates
\eqref{intermediate-rank2} and
the bound in Proposition~\ref{rank1-vertex-rank1-Lp}
are not needed for these terms.
All remaining estimates are
coefficient-uniform, and hence the same
argument proves the sufficient direction
of Corollary~\ref{cor:C}
for $1<p\leq2$.

For $p>2$, let $p'=p/(p-1)$
and $h(x,z)=f(-x,z)$.
For the original polynomial $P$,
the formal adjoint satisfies
\[
 [(\mathcal H^P)^*f](-x,z)
 =\mathcal H^{-P}h(x,z).
\]
Since the sufficient conditions are
unchanged under $P\mapsto-P$,
applying the $L^{p'}$ estimates to
$\mathcal H^{-P}$ and using duality
gives the desired $L^p$ bounds.

\section{Necessity in Theorem~\ref{thm:A}}\label{mainncs}
Here $P_\Lambda$ and $\Lambda$ denote the original polynomial
and its exponent set before the relabeling in Section~\ref{sec:GFT-decomposition}.
Fix $1<p<\infty$. Suppose that one of the two conditions in
Theorem~\ref{thm:A} fails. Then
\begin{itemize}
\item $N_{\bH}(\Lambda)$ contains an odd vertex distinct from $(1,1)$; or
\item $N_{\bH}(\Lambda)$ contains a non-diagonal edge lying on a line through the origin
and containing an odd point of $\Lambda$.
\end{itemize}
We use anisotropic dilations to reduce these cases to the Euclidean
operators in Theorem~\ref{thm:Patel}. In each case, an \(L^p\) bound for
\(\mathcal H^{P_\Lambda}\) would pass to the limiting Euclidean operator,
which is unbounded by Theorem~\ref{thm:Patel}.

For a polynomial $Q$, write
\[
\mathcal E^Qf(x,x_3)
=\mathrm{p.v.}\iint f(x_1-t_1,x_2-t_2,x_3-Q(t))
\frac{dt_1dt_2}{t_1t_2}.
\]
Throughout this section, principal values are taken over the rectangular
truncations $\eta_i<|t_i|<R_i$, with $\eta_i\to0$ and $R_i\to\infty$
independently for $i=1,2$.

\begin{lemma}\label{ND}
Let $1<p<\infty$, and let $T:\mathcal S\to\mathcal S'$ be linear.
Suppose that the linear operators $T_\delta$ satisfy
\begin{align}
\sup_{0<\delta\le1}\|T_\delta\|_{L^p\to L^p}&\le C,\label{NDC1}\\
\lim_{\delta\to0}\langle T_\delta f,g\rangle
&=\langle Tf,g\rangle\quad\text{for } f,g\in\mathcal S.\label{NDC2}
\end{align}
Then $\|T\|_{L^p\to L^p}\le C$.
\end{lemma}
\begin{proof}
Let $p'=p/(p-1)$. For $f,g\in\mathcal S$, we have
\[
|\langle Tf,g\rangle|
=\lim_{\delta\to0}|\langle T_\delta f,g\rangle|
\le C\|f\|_{L^p}\|g\|_{L^{p'}}.
\]
By $L^p$ duality and the density of $\mathcal S$ in $L^p$,
$T$ extends to a bounded operator on $L^p$
with $\|T\|_{L^p\to L^p}\le C$.
\end{proof}

The following estimate will be used in the dilation
arguments in Subsections~\ref{NV} and~\ref{sec:non-diagonal-edge}.
\begin{lemma}\label{rmb}
Let $Q(t)$ be a fixed real polynomial, and let $R_\delta(x,t)$,
$0<\delta\le1$, be real polynomials whose degrees are bounded
independently of $\delta$ and whose coefficients are
$O(\delta^\varepsilon)$ for some fixed $\varepsilon>0$.
For $f,g\in\mathcal S(\mathbb R^3)$, set
\begin{align*}
F_\delta(t)
&=\int_{\mathbb R^3}\big[f(x-t,x_3-Q(t)-R_\delta(x,t))
-f(x-t,x_3-Q(t))\big]\overline{g(x,x_3)}\,dx\,dx_3.
\end{align*}
Then, for every $N>1$ and $\alpha\in\{0,1\}^2$,
\begin{equation}\label{n1}
|\partial_t^\alpha F_\delta(t)|
\le C_N\delta^\varepsilon\prod_{i=1}^2(1+|t_i|)^{-N}.
\end{equation}
Moreover,
\begin{equation}\label{esti}
\left|\mathrm{p.v.}\int_{\mathbb R^2}
F_\delta(t)\frac{dt_1dt_2}{t_1t_2}\right|
\lesssim\delta^\varepsilon.
\end{equation}
\end{lemma}
\begin{proof}
By the fundamental theorem of calculus in the third variable,
\begin{align*}
&f(x-t,x_3-Q(t)-R_\delta(x,t))-f(x-t,x_3-Q(t))\\
&\quad=-R_\delta(x,t)\int_0^1
\partial_3f(x-t,x_3-Q(t)-\theta R_\delta(x,t))\,d\theta.
\end{align*}
For $\alpha\in\{0,1\}^2$, applying $\partial_t^\alpha$
to the right-hand side yields a finite sum of integrals
whose integrands have the form
\[
C_{\beta,\delta}(x,t,\theta)
(\partial^\beta f)(x-t,x_3-Q(t)-\theta R_\delta(x,t))
\quad\text{for } 1\le|\beta|\le3.
\]

Each coefficient $C_{\beta,\delta}$ is a finite sum
of terms containing a factor $R_\delta$
or one of its $t$-derivatives. Since the degrees of $Q$ and $R_\delta$ are bounded,
there exists $M\ge0$, independent of $\delta$ and $\theta\in[0,1]$,
such that
\[
|C_{\beta,\delta}(x,t,\theta)|
\lesssim\delta^\varepsilon
\prod_{i=1}^2(1+|x_i|)^M(1+|t_i|)^M.
\]

For $A>1$ and $B>0$, we have
\[
\begin{aligned}
\int_{\mathbb R}
(1+|x_3-Q(t)-\theta R_\delta(x,t)|)^{-A}
(1+|x_3|)^{-A-B}\,dx_3
\le
\int_{\mathbb R}(1+|x_3|)^{-A-B}\,dx_3
\lesssim_{A,B}1.
\end{aligned}
\]
Using this bound and the Schwartz decay of $f$ and $g$,
we obtain
\begin{align*}
|\partial_t^\alpha F_\delta(t)|
&\lesssim_{A,B}
\delta^\varepsilon
\prod_{i=1}^2(1+|t_i|)^M
\int_{\mathbb R^2}
\prod_{i=1}^2
(1+|x_i-t_i|)^{-A}
(1+|x_i|)^{-A-B+M}\,dx.
\end{align*}
If $B>M+1$, then for each $i=1,2$,
we have
\begin{equation}\label{Schwartz1}
\int_{\mathbb R}(1+|x_i-t_i|)^{-A}
(1+|x_i|)^{-A-B+M}\,dx_i
\lesssim(1+|t_i|)^{-A}.
\end{equation}
Combining these estimates and taking $A=N+M$
proves \eqref{n1}.

To prove \eqref{esti}, decompose the principal value as
\[
\mathrm{p.v.}\iint F_\delta(t)\frac{dt_1dt_2}{t_1t_2}
=I_{00}+I_{10}+I_{01}+I_{11},
\]
where the first index is $0$ for $|t_1|\le1$
and $1$ for $|t_1|>1$, and the second index
uses the same convention for $t_2$.
We use the cancellation identity
\[
\int_{\eta_i<|t_i|\le1}\frac{dt_i}{t_i}=0
\quad\text{for } 0<\eta_i<1 \text{ and } i=1,2.
\]
Each of $F_\delta(0,t_2)$, $F_\delta(t_1,0)$, and
$F_\delta(0,0)$ is independent of at least one
integration variable, so its contribution to each
rectangularly truncated integral is zero.

For $I_{00}$, applying this cancellation in both
variables gives
\begin{align*}
I_{00}
&=\int_{|t_1|,|t_2|\le1}
\frac{F_\delta(t_1,t_2)-F_\delta(0,t_2)
-F_\delta(t_1,0)+F_\delta(0,0)}{t_1t_2}\,dt_1dt_2,\\
|I_{00}|&\lesssim
\sup_{|u_1|,|u_2|\le1}|\partial_1\partial_2F_\delta(u)|
\lesssim\delta^\varepsilon.
\end{align*}
Here the first inequality follows from the fundamental
theorem of calculus in the form
\[
\begin{aligned}
F_\delta(t_1,t_2)-F_\delta(0,t_2)
-F_\delta(t_1,0)+F_\delta(0,0)
=t_1t_2\int_0^1\int_0^1
\partial_1\partial_2F_\delta(s_1t_1,s_2t_2)\,ds_1\,ds_2.
\end{aligned}
\]
The last inequality follows from \eqref{n1} with $\alpha=(1,1)$.

For $I_{10}$, cancellation in the second variable $t_2$
allows us to subtract $F_\delta(t_1,0)$.
The fundamental theorem of calculus and \eqref{n1}
then give, for $N>1$,
\begin{align*}
|I_{10}|
&\le
\int_{|t_1|>1}\frac{dt_1}{|t_1|}
\int_{|t_2|\le1}
\frac{|F_\delta(t_1,t_2)-F_\delta(t_1,0)|}{|t_2|}
\,dt_2\\
&\lesssim
\int_{|t_1|>1}\frac{1}{|t_1|}
\sup_{|u_2|\le1}
|\partial_2F_\delta(t_1,u_2)|\,dt_1\\
&\lesssim
\delta^\varepsilon
\int_{|t_1|>1}
\frac{(1+|t_1|)^{-N}}{|t_1|}\,dt_1
\lesssim\delta^\varepsilon.
\end{align*}
Interchanging the roles of $t_1$ and $t_2$ gives
$|I_{01}|\lesssim\delta^\varepsilon$.

Finally, applying \eqref{n1} with $\alpha=(0,0)$,
we obtain
\begin{align*}
|I_{11}|
\le
\int_{|t_1|,|t_2|>1}
\frac{|F_\delta(t)|}{|t_1t_2|}\,dt_1dt_2
\lesssim
\delta^\varepsilon
\prod_{i=1}^2
\int_{|t_i|>1}
\frac{(1+|t_i|)^{-N}}{|t_i|}\,dt_i
\lesssim\delta^\varepsilon.
\end{align*}
These bounds prove \eqref{esti}. 
\end{proof}

\subsection{The odd vertex case}\label{NV}
Suppose that $\mathbf v\ne(1,1)$ is an odd vertex of $N_{\bH}(\Lambda)$.
Choose $\mathbf q=(q_1,q_2)$ such that
$\mathbf q\cdot(\mathbf m-\mathbf v)>0$ for every
$\mathbf m\in(\Lambda\cup\{(1,1)\})\setminus\{\mathbf v\}$, and write
$P_{\mathbf v}(t)=c_{\mathbf v}t^{\mathbf v}$. Set
\begin{equation}\label{Ness-point-q}
\begin{aligned}
\epsilon_{\mathbf m}
&=\mathbf q\cdot(\mathbf m-\mathbf v)>0
\quad\text{for } \mathbf m\in\Lambda\setminus\{\mathbf v\},\\
\epsilon_1&=\mathbf q\cdot((1,1)-\mathbf v)>0.
\end{aligned}
\end{equation}
For $\delta>0$, define
\begin{align*}
f_\delta(x,x_3)
&=\delta^{\frac{q_1+q_2+\mathbf q\cdot \mathbf v}{p}}
f(\delta^{q_1}x_1,\delta^{q_2}x_2,\delta^{\mathbf q\cdot \mathbf v}x_3),\\
P_\delta(x,t)
&=\sum_{\mathbf m\in\Lambda\setminus\{\mathbf v\}}c_{\mathbf m}\delta^{\epsilon_{\mathbf m}}t^{\mathbf m}
-2\delta^{\epsilon_1}\langle Jx,t\rangle,\\
\mathcal H_\delta^{P_{\mathbf v}}f(x,x_3)
&=\mathrm{p.v.}\iint
f(x-t,x_3-P_{\mathbf v}(t)-P_\delta(x,t))\frac{dt_1dt_2}{t_1t_2}.
\end{align*}
Changing variables $t_i\mapsto\delta^{q_i}t_i$, we obtain
\[
(\mathcal H^{P_\Lambda}f)_\delta
=\mathcal H_\delta^{P_{\mathbf v}}f_\delta
\quad\text{and}\quad \|f_\delta\|_{L^p}=\|f\|_{L^p}.
\]
Thus,
\begin{equation}\label{VD}
\|\mathcal H^{P_\Lambda}\|_{L^p\to L^p}
=\|\mathcal H_\delta^{P_{\mathbf v}}\|_{L^p\to L^p}.
\end{equation}
Let
\[
\varepsilon=\min\bigl(\{\epsilon_1\}
\cup\{\epsilon_{\mathbf m}:\mathbf m\in\Lambda\setminus\{\mathbf v\}\}\bigr)>0.
\]
Applying Lemma~\ref{rmb} with $Q=P_{\mathbf v}$ and $R_\delta=P_\delta$ gives
\[
|\langle(\mathcal H_\delta^{P_{\mathbf v}}-\mathcal E^{P_{\mathbf v}})f,g\rangle|
\lesssim_{f,g}\delta^\varepsilon\longrightarrow0
\quad\text{as }\delta\to0.
\]
If $\mathcal H^{P_\Lambda}$ were bounded on $L^p$, then \eqref{VD}
and Lemma~\ref{ND} would imply that $\mathcal E^{P_{\mathbf v}}$ is bounded on
$L^p$. This contradicts Theorem~\ref{thm:Patel}, since $\mathbf v$ is odd. Thus $\mathcal H^{P_\Lambda}$ is
unbounded on $L^p(\mathbb H^1)$.

\subsection{The non-diagonal edge case}\label{sec:non-diagonal-edge}
Let $E$ be a non-diagonal edge of $N_{\bH}(\Lambda)$ lying on a line
through the origin and containing an odd point of $\Lambda$.
Write $\mathbb E=E\cap\Lambda$ and
$P_{\mathbb E}(t)=\sum_{\mathbf m\in\mathbb E}c_{\mathbf m}t^{\mathbf m}$.
Choose an inward normal $\mathbf q=(q_1,q_2)$ to the supporting line of $E$.
Since this line passes through the origin,
\begin{equation}\label{Ness-edge}
\begin{aligned}
\mathbf q\cdot\mathbf m&=0
\quad\text{for } \mathbf m\in\mathbb E,\\
\mathbf q\cdot\mathbf n&>0
\quad\text{for } \mathbf n\in(\Lambda\cup\{(1,1)\})\setminus\mathbb E.
\end{aligned}
\end{equation}
In particular, $(1,1)\notin E$ and $\epsilon_1=q_1+q_2>0$.
Set $\epsilon_{\mathbf n}=\mathbf q\cdot \mathbf n$ for $\mathbf n\in\Lambda\setminus\mathbb E$, and
define
\begin{align*}
f_\delta(x,x_3)
&=\delta^{(q_1+q_2)/p}
f(\delta^{q_1}x_1,\delta^{q_2}x_2,x_3),\\
P_\delta(x,t)
&=\sum_{\mathbf n\in\Lambda\setminus\mathbb E}c_{\mathbf n}\delta^{\epsilon_{\mathbf n}}t^{\mathbf n}
-2\delta^{\epsilon_1}\langle Jx,t\rangle,\\
\mathcal H_\delta^{P_{\mathbb E}}f(x,x_3)
&=\mathrm{p.v.}\iint f(x-t,x_3-P_{\mathbb E}(t)-P_\delta(x,t))
\frac{dt_1dt_2}{t_1t_2}.
\end{align*}
The same change of variables gives
\[
(\mathcal H^{P_\Lambda}f)_\delta
=\mathcal H_\delta^{P_{\mathbb E}}f_\delta
\quad\text{and}\quad
\|\mathcal H^{P_\Lambda}\|_{L^p\to L^p}
=\|\mathcal H_\delta^{P_{\mathbb E}}\|_{L^p\to L^p}.
\]
With
\[
\varepsilon=\min\bigl(\{\epsilon_1\}
\cup\{\epsilon_{\mathbf n}:\mathbf n\in\Lambda\setminus\mathbb E\}\bigr)>0,
\]
Lemma~\ref{rmb}, applied to $Q=P_{\mathbb E}$ and $R_\delta=P_\delta$,
yields
\[
|\langle(\mathcal H_\delta^{P_{\mathbb E}}
-\mathcal E^{P_{\mathbb E}})f,g\rangle|
\lesssim_{f,g}\delta^\varepsilon\longrightarrow0
\quad\text{as }\delta\to0.
\]
Since $\operatorname{conv}(\mathbb E)=E$ contains an odd point of
$\mathbb E$ and lies on a line through the origin,
Theorem~\ref{thm:Patel} implies that
$\mathcal E^{P_{\mathbb E}}$ is unbounded on $L^p$.
Lemma~\ref{ND} therefore shows that
$\mathcal H^{P_\Lambda}$ is unbounded on $L^p$.

\begin{remark*}
The positivity of $\epsilon_1$ in \eqref{Ness-point-q} and
\eqref{Ness-edge} makes the Heisenberg term vanish in the limit.
For the vertex $(1,1)$, or for a diagonal edge containing $(1,1)$,
the corresponding exponent is zero. The dilation limit then retains
the term $2\langle Jx,t\rangle$ and is again a Heisenberg convolution
operator. The preceding Euclidean reduction therefore does not apply in these cases.
\end{remark*}

\section{Necessity in Corollary~\ref{cor:C}}\label{sec:corollary-necessity}
Fix $1<p<\infty$, and assume that the fixed exponent set $\Lambda$
defining $\mathcal P(\Lambda)$ contains an odd point $\mathbf m$.
If $\mathbf m\neq(1,1)$, take $P_{\mathbf m}(t)=t^{\mathbf m}\in\mathcal P(\Lambda)$.
Since $\mathbf m$ is an odd vertex of $N_{\mathbb H}(\{\mathbf m\})$ distinct from $(1,1)$,
Theorem~\ref{thm:A} gives
\[
\|\mathcal H^{P_{\mathbf m}}\|_{L^p\rightarrow L^p}=\infty.
\]
Thus, $\sup_{P\in\mathcal P(\Lambda)}\|\mathcal H^P\|_{L^p\rightarrow L^p}=\infty$.

It remains to consider $(1,1)\in\Lambda$. For $c>0$, let
$P_c(t_1,t_2)=ct_1t_2$. We shall prove that
\begin{equation}\label{unfncs}
\|\mathcal H^{P_c}\|_{L^p\rightarrow L^p}\longrightarrow\infty
\quad\text{as }c\longrightarrow\infty.
\end{equation}
Define the isometry
\[
U_cf(x,x_3)=c^{1/p}f(x,cx_3).
\]
By \eqref{hdht}, we have
\begin{align*}
U_c\mathcal H^{P_c}U_c^{-1}f(x,x_3)
&=\operatorname{p.v.}\iint
f\bigl(x-t,x_3-t_1t_2+2c^{-1}\langle Jx,t\rangle\bigr)
\frac{dt_1}{t_1}\frac{dt_2}{t_2}
=:\mathcal H_{c^{-1}}f(x,x_3).
\end{align*}
Consequently, for $\delta=c^{-1}$,
\begin{equation}\label{unfdilation}
\|\mathcal H^{P_c}\|_{L^p\rightarrow L^p}
=\|\mathcal H_\delta\|_{L^p\rightarrow L^p}.
\end{equation}
Let
\[
\mathcal Ef(x,x_3)=\operatorname{p.v.}\iint
f(x-t,x_3-t_1t_2)\frac{dt_1}{t_1}\frac{dt_2}{t_2}.
\]
Theorem~\ref{thm:Patel} shows that $\mathcal E$ is unbounded on $L^p$.

For $f,g\in\mathcal S(\mathbb R^3)$, set
\[
F_\delta(t)=\int_{\mathbb R^3}
\bigl[f(x-t,x_3-t_1t_2+2\delta\langle Jx,t\rangle)
-f(x-t,x_3-t_1t_2)\bigr]\overline{g(x,x_3)}\,dx\,dx_3.
\]
Apply Lemma~\ref{rmb} with $Q(t)=t_1t_2$ and
$R_\delta(x,t)=-2\delta\langle Jx,t\rangle$.
For $a,b\in\{0,1\}$ and sufficiently large $N$, it gives
\[
|\partial_1^a\partial_2^bF_\delta(t)|
\lesssim_{f,g,N}\delta\prod_{i=1}^2(1+|t_i|)^{-N}
\quad\text{for } 0<\delta\le1.
\]
By \eqref{esti},
\[
|\langle\mathcal H_\delta f,g\rangle-\langle\mathcal Ef,g\rangle|
=\left|\operatorname{p.v.}\iint\frac{F_\delta(t)}{t_1t_2}\,dt\right|
\lesssim_{f,g}\delta\longrightarrow0
\quad\text{as }\delta\to0.
\]

If \eqref{unfncs} fails, there are $c_k\longrightarrow\infty$ and $C<\infty$
such that $\|\mathcal H^{P_{c_k}}\|_{L^p\rightarrow L^p}\le C$ for every $k$.
Set $\delta_k=c_k^{-1}$. We apply the argument of
Lemma~\ref{ND} along this sequence, with
\[
T=\mathcal E
\quad\text{and}\quad T_{\delta_k}=\mathcal H_{\delta_k}.
\]
By \eqref{unfdilation},
\[
\sup_k\|T_{\delta_k}\|_{L^p\to L^p}
=\sup_k\|\mathcal H^{P_{c_k}}\|_{L^p\to L^p}
\le C,
\]
which verifies the uniform bound \eqref{NDC1}
along the sequence $\delta_k$. The convergence
\eqref{NDC2} along the same sequence follows from
the estimate above:
\[
\lim_{k\to\infty}\langle T_{\delta_k}f,g\rangle
=\langle Tf,g\rangle
\quad\text{for } f,g\in\mathcal S.
\]
Thus, the argument of Lemma~\ref{ND} implies that
$\mathcal E$ is bounded on $L^p$, a contradiction.
This proves \eqref{unfncs} and completes the proof of necessity in
Corollary~\ref{cor:C}.

\section*{Acknowledgments}

We established all the new results in this paper ourselves
and used OpenAI's Codex to help edit the manuscript.
We take full responsibility for its content.

\bibliography{refer}

@book {MR1232192,
    AUTHOR = {Stein, Elias M.},
     TITLE = {Harmonic analysis: real-variable methods, orthogonality, and
              oscillatory integrals},
    SERIES = {Princeton Mathematical Series},
    VOLUME = {43},
      NOTE = {With the assistance of Timothy S. Murphy,
              Monographs in Harmonic Analysis, III},
 PUBLISHER = {Princeton University Press},
ADDRESS={Princeton, NJ},
      YEAR = {1993},
     PAGES = {xiv+695},
      ISBN = {0-691-03216-5},
   MRCLASS = {42-02 (35Sxx 43-02 47G30)},
  MRNUMBER = {1232192},
MRREVIEWER = {Michael\ Cowling},
}

@article {MR2451738,
    AUTHOR = {Patel, Sanjay},
     TITLE = {Double {H}ilbert transforms along polynomial surfaces in
              {$\bold R^3$}},
   JOURNAL = {Glasg. Math. J.},
  FJOURNAL = {Glasgow Mathematical Journal},
    VOLUME = {50},
      YEAR = {2008},
    NUMBER = {3},
     PAGES = {395--428},
      ISSN = {0017-0895,1469-509X},
   MRCLASS = {42B20},
  MRNUMBER = {2451738},
MRREVIEWER = {Javier\ Duoandikoetxea},
       DOI = {10.1017/S0017089508004291},
       URL = {https://doi.org/10.1017/S0017089508004291},
}

@article {MR1182643,
    AUTHOR = {Ricci, F. and Stein, E. M.},
     TITLE = {Multiparameter singular integrals and maximal functions},
   JOURNAL = {Ann. Inst. Fourier (Grenoble)},
  FJOURNAL = {Universit\'e{} de Grenoble. Annales de l'Institut Fourier},
    VOLUME = {42},
      YEAR = {1992},
    NUMBER = {3},
     PAGES = {637--670},
      ISSN = {0373-0956,1777-5310},
   MRCLASS = {42B20 (42B25)},
  MRNUMBER = {1182643},
MRREVIEWER = {Petr\ Gurka},
       DOI = {10.5802/aif.1304},
       URL = {https://doi.org/10.5802/aif.1304},
}

@article {MR1744778,
    AUTHOR = {Kim, Joonil},
     TITLE = {Hilbert transforms along curves in the {H}eisenberg group},
   JOURNAL = {Proc. London Math. Soc. (3)},
  FJOURNAL = {Proceedings of the London Mathematical Society. Third Series},
    VOLUME = {80},
      YEAR = {2000},
    NUMBER = {3},
     PAGES = {611--642},
      ISSN = {0024-6115,1460-244X},
   MRCLASS = {42B20 (42B25)},
  MRNUMBER = {1744778},
MRREVIEWER = {Andreas\ Seeger},
       DOI = {10.1112/S0024611500012284},
       URL = {https://doi.org/10.1112/S0024611500012284},
}

@article {MR1924572,
    AUTHOR = {Kim, Joonil},
     TITLE = {{$L^p$}-estimates for singular integrals and maximal operators
              associated with flat curves on the {H}eisenberg group},
   JOURNAL = {Duke Math. J.},
  FJOURNAL = {Duke Mathematical Journal},
    VOLUME = {114},
      YEAR = {2002},
    NUMBER = {3},
     PAGES = {555--593},
      ISSN = {0012-7094,1547-7398},
   MRCLASS = {42B20 (47G10)},
  MRNUMBER = {1924572},
MRREVIEWER = {Antonia\ Passarelli di Napoli},
       DOI = {10.1215/S0012-7094-02-11434-3},
       URL = {https://doi.org/10.1215/S0012-7094-02-11434-3},
}

@article {MR1879821,
    AUTHOR = {Stein, Elias M. and Wainger, Stephen},
     TITLE = {Oscillatory integrals related to {C}arleson's theorem},
   JOURNAL = {Math. Res. Lett.},
  FJOURNAL = {Mathematical Research Letters},
    VOLUME = {8},
      YEAR = {2001},
    NUMBER = {5-6},
     PAGES = {789--800},
      ISSN = {1073-2780},
   MRCLASS = {42B20 (47G10)},
  MRNUMBER = {1879821},
MRREVIEWER = {B.\ S.\ Rubin},
       DOI = {10.4310/MRL.2001.v8.n6.a9},
       URL = {https://doi.org/10.4310/MRL.2001.v8.n6.a9},
}

@article {MR1726701,
    AUTHOR = {Christ, Michael and Nagel, Alexander and Stein, Elias M. and
              Wainger, Stephen},
     TITLE = {Singular and maximal {R}adon transforms: analysis and
              geometry},
   JOURNAL = {Ann. of Math. (2)},
  FJOURNAL = {Annals of Mathematics. Second Series},
    VOLUME = {150},
      YEAR = {1999},
    NUMBER = {2},
     PAGES = {489--577},
      ISSN = {0003-486X,1939-8980},
   MRCLASS = {42B20 (22E25 42B25 44A12)},
  MRNUMBER = {1726701},
MRREVIEWER = {Detlef\ H.\ M\"uller},
       DOI = {10.2307/121088},
       URL = {https://doi.org/10.2307/121088},
}

@article {MR3107526,
    AUTHOR = {Stein, Elias M. and Street, Brian},
     TITLE = {Multi-parameter singular {R}adon transforms {II}: {T}he
              {$L^p$} theory},
   JOURNAL = {Adv. Math.},
  FJOURNAL = {Advances in Mathematics},
    VOLUME = {248},
      YEAR = {2013},
     PAGES = {736--783},
      ISSN = {0001-8708,1090-2082},
   MRCLASS = {42B20 (42B25)},
  MRNUMBER = {3107526},
MRREVIEWER = {B.\ S.\ Rubin},
       DOI = {10.1016/j.aim.2013.08.016},
       URL = {https://doi.org/10.1016/j.aim.2013.08.016},
}

@article {MR4491441,
    AUTHOR = {Zhang, Lingxiao},
     TITLE = {Real analytic multi-parameter singular {R}adon transforms:
              necessity of the {S}tein-{S}treet condition},
   JOURNAL = {Trans. Amer. Math. Soc.},
  FJOURNAL = {Transactions of the American Mathematical Society},
    VOLUME = {375},
      YEAR = {2022},
    NUMBER = {11},
     PAGES = {7853--7923},
      ISSN = {0002-9947,1088-6850},
   MRCLASS = {42B20 (44A12 53C17)},
  MRNUMBER = {4491441},
MRREVIEWER = {Sunggeum\ Hong},
       DOI = {10.1090/tran/8715},
       URL = {https://doi.org/10.1090/tran/8715},
}

@article {MR1740686,
    AUTHOR = {Carbery, Anthony and Wainger, Stephen and Wright, James},
     TITLE = {Double {H}ilbert transforms along polynomial surfaces in
              {$\bold R^3$}},
   JOURNAL = {Duke Math. J.},
  FJOURNAL = {Duke Mathematical Journal},
    VOLUME = {101},
      YEAR = {2000},
    NUMBER = {3},
     PAGES = {499--513},
      ISSN = {0012-7094,1547-7398},
   MRCLASS = {42B20},
  MRNUMBER = {1740686},
MRREVIEWER = {Javier\ Duoandikoetxea},
       DOI = {10.1215/S0012-7094-00-10135-4},
       URL = {https://doi.org/10.1215/S0012-7094-00-10135-4},
}

@article {MR4127882,
    AUTHOR = {Vitturi, Marco and Wright, James},
     TITLE = {Multiparameter singular integrals on the {H}eisenberg group:
              uniform estimates},
   JOURNAL = {Trans. Amer. Math. Soc.},
  FJOURNAL = {Transactions of the American Mathematical Society},
    VOLUME = {373},
      YEAR = {2020},
    NUMBER = {8},
     PAGES = {5439--5465},
      ISSN = {0002-9947,1088-6850},
   MRCLASS = {43A80 (42B15 42B20 43A30)},
  MRNUMBER = {4127882},
       DOI = {10.1090/tran/8079},
       URL = {https://doi.org/10.1090/tran/8079},
}

@article {MR2880220,
    AUTHOR = {Stein, Elias M. and Street, Brian},
     TITLE = {Multi-parameter singular {R}adon transforms {III}: {R}eal
              analytic surfaces},
   JOURNAL = {Adv. Math.},
  FJOURNAL = {Advances in Mathematics},
    VOLUME = {229},
      YEAR = {2012},
    NUMBER = {4},
     PAGES = {2210--2238},
      ISSN = {0001-8708,1090-2082},
   MRCLASS = {44A12 (26E05 43A15)},
  MRNUMBER = {2880220},
MRREVIEWER = {B.\ S.\ Rubin},
       DOI = {10.1016/j.aim.2011.11.016},
       URL = {https://doi.org/10.1016/j.aim.2011.11.016},
}

@article {MR2784671,
    AUTHOR = {Stein, Elias M. and Street, Brian},
     TITLE = {Multi-parameter singular {R}adon transforms},
   JOURNAL = {Math. Res. Lett.},
  FJOURNAL = {Mathematical Research Letters},
    VOLUME = {18},
      YEAR = {2011},
    NUMBER = {2},
     PAGES = {257--277},
      ISSN = {1073-2780},
   MRCLASS = {44A12 (43A15)},
  MRNUMBER = {2784671},
MRREVIEWER = {Aleksander\ Denisiuk},
       DOI = {10.4310/MRL.2011.v18.n2.a6},
       URL = {https://doi.org/10.4310/MRL.2011.v18.n2.a6},
}

@article {MR2892618,
    AUTHOR = {Street, Brian},
     TITLE = {Multi-parameter singular {R}adon transforms {I}: {T}he {$L^2$}
              theory},
   JOURNAL = {J. Anal. Math.},
  FJOURNAL = {Journal d'Analyse Math\'ematique},
    VOLUME = {116},
      YEAR = {2012},
     PAGES = {83--162},
      ISSN = {0021-7670,1565-8538},
   MRCLASS = {44A12 (47G10)},
  MRNUMBER = {2892618},
MRREVIEWER = {B.\ S.\ Rubin},
       DOI = {10.1007/s11854-012-0004-8},
       URL = {https://doi.org/10.1007/s11854-012-0004-8},
}

@book {MR1633042,
    AUTHOR = {Thangavelu, Sundaram},
     TITLE = {Harmonic analysis on the {H}eisenberg group},
    SERIES = {Progress in Mathematics},
    VOLUME = {159},
 PUBLISHER = {Birkh\"auser Boston, Inc., Boston, MA},
      YEAR = {1998},
     PAGES = {xiv+192},
      ISBN = {0-8176-4050-9},
   MRCLASS = {43-02 (43A20 43A22 43A30 43A80)},
  MRNUMBER = {1633042},
MRREVIEWER = {Gerald\ B.\ Folland},
       DOI = {10.1007/978-1-4612-1772-5},
       URL = {https://doi.org/10.1007/978-1-4612-1772-5},
}

@misc{KimSong2026,
  author = {Joonil Kim and Hoyoung Song},
  title = {Multi-Parameter Exponential Sums with Product {H}ilbert Kernels},
  howpublished = {Preprint, \href{https://arxiv.org/abs/2607.25955}{arXiv:2607.25955}},
  year = {2026}
}

@misc{HejnaEtAl2026,
  author = {Agnieszka Hejna-{\L}y\.{z}wa and Joonil Kim and
            Bartosz Langowski and Mariusz Mirek and
            Hoyoung Song and James Wright},
  title = {Discrete Analogues in Harmonic Analysis:
           Multi-Parameter {R}adon Averages},
  howpublished = {Preprint, \href{https://arxiv.org/abs/2607.18160}{arXiv:2607.18160}},
  year = {2026}
}

@article{MR2400397,
  author = {Pramanik, Malabika and Yang, Chan Woo},
  title = {Double {H}ilbert transform along real-analytic
           surfaces in {$\mathbb{R}^{d+2}$}},
  journal = {J. Lond. Math. Soc. (2)},
  volume = {77},
  year = {2008},
  number = {2},
  pages = {363--386},
  doi = {10.1112/jlms/jdm113},
  mrnumber = {2400397}
}

@article{MR2490209,
  author = {Cho, Yong-Kum and Hong, Sunggeum
            and Kim, Joonil and Yang, Chan Woo},
  title = {Multiparameter singular integrals and
           maximal operators along flat surfaces},
  journal = {Rev. Mat. Iberoam.},
  volume = {24},
  year = {2008},
  number = {3},
  pages = {1047--1073},
  doi = {10.4171/RMI/566},
  mrnumber = {2490209}
}

@article{MR2576306,
  author = {Cho, Yong-Kum and Hong, Sunggeum
            and Kim, Joonil and Yang, Chan Woo},
  title = {Triple {H}ilbert transforms along
           polynomial surfaces},
  journal = {Integral Equations Operator Theory},
  volume = {65},
  year = {2009},
  number = {4},
  pages = {485--528},
  doi = {10.1007/s00020-009-1731-9},
  mrnumber = {2576306}
}

@article{MR2554163,
  author = {Carbery, Anthony and Wainger, Stephen
            and Wright, James},
  title = {Triple {H}ilbert transforms along
           polynomial surfaces in {$\mathbb{R}^4$}},
  journal = {Rev. Mat. Iberoam.},
  volume = {25},
  year = {2009},
  number = {2},
  pages = {471--519},
  doi = {10.4171/RMI/573},
  mrnumber = {2554163}
}
\bibliographystyle{alpha}

\end{document}